\documentclass[a4paper,11pt]{article}
\usepackage[margin=25mm]{geometry}
\usepackage{amsmath,amssymb,amsthm,mathtools}
\ifdefined\XeTeXversion
 \DeclareFontShape{TU}{lmr}{m}{n}
   {<->\UnicodeFontFile{lmroman10-regular}{\UnicodeFontTeXLigatures}}{}
 \DeclareFontShape{TU}{lmr}{bx}{n}
   {<->\UnicodeFontFile{lmroman10-bold}{\UnicodeFontTeXLigatures}}{}
 \DeclareFontShape{TU}{lmr}{m}{it}
   {<->\UnicodeFontFile{lmroman10-italic}{\UnicodeFontTeXLigatures}}{}
 \newcommand{\mathscr}[1]{\mathsf{#1}}
 \let\CNSenum\enumerate
 \let\CNSitems\itemize
 \renewcommand{\enumerate}[1][]{%
   \def\CNSarg{#1}\def\CNSroman{label=(\roman*),leftmargin=2em}%
   \def\CNSshort{label=(\roman*)}%
   \ifx\CNSarg\empty\else
    \renewcommand{\labelenumi}{(\arabic{enumi})}%
    \ifx\CNSarg\CNSroman\renewcommand{\labelenumi}{(\roman{enumi})}\fi
    \ifx\CNSarg\CNSshort\renewcommand{\labelenumi}{(\roman{enumi})}\fi
   \fi\CNSenum}
 \renewcommand{\itemize}[1][]{\CNSitems}
\else
 \usepackage{mathrsfs,enumitem,cite}
\fi
\usepackage[colorlinks=true,linkcolor=blue,citecolor=blue,urlcolor=blue,
  pdftitle={A Sharp Viscosity Threshold for Three-Dimensional Radial Compressible Flow with H3 Data},
  pdfauthor={Kexin Li, Yuhang Wu}]{hyperref}
\numberwithin{equation}{section}
\newtheorem{theorem}{Theorem}[section]
\newtheorem{lemma}{Lemma}[section]
\newtheorem{proposition}[lemma]{Proposition}
\newtheorem{corollary}[lemma]{Corollary}
\theoremstyle{definition}
\newtheorem{definition}{Definition}[section]
\newtheorem{remark}[lemma]{Remark}

\newcommand{\R}{\mathbb R}
\newcommand{\diver}{\operatorname{div}}
\newcommand{\Dt}{\mathrm D_t}

\title{A Sharp Viscosity Threshold for Three-Dimensional Radial
Compressible Flow with $H^3$ Data}
\author{Kexin Li\\[2pt]
\small Department of Mathematics, University of Michigan, Ann Arbor, Michigan, United States\\
\small \href{mailto:kexinli@umich.edu}{\texttt{kexinli@umich.edu}}\\[10pt]
Yuhang Wu\\[2pt]
\small School of Mathematics, South China University of Technology, Guangzhou, China\\
\small \href{mailto:yuhangwu@scut.edu.cn}{\texttt{yuhangwu@scut.edu.cn}}}
\date{}
\begin{document}
\maketitle

\begin{abstract}
The three-dimensional compressible Navier--Stokes equations are studied
for large radial data in a ball with no-slip boundary conditions and
in the whole space with positive far-field density. For the pressure
law $P=\kappa\rho^\gamma$ with $\kappa>0$, we consider viscosities
$\mu=a\rho^\alpha$ and $\lambda=b\rho^\alpha$, $2/3\le\alpha\le1$.
We allow all coefficients satisfying the physical conditions $a>0$
and $2a+3b\ge0$, without imposing the Bresch--Desjardins relation.
For compatible radial $H^3$ data with initial density bounded away
from zero, we identify the same sharp threshold $f(\alpha)$ for the
ratio $b/a$ on both domains. If $b/a>f(\alpha)$, then for every
$\gamma\ge1$ there exist such data for which vacuum forms at the
centre in finite time. Conversely, if $b/a\le f(\alpha)$
and $1\le\gamma\le6\alpha-3$, every such initial state generates a
unique global positive strong solution in the radial class. The density
stays uniformly bounded above and away from zero, and the solution
converges to equilibrium in $H^3$, exponentially on the ball.
\end{abstract}



\section{Introduction}\label{sec:intro}
Let $\Omega=B_R(0)\subset\R^3$ or $\Omega=\R^3$. We consider the
barotropic compressible Navier--Stokes equations
\begin{equation}\label{eq:cns}
\left\{
\begin{aligned}
&\rho_t + \diver(\rho \mathbf{U}) = 0,\\
&\rho(\mathbf{U}_t + \mathbf{U}\cdot\nabla \mathbf{U}) + \nabla P(\rho) = \diver S(\rho,\mathbf{U}),
\end{aligned}
\right.
\end{equation}
where $\rho>0$ is the density, $\mathbf{U}$ the velocity and $\mathbb D \mathbf{U}=(\nabla \mathbf{U}+\nabla \mathbf{U}^\top)/2$. The viscous stress is
\begin{equation}\label{eq:stress}
S(\rho,\mathbf{U}) = 2\mu(\rho)\mathbb{D}\mathbf{U} + \lambda(\rho)(\diver \mathbf{U})I_3.
\end{equation}
We take
\begin{equation}\label{eq:constitutive}
P(\rho)=\kappa\rho^{\gamma},\qquad \mu(\rho)=a\rho^{\alpha},\qquad \lambda(\rho)=b\rho^{\alpha},
\end{equation}
with
\begin{equation}\label{eq:coeff}
\kappa>0,\qquad a>0,\qquad b\ge -\frac{2}{3}a,\qquad \frac{2}{3}\le\alpha\le 1,\qquad 1\le\gamma\le 6\alpha-3.
\end{equation}
The decomposition of the viscous dissipation is
\begin{equation}\label{eq:dissip-decomp}
S(\rho,\mathbf{U}):\nabla \mathbf{U}
= 2a\rho^{\alpha}\left|\mathbb{D}\mathbf{U}-\frac{1}{3}(\diver \mathbf{U})I_3\right|^{2}
+ \left(\frac{2}{3}a+b\right)\rho^{\alpha}(\diver \mathbf{U})^{2}.
\end{equation}
For $a>0$, the dissipation is nonnegative for every strain precisely
when $b/a\ge-2/3$. This is the full \emph{physical range} for the
common power law \eqref{eq:constitutive}. It includes zero bulk
viscosity at $b/a=-2/3$ and imposes no upper bound on $b/a$.
For each $\alpha$, the Bresch--Desjardins (BD) relation fixes
$b/a=2(\alpha-1)$.

In both two and three dimensions, we call $(\rho,\mathbf U)$
\emph{radial} if
\begin{equation}\label{eq:radial-ansatz}
\rho(t,\mathbf{x}) = \rho(t,r),\qquad \mathbf{U}(t,\mathbf{x}) = u(t,r)\frac{\mathbf{x}}{r},\qquad r=|\mathbf{x}|>0.
\end{equation}
The same convention applies to the initial data. On the ball we impose
the no-slip boundary condition,
\begin{equation}\label{eq:ibvp}
(\rho,\mathbf{U})|_{t=0}=(\rho_0,\mathbf{U}_0)\ \text{in }B_R(0),\qquad \mathbf{U}|_{\partial B_R(0)}=0\ \text{for }t>0.
\end{equation}
In the whole space we prescribe a far-field density $\bar\rho>0$,
\begin{equation}\label{eq:cauchy}
(\rho,\mathbf{U})|_{t=0}=(\rho_0,\mathbf{U}_0)\ \text{in }\R^{3},\qquad
(\rho,\mathbf{U})(t,\mathbf{x})\to(\bar\rho,0)\quad\text{as }|\mathbf{x}|\to\infty.
\end{equation}
On the ball, $\bar\rho$ denotes the conserved mean density. In both
domains we impose $H^3$ regularity on $\rho_0-\bar\rho$ and $\mathbf U_0$.
All Sobolev norms refer to the Cartesian fields.

\subsection{Background and relation to earlier results}

For constant viscosities, global classical solutions exist for small
data~\cite{MN80} and for large oscillations at small energy~\cite{HLX12}.
For weak solutions, see Hoff~\cite{Hoff95} for discontinuous data
and~\cite{Lions98,FNP01,JZ01} for large data.
Chen--Huang--Zhu~\cite{CHZ24} allowed central cavitation in radial weak
solutions of the full non-isentropic system.
Merle--Rapha\"el--Rodnianski--Szeftel~\cite{MRRS22} constructed radial
implosions with density concentration at the centre.

The viscosities in \eqref{eq:constitutive} degenerate at vacuum, as in
shallow water models~\cite{GP01,Marche07}. Under the BD relation
$\lambda=2(\rho\mu'-\mu)$~\cite[(1.3)]{BVY22}, the entropy
estimate~\cite{BD03,BDL03,bresch2006} controls $\nabla\rho^{\alpha-1/2}$
in $L^\infty_tL^2_{\mathbf{x}}$. This estimate and the velocity bounds of
Mellet--Vasseur~\cite{MV07} underlie the large-data weak theory in radial
symmetry~\cite{GJX08} and in three dimensions~\cite{LX15,vasseur2016,BVY22}.

For shallow water flows, Li--Pan--Zhu~\cite{LPZ17} proved local existence
in two dimensions. Haspot~\cite{Haspot17} allowed the irrotational part
of the initial velocity to be large under a smallness condition.
For one-dimensional flows, see~\cite{CDNP20}.
Global results for large radial data include~\cite{GXZ25,Zhang25,HMZ25}.
For far-field vacuum, see Cao--Li--Zhu~\cite{CLZ24} on an exterior
domain, Chen--Zhang--Zhu~\cite{CZZ25} for linear viscosities and
Huang--Li~\cite{HL26} for superlinear BD viscosities.

On the three-dimensional BD curve with $1<\gamma<6\alpha-3$,
Lei~\cite[Theorems~1.1 and~1.3]{lei2026a} treated $0.67661<\alpha<1$.
In $\R^3$ with positive far-field density, Chen--Zhang--Zhu~\cite[Theorem~2.2]{chen2026}
proved global existence for $7-2\sqrt{10}<\alpha<1$ in this pressure
range, with density bounds on each finite time interval.
Lei--Liang~\cite[Theorem~1.3]{lei2026b} obtained uniform density bounds
and convergence on both domains. On the no-slip ball,
Huang--Meng~\cite[Theorem~1.1 and Remark~1.3]{HM26} covered
$2/3<\alpha\le1$, $1<\gamma\le6\alpha-3$, and certain non-power laws.

Beyond the BD relation, radial results in two dimensions cover constant
shear and power-law bulk viscosity~\cite{HSYY24,JZ26} and the full range
$b\ge-a$ for a common exponent~\cite{li2026}. In three dimensions,
Fan--Huang--Ni~\cite{FHN26} assumed small low-order norms and $\alpha$
near $1$ in the Cauchy problem. Du--Guo--Xu~\cite{DGX26} treated a
bounded domain with slip boundary conditions, a large potential force
and sufficiently large initial density.

Allowing $b/a$ to vary changes the equation for the effective velocity
$w$. By \eqref{eq:w-transport}, its material derivative contains the term
\[
 \frac{2[b/a-2(\alpha-1)]}{2+b/a}\,\frac{u}{r}(w-u).
\]
The BD relation cancels this term. For general physical viscosities,
one must control its effect on the density near the centre.

Which physically admissible viscosities give a global positive strong
solution for \emph{every} compatible radial $H^3$ initial state with
density bounded away from zero? Under \eqref{eq:coeff}, the answer
depends on $a$ and $b$ only through their ratio. The necessary and
sufficient condition is
\begin{equation}\label{eq:threshold}
 -\frac{2}{3}\le\frac{b}{a}\le f(\alpha) \triangleq\frac{2(3-2\alpha)}{3(2\alpha-1)} .
\end{equation}
Theorems~\ref{thm:strong} and~\ref{thm:cav-h3} establish this criterion
on both domains. The counterexamples above the threshold work for
every $\gamma\ge1$.

\subsection{Initial data and main results}

On the ball our radial initial data satisfy
\begin{equation}\label{eq:data-ball}
\begin{gathered}
 \rho_0,\mathbf{U}_0\in H^3(B_R),\qquad \inf_{B_R}\rho_0\ge m_0>0,\qquad \mathbf{U}_0\in H^1_0(B_R),\\
 \rho_0^{-1}\bigl(\diver S(\rho_0,\mathbf{U}_0)-\nabla P(\rho_0)\bigr)
               -\mathbf{U}_0\cdot\nabla \mathbf{U}_0\in H^1_0(B_R).
\end{gathered}
\end{equation}
The last condition requires $\mathbf U_t(0)$ to vanish at the wall.
For radial fields it reads
\[
 (2a+b)\rho_0(R)^{\alpha-1}
 \left(u_0''(R)+\frac{2}{R}u_0'(R)
            +\alpha(\log\rho_0)'(R)u_0'(R)\right)
      = P'(\rho_0(R))(\log\rho_0)'(R).
\]
In the whole space we assume
\begin{equation}\label{eq:data-whole}
 \rho_0-\bar\rho,\,\mathbf{U}_0\in H^3(\R^3),\qquad
 \inf_{\R^3}\rho_0\ge m_0>0 .
\end{equation}

\begin{definition}[Positive radial strong solution]\label{def:strong}
A radial pair $(\rho,\mathbf{U})$ is a \emph{positive strong solution} on $[0,T]$ if $\inf_{[0,T]\times\Omega}\rho>0$, it solves \eqref{eq:cns} almost everywhere with \eqref{eq:ibvp} or \eqref{eq:cauchy}, and
\begin{equation}\label{eq:strong-class}
\left\{
\begin{aligned}
&\rho-\bar\rho\in C([0,T];H^{3}(\Omega)),\qquad \rho_t\in C([0,T];H^{2}(\Omega)),\\
&\mathbf{U}\in C([0,T];H^{3}(\Omega)\cap H^1_0(\Omega))\cap L^{2}(0,T;H^{4}(\Omega)),\\
&\mathbf{U}_t\in C([0,T];H^1_0(\Omega))\cap L^{2}(0,T;H^{2}(\Omega)),\qquad \mathbf{U}_{tt}\in L^{2}(0,T;L^{2}(\Omega)).
\end{aligned}
\right.
\end{equation}
Here $H^1_0(\R^3)=H^1(\R^3)$ and $\bar\rho$ is the mean or far-field density. A solution is global if these conditions hold for every $T>0$.
\end{definition}

For fixed $a>0$, write $b_{\mathrm c}(\alpha)=a f(\alpha)$, where
$f$ is defined in \eqref{eq:threshold}.

Uniqueness is understood in the radial class. We write
$E_3(t)=\|\rho(t)-\bar\rho\|_{H^3(\Omega)}+\|\mathbf{U}(t)\|_{H^3(\Omega)}$.

We first prove that \eqref{eq:threshold} suffices for global existence
without any smallness assumption on the radial data. We also obtain
uniform bounds on the density and convergence to equilibrium in $H^3$
on both domains.

\begin{theorem}[Global strong solutions]\label{thm:strong}
Assume \eqref{eq:coeff} and \eqref{eq:threshold}.
For every radial initial pair satisfying \eqref{eq:data-ball} or
\eqref{eq:data-whole}, the problem \eqref{eq:cns}--\eqref{eq:constitutive}
with \eqref{eq:ibvp} or \eqref{eq:cauchy} admits a unique global
positive strong solution. It is classical for $t>0$. There are
constants $c,C>0$ and, on the ball, $\omega>0$, such that
\begin{equation}\label{eq:strong-conclusion}
\begin{gathered}
 c\le\rho(t,\mathbf{x})\le C,\quad t\ge0,\quad \mathbf{x}\in\overline\Omega,\\
 E_3(t)\le Ce^{-\omega t}\quad(\Omega=B_R),\qquad
 \sup_{t\ge0}E_3(t)\le C,\quad \lim_{t\to\infty}E_3(t)=0
      \quad(\Omega=\R^3).
\end{gathered}
\end{equation}
The bounds hold also when $b=b_{\mathrm c}(\alpha)$ and $\gamma=6\alpha-3$ simultaneously, including $(\alpha,\gamma)=(2/3,1)$.
\end{theorem}

We next prove sharpness. For each ratio above the threshold we
construct a flow whose expansion drives the density at the centre
to zero in finite time.

\begin{theorem}[Central cavitation for strong solutions]\label{thm:cav-h3}
Let $a,\kappa>0$, $2/3\le\alpha\le1$, $b>b_{\mathrm c}(\alpha)$ and $\gamma\ge1$. Set
\begin{equation}\label{eq:cavity-powers}
 A=\frac32+\frac{(2\alpha-1)(b-b_{\mathrm c}(\alpha))}{2(2a+b)}
 \in(3/2,2),\qquad k=\frac{3A}{2A-3}.
\end{equation}
For any $R,\bar\rho>0$, there exist radial data satisfying
\eqref{eq:data-ball} on $B_R(0)$ with mean density $\bar\rho$
and radial data satisfying \eqref{eq:data-whole} in $\R^3$ with
far-field density $\bar\rho$ such that, in both cases,
\[
 \rho_0(r)-\rho_0(0)\asymp r^A\qquad(r\downarrow0).
\]
Near the wall on the ball, or outside a compact set in $\R^3$,
the initial density is constant and the initial velocity vanishes.

For these data the maximal positive strong solution has finite
lifespan $T_*>0$ and satisfies
\begin{equation}\label{eq:rough-limits}
 \lim_{t\uparrow T_*}\rho(t,0)=0,\qquad
 \lim_{t\uparrow T_*}u_r(t,0)=+\infty .
\end{equation}
As $t\uparrow T_*$, the density converges uniformly on $\overline\Omega$
to a continuous profile $\rho_*$ that is positive for $r>0$ and satisfies
$\rho_*(r)\asymp r^k$ as $r\downarrow0$.
\end{theorem}

We give two applications. For power-law BD viscosities, the first
gives global existence and $H^3$ convergence on both domains.
On the ball, we recover the corresponding result of
Huang--Meng~\cite{HM26} and extend it to the isothermal case $\gamma=1$,
including $\alpha=2/3$.

\begin{corollary}[Power-law BD viscosities on the ball and in $\R^3$]\label{cor:HM}
Let $a,\kappa>0$, $2/3\le\alpha\le1$, $1\le\gamma\le6\alpha-3$
and $b=2a(\alpha-1)$. Every radial initial pair satisfying
\eqref{eq:data-ball} on $B_R$ or \eqref{eq:data-whole} in $\R^3$
generates a unique global positive strong solution, classical for $t>0$.
The bounds in \eqref{eq:strong-conclusion} hold, so $E_3(t)\to0$
on both domains. On the ball we have, in particular,
\begin{equation*}
 \|\rho(t)-\bar\rho\|_{W^{1,\infty}(B_R)}
       +\|\mathbf{U}(t)\|_{H^2(B_R)}\le C e^{-\omega t}.
\end{equation*}
\end{corollary}

\begin{proof}
Since $-2a/3\le2a(\alpha-1)\le0<b_{\mathrm c}(\alpha)$,
Theorem~\ref{thm:strong} applies on both domains. On the ball, the
last estimate follows from $H^3(B_R)\hookrightarrow W^{1,\infty}(B_R)$.
\end{proof}

The second application uses the pressure and viscosity laws of
Marche's two-dimensional shallow water model~\cite{Marche07,li2026}
on a flat bottom without rotation, bottom friction or capillarity.
In three dimensions this viscosity ratio exceeds the threshold.
We can then compute the order of vanishing of the terminal density.

\begin{corollary}[Three-dimensional analogue of Marche's viscous shallow water model]\label{cor:marche}
Let $a,\kappa>0$ and take
\[
 P(\rho)=\kappa\rho^2,\qquad \mu(\rho)=a\rho,\qquad \lambda(\rho)=2a\rho .
\]
On any ball $B_R(0)$ with no slip and in $\R^3$, we can choose compatible
radial $H^3$ data with density bounded away from zero and
$\rho_0(r)-\rho_0(0)\asymp r^{5/3}$ as $r\downarrow0$.
The mean or far-field density $\bar\rho>0$ is arbitrary.

For these data, vacuum forms in finite time at the centre alone.
The limits \eqref{eq:rough-limits} hold, and $\rho(t,\cdot)$ converges
uniformly as $t\uparrow T_*$ to a continuous profile $\rho_*$ satisfying
$\rho_*(r)\asymp r^{15}$ as $r\downarrow0$.
\end{corollary}

\begin{proof}
Here $\alpha=1$, $\gamma=2$ and $b/a=2>f(1)=2/3$ by \eqref{eq:threshold}.
Apply Theorem~\ref{thm:cav-h3} with $A=5/3$ and $k=15$
from \eqref{eq:cavity-powers}.
\end{proof}

\begin{remark}[Comparison on the BD curve]
For power laws, \cite[(1.2)]{HM26} uses $P=\rho^\gamma$ and
$\rho^\alpha$ as the coefficient of $\mathbb D\mathbf U$. Thus
$a=1/2$, $b=\alpha-1$ and $\kappa=1$ in our notation. For $2/3<\alpha\le1$ and $1<\gamma\le6\alpha-3$,
the wall condition in \cite[(1.8)]{HM26} agrees with \eqref{eq:data-ball}
since the wall density is positive. Corollary~\ref{cor:HM} thus gives
the decay in \cite[(1.9)]{HM26}.
On the ball, Theorem~\ref{thm:strong} gives exponential decay in $H^3$
for both unknowns even at $\gamma=1$. The non-power laws in~\cite{HM26}
lie outside \eqref{eq:constitutive}.
\end{remark}

\begin{remark}[Pressure range and decay in $\R^3$]
For $7-2\sqrt{10}<\alpha\le1$ on the BD curve, Lei--Liang~\cite[Theorem~1.3]{lei2026b}
allow $1<\gamma\le6\alpha-3+\eta_1$ on both domains, with $\eta_1>0$
depending on the parameters and the data. Our threshold is sharp in
$b$ for $1\le\gamma\le6\alpha-3$. The optimal pressure range for general
$b\le b_{\mathrm c}(\alpha)$ remains open. On $\R^3$,
\cite[(1.35)]{lei2026b} gives $\rho-\bar\rho\to0$ in $L^p$, $2<p<\infty$, with $\bar\rho=1$ in their normalization.
In \eqref{eq:strong-conclusion} both $\rho-\bar\rho$ and $\mathbf{U}$ tend to zero in $H^3$.
The low-frequency estimate after \eqref{eq:ws-mod-E} gives $L^2$ decay
without an $L^1$ assumption on the initial perturbation.
\end{remark}

\begin{remark}[Bulk and shear viscosities]
The ratio of bulk to shear viscosity is $b/a+2/3$. It ranges over
$[0,\infty)$ and equals $2\alpha-4/3$ on the BD curve.
Under \eqref{eq:coeff}, Theorems~\ref{thm:strong}
and~\ref{thm:cav-h3} give global solvability for all admissible radial data
if and only if
\[
 0\le\frac{\lambda(\rho)+2\mu(\rho)/3}{\mu(\rho)}
     =\frac{b}{a}+\frac{2}{3}\le\frac{4}{3(2\alpha-1)} .
\]
The lower bound expresses nonnegative dissipation. Above the sharp upper
bound, some data develop central vacuum in finite time even with strict
dissipation, while $(\bar\rho,0)$ remains stationary. Common rescaling of
the viscosities preserves the criterion. For $b>-2a/3$ the upper bound
reads $\alpha\le3(2a+b)/(2(2a+3b))$.
\end{remark}

\begin{remark}[Two types of degeneracy at $\alpha=2/3$]
For $\alpha=2/3$ and $\gamma=1$, Theorem~\ref{thm:strong} covers $-2a/3\le b\le10a/3$
and Theorem~\ref{thm:cav-h3} covers $b>10a/3$. At the BD value $b=-2a/3$ the coercivity constant in \cite[(2.9) and Remark~1.3]{HM26} vanishes, since
\eqref{eq:dissip-decomp} becomes
\[
 S(\rho,\mathbf{U}):\nabla \mathbf{U}=\frac{4a}{3}\rho^{2/3}(u_r-u/r)^2 .
\]
For $u=cr$ this expression vanishes. At this endpoint the isothermal
energy and the lower bound for $w$ yield $r\rho^{1/3}\to0$ uniformly
in time by \eqref{eq:rho-r3-vanish}. At $b=10a/3$ the physical
dissipation is coercive, but the weighted
form \eqref{eq:Q-visc} reduces to $3(u_r-u/r)^2$.
Proposition~\ref{prop:iso-weight} bounds the mean of $u/r$ on an adjacent annulus.
\end{remark}

\begin{remark}[Dependence on the space dimension]
On the disk and in the plane, Li~\cite[Theorems~1.1 and~1.2]{li2026}
proved global existence and uniqueness of strong solutions for all
compatible radial $H^3$ data with density bounded away from zero when
$1/2\le\alpha\le1$, $\gamma\ge1$ and $b\ge-a$. This is the full physical
range in two dimensions, where the bulk viscosity is $\lambda+\mu$.

On the disk, setting $a=1/2$, $b=\alpha-1$ and $\kappa=1$ recovers
the power laws of~\cite{HM26} for $1/2<\alpha\le1$ and $\gamma>1$.
The wall conditions in \cite[(1.12)]{li2026} and \cite[(1.8)]{HM26}
agree. The estimates in \cite[(1.14) and (1.16)]{li2026} imply the
density bounds and exponential decay in \cite[(1.9)]{HM26} by Sobolev
embedding. The argument of Lemma~\ref{lem:positive-time} also gives
classical regularity for $t>0$ in two dimensions.

For the coefficients in Corollary~\ref{cor:marche}, Li's theorem gives
global existence for all such data in two dimensions. The initial
profiles used in our three-dimensional construction cannot occur
in that class. Indeed, for a radial $H^3$ density in two dimensions,
Sobolev embedding and $\nabla\rho_0(0)=0$ give
$\rho_0(r)-\rho_0(0)=O(r^{1+\theta})$ for every $0<\theta<1$.
Choosing $\theta>A-1$ excludes the increment of order $r^A$ in
Theorem~\ref{thm:cav-h3}, in particular $r^{5/3}$.
\end{remark}

\begin{remark}[Central expansion and the order of vanishing]
Chen--Liu--Zhu~\cite[Theorem~1.1]{CLZ26} obtained $\rho(t,0)\to\infty$
for smaller viscosity exponents. For the BD case $a=1/2$, $b=\alpha-1$,
$\kappa=1$ and $\gamma>\alpha>1$ on the ball,
Huang--Li~\cite[Theorem~2.5]{HLsign26} proved that a uniform density
upper bound up to a finite time excludes interior vacuum, including at
the centre, for positive radial classical solutions. This holds for
any initial wall value $w_0(R)$ in \eqref{eq:idea}.
For $1<\alpha<11.7$, $2\alpha-1\le\gamma<3\alpha-1$, they proved global
existence for compatible positive radial data with $w_0(R)\ge0$ and constructed smooth compatible data with
positive density and $w_0(R)<0$ forming vacuum in finite time only at
the wall~\cite[Theorems~2.3 and~2.7]{HLsign26}.

The viscosities in Theorem~\ref{thm:cav-h3} are non-BD since $2/3\le\alpha\le1$ and $b>b_{\mathrm c}(\alpha)$.
For the ball data in \eqref{eq:rough-data}, $w_0(R)=0$ since $\rho_0$ is constant and $u_0$ vanishes near the wall.
On both domains the density remains bounded and the terminal vacuum set consists of the centre alone.
Since $\diver \mathbf{U}(t,0)=3u_r(t,0)$,
the continuity equation gives
\[
 3\int_0^t u_r(\tau,0)\,d\tau
     =\log\frac{\rho_0(0)}{\rho(t,0)}
     \longrightarrow+\infty \qquad(t\uparrow T_*).
\]
By \eqref{eq:cavity-powers}, as $b\downarrow b_{\mathrm c}(\alpha)$
with $a,\alpha$ fixed, $A$ decreases to $3/2$, the threshold for
square integrability of third derivatives, while $k\to\infty$.
\end{remark}

\subsection{Origin of the threshold}
To see how the upper bound on $b/a$ arises, set
$L=2a+b$, $s=1-\alpha$ and $h=2[b/a-2(\alpha-1)]/(2+b/a)$.
The mass $m(t,r)=\int_0^r\rho(t,y)y^2\,dy$ is constant along each
radial trajectory. By Lemma~\ref{lem:radial-energy}(2),
\begin{equation}\label{eq:idea}
 w=u+L\rho^{-s}(\log\rho)_r,\qquad
 \Dt(r^{-h}w)=-r^{-h}\left(\frac{hu^2}{r}+K(\rho)(w-u)\right),
\end{equation}
where $\Dt=\partial_t+u\partial_r$ and $K(\rho)=(\kappa\gamma/L)\rho^{\gamma-\alpha}$. Write $z_\pm=\max\{\pm z,0\}$ for a scalar $z$. Radial symmetry and the embedding of $H^3$ into $C^{1,1/2}$ give $w_0=O(r^{1/2})$. If $h>0$ and $\rho$ is bounded above, completing the square in \eqref{eq:idea} and integrating along trajectories in the material core give
\[
 w_+\le Cr^h m^{-\lambda_w},\qquad \lambda_w=\frac{1}{3}\left(h-\frac{1}{2}\right)_+ .
\]
The BD cancellation occurs at $h=0$. For $h>0$,
Lemma~\ref{lem:canonical-comparisons}(1) gives $m\ge cr^3$ when
$\lambda_w\le s$. Substituting the formula for $h$ gives the upper
bound in \eqref{eq:threshold},
\[
 h\le\frac12+3(1-\alpha)
 \quad\Longleftrightarrow\quad
 \frac{b}{a}\le f(\alpha) .
\]

At $\alpha=2/3$ the upper density bound uses \eqref{eq:rho-r3-vanish}
when $h=0$. For $0<h<1/4$ the isothermal energy controls the
time-dependent weight in \eqref{eq:corner-moving}. For $1/4\le h\le3/2$
we split the pressure according to the size of $r\rho^{1/3}$ in
\eqref{eq:iso-cut}.

Above the threshold, the exponent $A$ in \eqref{eq:cavity-powers}
satisfies $A=1+h-3\lambda_0$ with $\lambda_0=s+A/k>s$.
The initial density increment has order $r^A$ and belongs locally to
$H^3$ since its third derivatives are $O(r^{A-3})$ and
$\int_0^1 r^{2A-4}\,dr<\infty$. We prescribe
$m^{\lambda_0}r^{-h}(w_0-u_0)$ near zero as a positive periodic
function of $\log m$. This controls the product of the density slope
and the slope of the upper velocity barrier.
Section~\ref{sec:prelim} develops local existence and conditional estimates. Section~\ref{sec:apriori} bounds the density. Section~\ref{sec:cond-restart} proves Theorem~\ref{thm:strong}, and Section~\ref{sec:rough-cavity} proves Theorem~\ref{thm:cav-h3}.
\section{Radial equations and local well-posedness}\label{sec:prelim}

\subsection{Energy and effective velocity}\label{a:setup}
We assume \eqref{eq:data-ball} or \eqref{eq:data-whole} and use Definition~\ref{def:strong}.
Unless otherwise stated, $c,C$ may vary and depend only on the data, domain and coefficients.
Bounds obtained by compactness or contradiction are for each fixed initial pair. We do not claim uniformity of these bounds over bounded sets of data.

Write $R_\Omega=R$ on the ball and $R_\Omega=\infty$ in $\R^3$. Set
\begin{equation}\label{eq:coefficients}
\begin{gathered}
L=2a+b,\qquad \beta=b/L\in[-1/2,1),\qquad s=1-\alpha,\qquad q_\alpha=2\alpha-1,\\
h=2-2\alpha(1-\beta)\in[-1,2),\qquad \sigma=2-h=\frac{4a\alpha}{L},\\
\nu(\rho)=L\rho^{-s},\qquad K(\rho)=\frac{P'(\rho)}{\nu(\rho)}
 =\frac{\kappa\gamma}{L}\rho^{\gamma-\alpha}.
\end{gathered}
\end{equation}
Then $h-2\beta=2s(1-\beta)\ge0$. The function $h$ increases strictly with $b$, vanishes on the BD curve and satisfies
\begin{equation}\label{eq:h-threshold}
 b\le b_{\mathrm c}(\alpha)\quad\Longleftrightarrow\quad h\le\frac{1}{2}+3s.
\end{equation}
Radial integrals omit the factor $4\pi$ unless otherwise indicated.

For a radial pair with $(\rho-\bar\rho,\mathbf{U})\in H^3(\Omega)\times H^3(\Omega)$ and $\inf_\Omega\rho>0$, set $\mathcal S(\mathbf{U})=2a\mathbb D \mathbf{U}+b(\diver \mathbf{U})I_3$ and
\begin{equation}\label{eq:F-alpha}
\mathbf{F}_{\alpha}(\rho,\mathbf{U}) = -\mathbf{U}\cdot\nabla \mathbf{U} + \bigl(\alpha\rho^{\alpha-1}\mathcal{S}(\mathbf{U}) - P'(\rho)I_3\bigr)\nabla\log\rho.
\end{equation}
By \eqref{eq:radial-ansatz}, $\nabla\times\mathbf U=0$, so $\nabla\diver\mathbf U=\Delta\mathbf U$. Dividing $\eqref{eq:cns}_2$ by $\rho$ gives
\begin{equation}\label{eq:parabolic-U}
\mathbf{U}_t = \nu(\rho)\Delta \mathbf{U} + \mathbf{F}_{\alpha}(\rho,\mathbf{U}).
\end{equation}

In particular, the last condition in \eqref{eq:data-ball} requires $\nu(\rho_0)\Delta \mathbf{U}_0+\mathbf{F}_\alpha(\rho_0,\mathbf{U}_0)\in H^1_0(B_R)$. Combining the two equations in \eqref{eq:cns} gives
\begin{equation}\label{eq:cons-mom}
(\rho \mathbf{U})_t + \diver(\rho \mathbf{U}\otimes \mathbf{U}) + \nabla P(\rho) = \diver S(\rho,\mathbf{U}).
\end{equation}
By \eqref{eq:radial-ansatz}, $\diver \mathbf{U}=r^{-2}\partial_r(r^2u)=u_r+2u/r$. The only nonzero components of \eqref{eq:stress} in spherical coordinates are
\begin{equation}\label{eq:radial-stress}
\sigma_{rr} = \rho^{\alpha}\left(L u_r + 2b\frac{u}{r}\right),\qquad
\sigma_{\vartheta\vartheta} = \sigma_{\varphi\varphi} = \rho^{\alpha}\left(b u_r + 2(a+b)\frac{u}{r}\right).
\end{equation}
With the material derivative $\Dt = \partial_t + u\partial_r$, \eqref{eq:cns} reduces on $r>0$ to
\begin{equation}\label{eq:radial-sys}
\left\{
\begin{aligned}
&\rho_t + (\rho u)_r + \frac{2}{r}\rho u = 0,\\
&\rho \Dt u + \partial_r P(\rho) = L\partial_r\left(\rho^{\alpha}\left(u_r+\frac{2u}{r}\right)\right) - 4a(\rho^{\alpha})_r\frac{u}{r}.
\end{aligned}
\right.
\end{equation}
Define the effective velocity, radial mass and energy by
\begin{equation}\label{eq:defs-basic}
\begin{gathered}
w = u + \nu(\rho)(\log\rho)_r = u + L\rho^{\alpha-2}\rho_r,\qquad m(t,r) = \int_{0}^{r}\rho(t,y)y^{2}\,dy,\\
E(t)=\int_{\Omega}\left(\frac{1}{2}\rho|\mathbf{U}|^2+\mathcal H(\rho)\right)\,d\mathbf{x},
\end{gathered}
\end{equation}
where
\begin{equation}\label{eq:rel-pot}
\mathcal{H}(\rho) =
\begin{cases}
\frac{\kappa}{\gamma-1}\bigl(\rho^{\gamma}-\bar\rho^{\gamma}-\gamma\bar\rho^{\gamma-1}(\rho-\bar\rho)\bigr), & \gamma>1,\\
\kappa\left(\rho\log\frac{\rho}{\bar\rho}-\rho+\bar\rho\right), & \gamma=1.
\end{cases}
\end{equation}
Since $m_r=\rho r^2>0$ for $r>0$, the map $r\mapsto m(t,r)$ has
an inverse, denoted by $r(t,m)$. In mass coordinates we write $g(t,m)$
for $g(t,r(t,m))$.
By \eqref{eq:strong-class}, radial symmetry and $H^3(\Omega)\subset C^{1,1/2}(\overline\Omega)$~\cite{Evans10},
$u(t,0)=\rho_r(t,0)=0$. Thus $u=O_T(r)$, $u_r=O_T(1)$ and $\rho_r,w=O_T(r^{1/2})$ near zero, uniformly on $[0,T]$.
On each compact radial interval $I$ away from zero, \eqref{eq:strong-class} gives $u_t,u_{rr},w_t,w_r\in C([0,T];H^1(I))$. By the one-dimensional Sobolev embedding these derivatives are jointly continuous, so we may argue pointwise along characteristics and at contact points.

\pagebreak[3]
\begin{lemma}\label{lem:radial-energy}
Assume $a,\kappa>0$, $2/3\le\alpha\le1$, $b\ge-2a/3$, and $\gamma\ge1$, and let $(\rho,\mathbf{U})$ be a positive strong solution on $[0,T]\times\Omega$.
\begin{enumerate}[label=(\arabic*),leftmargin=2em]
\item For $0\le t\le T$,
\begin{equation}\label{eq:energy-id}
\begin{aligned}
&E(t)+4\pi\int_0^t\mathscr D(\tau)\,d\tau=E(0),\\
&\mathscr D(t) = \int_{0}^{R_{\Omega}}\rho^{\alpha}\left[\frac{4a}{3}\left(u_r-\frac{u}{r}\right)^{2}+\left(\frac{2a}{3}+b\right)\left(u_r+\frac{2u}{r}\right)^{2}\right]r^{2}\,dr.
\end{aligned}
\end{equation}
When $b>-\frac{2}{3}a$, there exists $c>0$ depending only on $a,b$ such that
\begin{equation*}
\int_{0}^{R_{\Omega}}\rho^{\alpha}\left(u_r^{2}+\frac{u^{2}}{r^{2}}\right)r^{2}\,dr \le c^{-1}\mathscr D(t).
\end{equation*}
\item For $r>0$, $m_t=-\rho u r^{2}$, $m_r=\rho r^{2}$, and $\Dt m=0$, while $w$ satisfies
\begin{equation}\label{eq:w-transport}
\Dt w - h\frac{u}{r}w + K(\rho)w = K(\rho)u - h\frac{u^{2}}{r},
\end{equation}
or equivalently
\begin{equation}\label{eq:w-weighted}
\Dt\bigl(r^{-h}w\bigr) + K(\rho)\,r^{-h}w = K(\rho)\,r^{-h}u - h\,r^{-h-1}u^{2}.
\end{equation}
Moreover, $\eqref{eq:radial-sys}_2$ admits the expanded form
\begin{equation}\label{eq:u-expanded}
u_t + u u_r - \nu(\rho)\left(u_{rr}+\frac{2u_r}{r}-\frac{2u}{r^{2}}\right) = \left[\alpha\left(u_r + 2\beta\frac{u}{r}\right) - K(\rho)\right](w-u).
\end{equation}
\item If $\Omega=B_R(0)$ and $m_*>0$, there is a constant $C_{m_*}>0$ depending only on $R$, $a$, $b$, $\kappa$, $\alpha$, $\gamma$, $E(0)$, $\bar\rho$, $\|\rho_0\|_{L^{\infty}(B_R)}$, and $m_*$ such that
\begin{equation}\label{eq:mass-cap-ball}
\rho(t,r)\le C_{m_*}\qquad \text{whenever }0\le t\le T\text{ and }m(t,r)\ge m_*.
\end{equation}
Taking $m_*=m(0,R)$ gives
\begin{equation}\label{a:R.3}
 \rho(t,R)\le M_{\mathrm{wall}}
\end{equation}
with $M_{\mathrm{wall}}$ independent of $T$ and of $\inf_{[0,T]\times B_R}\rho$.
\end{enumerate}
\end{lemma}

\begin{proof}
By \eqref{eq:rel-pot}, $\mathcal H''(\rho)=P'(\rho)/\rho$ and $\rho\mathcal H'(\rho)-\mathcal H(\rho)=P(\rho)-P(\bar\rho)$. Thus $\eqref{eq:cns}_1$ gives $\Dt\mathcal H'(\rho)=-P'(\rho)\diver \mathbf{U}$ and
\begin{equation}\label{eq:rel-pot-bal}
\partial_t\mathcal{H}(\rho) + \diver\bigl(\mathcal{H}(\rho)\mathbf{U}\bigr) = -\bigl(P(\rho)-P(\bar\rho)\bigr)\diver \mathbf{U}.
\end{equation}
We test $\eqref{eq:cns}_2$ with $\mathbf{U}$ and add \eqref{eq:rel-pot-bal}, using radial cutoffs on $\R^3$. Integration by parts gives
\begin{align*}
\frac{d}{dt}\int_{\Omega}\left(\frac{1}{2}\rho|\mathbf{U}|^{2}+\mathcal{H}(\rho)\right)\,d\mathbf{x}
={}& \int_{\Omega}\bigl(-\nabla P(\rho)+\diver S(\rho,\mathbf{U})\bigr)\cdot \mathbf{U}\,d\mathbf{x} - \int_{\Omega}\bigl(P(\rho)-P(\bar\rho)\bigr)\diver \mathbf{U}\,d\mathbf{x}\\
={}&-\int_\Omega S(\rho,\mathbf{U}):\nabla \mathbf{U}\,d\mathbf{x}=-4\pi\mathscr D(t).
\end{align*}
The flux at the origin vanishes since $u=O_T(r)$. Substituting $|\mathbb D \mathbf{U}|^2=u_r^2+2(u/r)^2$ and $\diver \mathbf{U}=u_r+2u/r$ in \eqref{eq:dissip-decomp} gives \eqref{eq:energy-id}. Both squares have positive coefficients if $b>-2a/3$.

Integrating $\eqref{eq:radial-sys}_1$ against $r^2$ in the radial variable gives $m_t=-\rho ur^2$, hence $\Dt m=0$.
Thus $r_t=u$ and $r_m=(\rho r^2)^{-1}$ for $m>0$, and differentiation
at fixed mass agrees with $\Dt$. Since $\partial_r\Dt=\Dt\partial_r+u_r\partial_r$, we have
\begin{equation}\label{eq:Dt-logrho}
\begin{aligned}
\rho\Dt\bigl(\nu(\rho)(\log\rho)_r\bigr)
={}& L\rho\Dt(\rho^{\alpha-2}\rho_r)\\
={}& L\rho^{\alpha-1}\bigl(\partial_r\Dt\rho - u_r\rho_r\bigr) + L(\alpha-2)\rho^{\alpha-2}\rho_r\Dt\rho\\
={}& -L\partial_r\left(\rho^{\alpha}\left(u_r+\frac{2u}{r}\right)\right) + 2L\rho^{\alpha-1}\rho_r\frac{u}{r}.
\end{aligned}
\end{equation}
Adding $\eqref{eq:radial-sys}_2$ to \eqref{eq:Dt-logrho} gives $\rho\Dt w+P_r=h\rho(u/r)(w-u)$ since $2L-4a\alpha=hL$. Now $P_r/\rho=K(\rho)(w-u)$ gives \eqref{eq:w-transport} and multiplication by $r^{-h}$ gives \eqref{eq:w-weighted}. Substituting $L\rho^{\alpha-2}\rho_r=w-u$ in $\eqref{eq:radial-sys}_2$ yields \eqref{eq:u-expanded}.

For part (3) on $B_R(0)$, define
\begin{equation}\label{eq:H-prim}
H(t,r) = \frac{L}{\alpha}r^{\sigma}\rho(t,r)^{\alpha} - \int_{r}^{R}\rho(t,y)u(t,y)y^{\sigma}\,dy + 4a\int_{r}^{R}\rho(t,y)^{\alpha}y^{\sigma-1}\,dy.
\end{equation}
Since $L\sigma/\alpha=4a$, we have $H_r=\rho w r^\sigma$. By $\eqref{eq:radial-sys}_1$ and \eqref{eq:w-transport},
\begin{equation*}
\partial_r(\Dt H)
= \Dt(\rho w r^{\sigma}) + u_r\rho w r^{\sigma}
= \rho r^{\sigma}\left(\Dt w + (\sigma-2)\frac{u}{r}w\right)
= -r^{\sigma}P_r - h\rho u^{2}r^{\sigma-1}.
\end{equation*}
Since $u(t,R)=0$, $\Dt H(t,R)=-LR^\sigma\rho^\alpha(t,R)u_r(t,R)$. Integrating from $r$ to $R$ and integrating $P_r$ by parts yields
\begin{equation}\label{eq:DtH-ball}
\begin{aligned}
\MoveEqLeft[2]\Dt H(t,r) + r^{\sigma}P(\rho(t,r)) + \sigma\int_{r}^{R}P(\rho(t,y))y^{\sigma-1}\,dy\\
={}& h\int_{r}^{R}\rho(t,y)u(t,y)^{2}y^{\sigma-1}\,dy - R^{\sigma}\bigl(L\rho^{\alpha}u_r - P(\rho)\bigr)(t,R).
\end{aligned}
\end{equation}
Set $Y_H(t,r)=H(t,r)-\bar H(t)$, where
\begin{equation*}
\bar H(t) = \frac{3}{R^{3}}\int_{0}^{R}H(t,y)y^{2}\,dy,\qquad
\bar H'(t) = \frac{3}{R^{3}}\int_{0}^{R}\bigl(\Dt H - \rho u w y^{\sigma}\bigr)y^{2}\,dy.
\end{equation*}
Subtracting $\bar H'$ from \eqref{eq:DtH-ball} eliminates the boundary term. Changing the order of integration gives
\begin{equation}\label{eq:DtY-ball}
\begin{aligned}
\MoveEqLeft[2]\Dt Y_H(t,r) + r^{\sigma}P(\rho(t,r)) + \sigma\int_{r}^{R}P(\rho(t,y))y^{\sigma-1}\,dy\\
={}& h\int_{r}^{R}\rho u^{2}y^{\sigma-1}\,dy + \frac{3}{R^{3}}\int_{0}^{R}\rho u w y^{\sigma+2}\,dy\\
&\quad + \frac{1}{R^3}\int_0^R\bigl((3+\sigma)P(\rho)-h\rho u^2\bigr)y^{\sigma+2}\,dy.
\end{aligned}
\end{equation}
Using $\rho w=\rho u+(L/\alpha)(\rho^\alpha)_r$, integration by parts, Cauchy--Schwarz and \eqref{eq:energy-id}, we obtain
\begin{align*}
\left|\int_{0}^{R}\rho u w y^{\sigma+2}\,dy\right|
={}& \left|\int_{0}^{R}\rho u^{2}y^{\sigma+2}\,dy - \frac{L}{\alpha}\int_{0}^{R}\rho^{\alpha}\left[\left(u_y-\frac{u}{y}\right)+(\sigma+3)\frac{u}{y}\right]y^{\sigma+2}\,dy\right|\\
\le{}& C E(0) + C\mathscr D(t)^{1/2}\left(\int_{0}^{R}\rho^{\alpha}y^{2\sigma+2}\,dy\right)^{1/2} + C\left|\int_{0}^{R}\rho^{\alpha}u y^{\sigma+1}\,dy\right|\\*
\le{}& C\bigl(1+\mathscr D(t)^{1/2}\bigr),
\end{align*}
where we used mass conservation, $0<2\alpha-1\le\alpha\le1$ and the factorizations
\begin{equation*}
\rho^{\alpha}|u|y^{\sigma+1}
= \begin{cases}
(\rho^{1/2}|u|y)(\rho^{\alpha-1/2}y^{\sigma}), & h\le 0\ (\sigma\ge 2),\\
(\rho^{\alpha/2}|u|)(\rho^{\alpha/2}y^{\sigma+1}), & b>-\frac{2}{3}a.
\end{cases}
\end{equation*}
By \eqref{eq:energy-id} and Fubini's theorem, the last integral in \eqref{eq:DtY-ball} and $|\bar H(t)|$ are bounded by $C$.

Since $\mathcal H(y)/y\to\infty$ as $y\to\infty$, \eqref{eq:energy-id} gives $r\ge r_*>0$ whenever $m(t,r)\ge m_*$, with $r_*$ depending only on $m_*$, $E(0)$ and the fixed parameters. For $r\ge r_*$, \eqref{eq:H-prim} gives $Y_H=(L/\alpha)r^\sigma\rho^\alpha+O_{m_*}(1)$. Thus
\[
 r^\sigma P(\rho)\ge cY_{H,+}^{\gamma/\alpha}-C_{m_*}\ge cY_{H,+}-C_{m_*}.
\]
Using this in \eqref{eq:DtY-ball} gives $\Dt Y_{H,+}+cY_{H,+}\le C_{m_*}(1+\mathscr D^{1/2})$. Along a trajectory of mass $m\ge m_*$, Cauchy--Schwarz and \eqref{eq:energy-id} yield
\begin{align*}
Y_{H,+}\bigl(t,r(t,m)\bigr)
\le{}& e^{-ct}Y_{H,+}\bigl(0,r(0,m)\bigr) + C_{m_*}\int_{0}^{t}e^{-c(t-\tau)}\bigl(1+\mathscr D(\tau)^{1/2}\bigr)\,d\tau\\
\le{}& C_{m_*}\bigl(1+\|\rho_0\|_{L^\infty(B_R)}^\alpha\bigr)+C_{m_*}(2c)^{-1/2}E(0)^{1/2},
\end{align*}
which proves \eqref{eq:mass-cap-ball} and \eqref{a:R.3}.
\end{proof}

\subsection{Estimates outside a material sphere}

In $\R^3$ we estimate the boundary stress by averaging over the outer radius.

\begin{lemma}\label{lem:exterior}
Assume $a,\kappa>0$, $2/3\le\alpha\le1$, $b\ge-2a/3$, and $\gamma\ge1$, and let $(\rho,\mathbf{U})$ be a positive strong solution on $[0,T]\times\R^{3}$ with data satisfying \eqref{eq:data-whole}. There exist constants $R_*>0$, $C_*>0$, and a mass label $m_2>0$, depending only on $(a,b,\kappa,\alpha,\gamma,\bar\rho)$ and the initial data, and independent of $T$ and $\inf_{[0,T]\times\R^{3}}\rho$, with the following properties.
\begin{enumerate}[label=(\arabic*),leftmargin=2em]
\item For all $0\le t\le T$ and $r\ge R_*$,
\begin{equation}\label{eq:ext-band}
|\rho(t,r)^{\alpha}-\bar\rho^{\alpha}|\le C_* r^{-1/2},\qquad \frac{\bar\rho}{2}\le\rho(t,r)\le 2\bar\rho.
\end{equation}
\item The radius $R_2(t)=r(t,m_2)$ satisfies $R_*<R_-\le R_2(t)\le R_+<\infty$ for fixed $R_-,R_+$. Moreover,
\begin{equation}\label{eq:ext-traces}
\begin{gathered}
Q_{\mathrm{ext}}(t)=\sup_{r\ge R_*}|u(t,r)|,\qquad \int_0^T Q_{\mathrm{ext}}(\tau)^2\,d\tau\le C,\\
\sup_{0\le t\le T}\sup_{r\ge R_2(t)}\bigl(|u(t,r)|+|w(t,r)|+|(\log\rho)_r(t,r)|\bigr)\le C,\\
\sup_{0\le t\le T}\|\nabla\log\rho(t)\|_{L^{q}(\{|\mathbf{x}|\ge R_2(t)\})}\le C_q\qquad \text{for every fixed }q\in(2,\infty),
\end{gathered}
\end{equation}
where $C_q>0$ depends only on $q$, the parameters, and the initial data.
\item For any fixed $B_0>4R_{+}$,
\begin{equation*}
\int_{0}^{T}\int_{B_0/4}^{B_0}w(\tau,r)^{2}\,dr\,d\tau \le C_{B_0}.
\end{equation*}
\end{enumerate}
\end{lemma}

\begin{proof}
For $f_0(y)=y,y^\alpha$ or $P(y)$, the quadratic behaviour of $\mathcal H$ near $\bar\rho$ and its growth at infinity give $|f_0(y)-f_0(\bar\rho)|\le C(\mathcal H(y)^{1/2}+\mathcal H(y))$ for $y\ge0$. Hence \eqref{eq:energy-id} and Cauchy--Schwarz give
\begin{equation}\label{eq:ext-mass-dev}
\left|m(t,r)-\frac{\bar\rho}{3}r^{3}\right| \le \int_{0}^{r}|\rho(t,y)-\bar\rho|y^{2}\,dy \le C E(0)^{1/2}r^{3/2} + C E(0).
\end{equation}
Given $m>0$, set $\ell_m=(3m/\bar\rho)^{1/3}$. For $\ell_m$ above a fixed threshold $\ell_0\ge 1$, \eqref{eq:ext-mass-dev} forces $\frac{1}{2}\ell_m<r(t,m)<2\ell_m$ for all $t\in[0,T]$. For $B\in[3\ell_m,4\ell_m]$, set
\begin{equation*}
H_B(t,r) = \frac{L}{\alpha}r^{\sigma}\bigl(\rho(t,r)^{\alpha}-\bar\rho^{\alpha}\bigr)
- \int_{r}^{B}\rho(t,y)u(t,y)y^{\sigma}\,dy
+ 4a\int_{r}^{B}\bigl(\rho(t,y)^{\alpha}-\bar\rho^{\alpha}\bigr)y^{\sigma-1}\,dy.
\end{equation*}
At $r=B$, $H_{B,r}=\rho w r^\sigma$ and $\partial_t\rho^\alpha=-\alpha\rho^\alpha\diver \mathbf{U}-u(\rho^\alpha)_r$ give $\Dt H_B(t,B)=B^\sigma(-L\rho^\alpha\diver \mathbf{U}+\rho u^2)(t,B)$. Since $\partial_r(\Dt H_B)=-r^\sigma P_r-h\rho u^2r^{\sigma-1}$ as in the proof of \eqref{eq:DtH-ball}, integration by parts over $(r,B)$ yields
\begin{equation}\label{eq:DtHB}
\begin{aligned}
\MoveEqLeft[2]\Dt H_B + r^{\sigma}\bigl(P(\rho)-P(\bar\rho)\bigr) + \sigma\int_{r}^{B}\bigl(P(\rho)-P(\bar\rho)\bigr)y^{\sigma-1}\,dy\\
={}& h\int_{r}^{B}\rho u^{2}y^{\sigma-1}\,dy
+ B^{\sigma}\bigl(P(\rho)-P(\bar\rho)-L\rho^{\alpha}\diver \mathbf{U}+\rho u^{2}\bigr)(t,B).
\end{aligned}
\end{equation}
Fix a nonnegative $\psi\in C_{c}^{\infty}((3,4))$ with unit integral, and define
\begin{equation*}
Y_{\ell_m}(t) = \ell_m^{-\sigma}\int_{3\ell_m}^{4\ell_m}H_B(t,r(t,m))\ell_m^{-1}\psi(B/\ell_m)\,dB.
\end{equation*}
Applying \eqref{eq:energy-id}, Cauchy--Schwarz, $\diver \mathbf{U}=(u_r-u/r)+3u/r$, and \eqref{eq:DtHB} yields
\begin{align*}
\left|Y_{\ell_m}(t)-\frac{L}{\alpha}\left(\frac{r(t,m)}{\ell_m}\right)^{\sigma}(\rho^{\alpha}-\bar\rho^{\alpha})\right|
\le{}& C\ell_m^{-2}\int_{\ell_m/2}^{4\ell_m}\rho|u|y^2\,dy
      +C\ell_m^{-3}\int_{\ell_m/2}^{4\ell_m}|\rho^\alpha-\bar\rho^\alpha|y^2\,dy\\
\le{}& C\ell_m^{-1/2},\\
\left|Y_{\ell_m}'(t)+\left(\frac{r(t,m)}{\ell_m}\right)^{\sigma}\bigl(P(\rho)-P(\bar\rho)\bigr)\right|
\le{}& C\ell_m^{-3}\int_{\ell_m/2}^{4\ell_m}
       \bigl(|P(\rho)-P(\bar\rho)|+\rho u^2\bigr)y^2\,dy\\
 &\quad +C\ell_m^{-3}\int_{\ell_m/2}^{4\ell_m}
       \rho^\alpha\left(\left|u_y-\frac{u}{y}\right|+\frac{|u|}{y}\right)y^2\,dy\\
\le{}& C\ell_m^{-3/2}\bigl(1+\mathscr D(t)^{1/2}\bigr),
\end{align*}
where the left sides are evaluated at $r=r(t,m)$. For the term with $|u|/y$ we used $\rho^\alpha |u|y=(\rho^{1/2}|u|y)\rho^{\alpha-1/2}$, also when $b=-2a/3$, and the bound from \eqref{eq:ext-mass-dev},
\begin{equation*}
\int_{\ell_m/2}^{4\ell_m}\bigl(\rho+\rho^{\alpha}+\rho^{2\alpha-1}\bigr)y^{2}\,dy \le C\ell_m^{3}.
\end{equation*}
The differences $P(\rho)-P(\bar\rho)$ and $\rho^\alpha-\bar\rho^\alpha$ have the same sign and $|P(\rho)-P(\bar\rho)|\ge c|\rho^\alpha-\bar\rho^\alpha|$. Thus, for $C_0$ large, $W_{\ell_m}=(|Y_{\ell_m}|-C_0\ell_m^{-1/2})_+$ satisfies $W_{\ell_m}'+cW_{\ell_m}\le C\ell_m^{-3/2}(1+\mathscr D^{1/2})$. Integration from $r$ to infinity gives $|\rho_0(r)-\bar\rho|\le Cr^{-1/2}\|\nabla\rho_0\|_{L^2(\R^3)}$, so $W_{\ell_m}(0)\le C\ell_m^{-1/2}$. By \eqref{eq:energy-id},
\begin{equation*}
W_{\ell_m}(t)
\le e^{-ct}W_{\ell_m}(0) + C\ell_m^{-3/2}\int_{0}^{t}e^{-c(t-\tau)}\bigl(1+\mathscr D(\tau)^{1/2}\bigr)\,d\tau
\le C\ell_m^{-1/2},
\end{equation*}
which yields \eqref{eq:ext-band} for $R_*$ sufficiently large.

For $r\ge R_*$, integration of $(u/y)_y$ and \eqref{eq:ext-band} give
\begin{align*}
 \left|\frac{u(t,r)}{r}\right|
 \le{}& \int_r^\infty\left|u_y-\frac{u}{y}\right|\frac{dy}{y}\\
 \le{}& \left(\int_r^\infty\rho^\alpha\left(u_y-\frac{u}{y}\right)^2 y^2\,dy\right)^{1/2}
       \left(\int_r^\infty\rho^{-\alpha}y^{-4}\,dy\right)^{1/2}\\
 \le{}& Cr^{-3/2}\mathscr D(t)^{1/2},
\end{align*}
so $Q_{\mathrm{ext}}^2\le C R_*^{-1}\mathscr D$. This proves the time integral bound in \eqref{eq:ext-traces} by \eqref{eq:energy-id}.
By \eqref{eq:ext-mass-dev}, choose $m_1,R_1$ so that $2R_*<r(t,m_1)<R_1$ for all $t$. Every path ending at $r\ge R_1$ stays outside $2R_*$. There $0<c_1\le K\le C_1$ and $|hu/r|\le c_1/2+CQ_{\mathrm{ext}}^2$. Integrating \eqref{eq:w-transport} along such paths yields
\begin{equation}\label{eq:ext-w-duhamel}
|w(t,r(t,m))|
\le C e^{-c_1 t/2}|w(0,r(0,m))| + C\int_{0}^{t}e^{-c_1(t-\tau)/2}\bigl(Q_{\mathrm{ext}}(\tau)+Q_{\mathrm{ext}}(\tau)^{2}\bigr)\,d\tau \le C,
\end{equation}
uniformly for $r\ge R_1$. Applying Young's convolution inequality~\cite{HLP52} to \eqref{eq:ext-w-duhamel} yields
\begin{equation*}
\left(\int_{0}^{T}\sup_{r\ge R_1}w(\tau,r)^{2}\,d\tau\right)^{1/2}
\le C + C\|Q_{\mathrm{ext}}\|_{L^{2}(0,T)} + C\|Q_{\mathrm{ext}}^{2}\|_{L^{1}(0,T)} \le C.
\end{equation*}
Take a smooth cutoff $\chi_1=\eta_1^2$ equal to zero on $[0,R_1]$ and one on $[R_1+1,\infty)$.
For $1\le t\le T$ choose $t_0\in[t-1,t]$ with
$Q_{\mathrm{ext}}(t_0)\le\|Q_{\mathrm{ext}}\|_{L^2(0,T)}$.
For $t<1$ take $t_0=0$. On $[t_0,t]$ set
\[
 B(\tau)=C_0+C_1\int_{t_0}^\tau (1+Q_{\mathrm{ext}}^2)\,ds,
 \qquad C_0>Q_{\mathrm{ext}}(t_0)
\]
with $C_0$ independent of $t,T$. At a first contact of
$\varsigma\chi_1 u$ with $B$ from below, $\varsigma=\pm1$, the radius
is finite and exceeds $R_1$ by uniform decay at infinity on compact
time intervals. There
\[
 \chi_1|u_r|=|\chi_{1,r}u|,\qquad
 \varsigma\chi_1u_{rr}\le(2\chi_{1,r}^2/\chi_1-\chi_{1,rr})|u|\le C|u|.
\]
Thus \eqref{eq:u-expanded}, \eqref{eq:ext-band} and \eqref{eq:ext-w-duhamel}
give $B'\le\varsigma\chi_1u_t\le C(1+Q_{\mathrm{ext}}^2)$, impossible
for $C_1>C$. Hence $|u(t,r)|\le B(t)\le C$ for $r\ge R_1+1$.
By \eqref{eq:ext-mass-dev} choose $m_2>m_1$ with $R_1+2\le R_-\le R_2(t)\le R_+$. Then \eqref{eq:ext-band} and \eqref{eq:defs-basic} bound $|(\log\rho)_r|$ there. The $L^2$ estimate in time obtained from \eqref{eq:ext-w-duhamel} gives (3).

For $m\ge m_2$ we now have $|Ku-hu^2/r|\le C|u|$. Apply
Minkowski's inequality in $dm$ to the integrating factor formula for
\eqref{eq:w-transport}, using the same damping as in \eqref{eq:ext-w-duhamel}.
With the norms taken over $(m_2,\infty)$, this gives
\[
 \|w(t)\|_{L^2(dm)}
 \le Ce^{-c_1t/2}\|w(0)\|_{L^2(dm)}
 +C\int_0^t e^{-c_1(t-\tau)/2}\|u(\tau)\|_{L^2(dm)}\,d\tau\le C
\]
by \eqref{eq:data-whole} and \eqref{eq:energy-id}. Interpolating
$w-u$ between $L^2(dm)$ and $L^\infty$ proves \eqref{eq:ext-traces},
since $dm=\rho r^2\,dr$, $(\log\rho)_r=(w-u)/\nu$ and \eqref{eq:ext-band} holds.
\end{proof}

\pagebreak[3]
\subsection{Local theory}\label{a:restart}

\begin{lemma}\label{lem:radial-elliptic}
Assume $a,\kappa>0$, $b\ge-\frac{2}{3}a$, $\frac{2}{3}\le\alpha\le 1$, and $\gamma\ge 1$.
\begin{enumerate}[label=(\arabic*),leftmargin=2em]
\item For every $\mathbf{Z}\in H^1_0(\Omega)$ and every radial density $\rho_1$ with $\inf_{\Omega}\rho_1=\underline{m}_0>0$,
\begin{equation}\label{a:A.3}
\begin{aligned}
\int_{\Omega}\rho_1^{\alpha}\mathcal{S}(\mathbf{Z}):\nabla \mathbf{Z}\,d\mathbf{x}
\ge{}& 2a\underline{m}_0^{\alpha}\int_{\Omega}\left|\mathbb{D}\mathbf{Z}-\frac{1}{3}(\diver \mathbf{Z})I_3\right|^{2}\,d\mathbf{x}\\
={}& a\underline{m}_0^{\alpha}\int_{\Omega}\left(|\nabla \mathbf{Z}|^{2}+\frac{1}{3}(\diver \mathbf{Z})^{2}\right)\,d\mathbf{x}
\ge c\|\nabla \mathbf{Z}\|_{L^{2}(\Omega)}^{2}.
\end{aligned}
\end{equation}
\item For every integer $p\ge0$ and $\mathbf{Z}\in H^1_0(\Omega)$ with $\Delta \mathbf{Z}\in H^p(\Omega)$,
\begin{equation}\label{a:A.2a}
\|\mathbf{Z}\|_{H^{p+2}(\Omega)} \le C_p\bigl(\|\Delta \mathbf{Z}\|_{H^{p}(\Omega)}+\|\mathbf{Z}\|_{L^{2}(\Omega)}\bigr).
\end{equation}
\item For a positive strong solution on $[0,T]\times\Omega$, set $\mathbf{A}=\mathbf{A}(\rho)=\nu(\rho)\nabla\log\rho$, $\mathbf{W}=\mathbf{U}+\mathbf{A}$, $\mathbf{V}=\Dt \mathbf{U}$ and $g=u/r$, with $g(t,0)=u_r(t,0)$. On vector fields we use $\Dt=\partial_t+\mathbf{U}\cdot\nabla$. Then
\begin{equation}\label{a:A.1}
\begin{split}
 \mathbf{V}={}& \nu\Delta \mathbf{U}+(\alpha/L)\mathcal S(\mathbf{U})\mathbf{A}-K\mathbf{A},\\
 \Dt \mathbf{W}={}& (hg-K)\mathbf{A},\qquad \Dt \mathbf{A}+K\mathbf{A}=hg\mathbf{A}-\mathbf{V},\\
 \nabla\rho={}& (\rho/\nu)\mathbf{A},\qquad
 g(t,\mathbf{x})=\int_0^1 y^2\diver \mathbf{U}(t,y\mathbf{x})\,dy.
\end{split}
\end{equation}
Moreover, for every integer $k\ge 0$ and every $1<p\le\infty$, whenever the right-hand side is finite,
\begin{equation}\label{eq:ur-elliptic}
\|\nabla^{k}g\|_{L^{p}(\Omega)} \le C_{k,p}\|\nabla^{k+1}\mathbf{U}\|_{L^{p}(\Omega)}.
\end{equation}
\end{enumerate}
\end{lemma}

\begin{proof}
For part (1), integrating $\sum_{i,j}\partial_j Z_i\partial_i Z_j$ by parts over $\Omega$ yields
\begin{equation}\label{eq:strain-unweighted}
\int_{\Omega}2|\mathbb{D}\mathbf{Z}|^{2}\,d\mathbf{x} = \int_{\Omega}\bigl(|\nabla \mathbf{Z}|^{2}+(\diver \mathbf{Z})^{2}\bigr)\,d\mathbf{x}.
\end{equation}
Since $b\ge-\frac{2}{3}a$ and $\rho_1\ge\underline{m}_0>0$, combining \eqref{eq:dissip-decomp} with \eqref{eq:strain-unweighted} yields \eqref{a:A.3}, even when $b=-\frac{2}{3}a$.

Estimate \eqref{a:A.2a} follows from Plancherel's theorem on $\R^3$
and from the standard Dirichlet regularity estimate for the Laplacian
on $B_R$, applied componentwise~\cite{Evans10}.

For (3), use \eqref{eq:parabolic-U} and \eqref{eq:w-transport}. The vector $\mathbf{x}/r$ is constant along radial trajectories, so $\Dt \mathbf{W}=(hg-K)\mathbf{A}$ and $\Dt \mathbf{A}=\Dt \mathbf{W}-\mathbf{V}$. Integrating $\partial_r(r^2u)=r^2\diver \mathbf{U}$ yields the formula for $g$ in \eqref{a:A.1}. Differentiating under the integral and applying Minkowski's inequality~\cite{HLP52}, we obtain
\[
 \|\nabla^{k}g\|_{L^{p}(\Omega)}
 \le \int_{0}^{1}y^{2+k-3/p}\|\nabla^{k}\diver \mathbf{U}\|_{L^{p}(\Omega)}\,dy
 \le C_{k,p}\|\nabla^{k+1}\mathbf{U}\|_{L^{p}(\Omega)},
\]
since $2+k-3/p>-1$ for all $k\ge 0$ and $1<p\le\infty$. This proves \eqref{eq:ur-elliptic}.
\end{proof}

\pagebreak[3]
\begin{proposition}\label{prop:local}

Assume $a,\kappa>0$, $b\ge-2a/3$, $2/3\le\alpha\le1$ and $\gamma\ge1$.

\begin{enumerate}[label=(\arabic*),leftmargin=2em]
\item For radial data satisfying \eqref{eq:data-ball} or \eqref{eq:data-whole}, \eqref{eq:cns}--\eqref{eq:constitutive} admit a positive strong solution on $[0,T_0]\times\Omega$ in the sense of Definition~\ref{def:strong}. The time $T_0>0$ depends only on $a,b,\kappa,\alpha,\gamma,\Omega,m_0^{-1},\bar\rho$ and $E_3(0)$.
\item Two positive strong solutions on $[0,T]\times\Omega$ with the same initial data coincide.
\end{enumerate}
\end{proposition}

\begin{proof}
For existence, first solve $\mathbf{U}_t=\nu\Delta\mathbf{U}+\mathbf{f}$ with $\mathbf{U}(0)=\mathbf{U}_0$. Assume $\nu$ is radial, $0<c\le\nu\le C$, $\nu-\nu_\infty\in C([0,T];H^3)$ for some $\nu_\infty>0$, and $\nu_t/\nu\in L^\infty$. Take radial $\mathbf{f}\in C([0,T];H^1)\cap L^2(0,T;H^2)$ with $\mathbf{f}_t\in L^2(0,T;L^2)$. We solve
\[
 \mathbf{Y}_t=\nu\Delta \mathbf{Y}+(\nu_t/\nu)(\mathbf{Y}-\mathbf{f})+\mathbf{f}_t,\qquad
 \mathbf{Y}(0)=\nu(0)\Delta \mathbf{U}_0+\mathbf{f}(0)\in H^1_0(\Omega).
\]
Divide by $\nu$ and use nested Galerkin spaces with dense union in the radial subspace of $H^1_0(\Omega)$, approximating $\mathbf{Y}(0)$ in $H^1_0$. Test by the time derivative and apply Young's inequality. Omitting the index, we obtain
\begin{equation}\label{eq:lin-V}
\frac{1}{2}\frac{d}{dt}\|\nabla \mathbf{Y}\|_{L^{2}(\Omega)}^{2} + \frac{1}{2}\int_{\Omega}\frac{|\mathbf{Y}_t|^{2}}{\nu}\,d\mathbf{x}
\le C\|\mathbf{f}_t\|_{L^{2}(\Omega)}^{2} + C\left\|\frac{\nu_t}{\nu}\right\|_{L^{\infty}(\Omega)}^{2}\bigl(\|\mathbf{Y}\|_{L^{2}(\Omega)}^{2}+\|\mathbf{f}\|_{L^{2}(\Omega)}^{2}\bigr).
\end{equation}
Under the smallness condition
\begin{equation}\label{eq:lin-V-small}
\int_{0}^{T}\left[\left(1+\left\|\frac{\nu_t}{\nu}\right\|_{L^{\infty}(\Omega)}^{2}\right)\bigl(1+\|\mathbf{f}\|_{L^{2}(\Omega)}^{2}\bigr)+\|\mathbf{f}_t\|_{L^{2}(\Omega)}^{2}\right]\,d\tau \le 1,
\end{equation}
add $(\|\mathbf{Y}\|_{L^2}^2)'\le\|\mathbf{Y}\|_{L^2}^2+\|\mathbf{Y}_t\|_{L^2}^2$ to \eqref{eq:lin-V} with factor $1/(4\|\nu\|_{L^\infty})$ and apply Gr\"onwall's inequality. Averaging $Q^{-1}\boldsymbol\varphi(Q\mathbf{x})$ over $SO(3)$ allows arbitrary test fields in the limit. Thus $\Delta\mathbf{Y}\in L^2_t L^2$. By \eqref{a:A.2a} and the Hilbert trace theorem~\cite{Evans10}, $\mathbf{Y}\in C([0,T];H^1_0(\Omega))$ with
\begin{equation}\label{eq:lin-V-est}
\|\mathbf{Y}\|_{L^{\infty}H^{1}\cap L^{2}H^{2}}+\|\mathbf{Y}_t\|_{L^{2}L^{2}}\le C\bigl(1+\|\mathbf{Y}(0)\|_{H^{1}(\Omega)}\bigr).
\end{equation}
Solve $\mathbf{U}_t=\mathbf{Y}$ with $\mathbf{U}(0)=\mathbf{U}_0$. Then $\mathbf{Y}-\nu\Delta \mathbf{U}-\mathbf{f}$ vanishes initially and satisfies $\partial_t(\mathbf{Y}-\nu\Delta \mathbf{U}-\mathbf{f})=(\nu_t/\nu)(\mathbf{Y}-\nu\Delta \mathbf{U}-\mathbf{f})$, so $\mathbf{U}_t=\nu\Delta \mathbf{U}+\mathbf{f}$. Applying \eqref{a:A.2a} with $\Delta \mathbf{U}=(\mathbf{Y}-\mathbf{f})/\nu$ gives $\mathbf{U}\in C([0,T];H^3\cap H^1_0)\cap L^2(0,T;H^4)$.

Start with the linear solution $\mathbf U^0$ for $\nu=\nu(\rho_0)$, $\mathbf f=\mathbf F_\alpha(\rho_0,\mathbf U_0)$. Given $\mathbf U^n$, solve $\partial_t\rho^{n+1}+\diver(\rho^{n+1}\mathbf U^n)=0$ from $\rho_0$ along characteristics, then $\mathbf U^{n+1}_t=\nu^{n+1}\Delta\mathbf U^{n+1}+\mathbf f^n$ from $\mathbf U_0$, where $\nu^{n+1}=\nu(\rho^{n+1})$ and $\mathbf f^n=\mathbf F_\alpha(\rho^{n+1},\mathbf U^n)$. On $B_R$ use bounded Sobolev extensions of $\rho_0-\bar\rho,\mathbf U^n$ to $\R^3$. Since $\mathbf U^n=0$ on $\partial B_R$, the flow preserves $B_R$. With $\mathbf U^n\in L^1H^4$ and $H^3=B^3_{2,2}$ an algebra, the transport estimate~\cite[Theorem~3.14 and Remark~3.17]{BCD11} for $\rho^{n+1}-\bar\rho$ with zeroth-order coefficient $\diver\mathbf U^n$ and source $-\bar\rho\diver\mathbf U^n$ gives
\[
1+\|\rho^{n+1}(t)-\bar\rho\|_{H^{3}(\Omega)} \le C\bigl(1+\|\rho_0-\bar\rho\|_{H^{3}(\Omega)}\bigr)\exp\left(C\int_{0}^{t}\|\mathbf{U}^{n}(\tau)\|_{H^{4}(\Omega)}\,d\tau\right).
\]
For small $T^{1/2}\|\mathbf U^n\|_{L^2H^4}$ we have $\|\rho^{n+1}-\bar\rho\|_{L^\infty H^3}\le C$ in terms of the data and, along trajectories, $m_0/2\le\rho^{n+1}\le2\|\rho_0\|_{L^\infty}$. If $\|\mathbf U^n\|_{L^\infty H^2}\le\|\mathbf U_0\|_{H^2}+1$ and the velocity norms in \eqref{eq:strong-class} are at most $\Lambda_0$, Sobolev multiplication in \eqref{eq:F-alpha} gives $\|\mathbf f^n\|_{L^\infty H^1}\le C(1+\|\mathbf U_0\|_{H^2})^2$ and
\[
 \|\mathbf{f}^n\|_{L^\infty H^2}+\|\partial_t\rho^{n+1}\|_{L^\infty H^2}
 +\|\partial_t \mathbf{f}^n\|_{L^\infty L^2}
 +\|(\partial_t\nu^{n+1})/\nu^{n+1}\|_{L^\infty}\le C(\Lambda_0).
\]
Choose $\Lambda_0$ large, then $T$ small. Since $\mathbf U^{n+1}_t(0)$ is fixed, \eqref{eq:lin-V-small}--\eqref{eq:lin-V-est} bound $\mathbf U^{n+1}_t,\mathbf U^{n+1}_{tt}$. Using \eqref{a:A.2a} with $\Delta\mathbf U^{n+1}=(\mathbf U^{n+1}_t-\mathbf f^n)/\nu^{n+1}$ and $\|\mathbf f^n\|_{L^2H^2}\le T^{1/2}C(\Lambda_0)$ gives the $L^\infty H^3$ and $L^2H^4$ bounds. Then $\|\mathbf U^{n+1}-\mathbf U_0\|_{L^\infty H^2}\le T^{1/2}\|\mathbf U^{n+1}_t\|_{L^2H^2}$ closes the induction.

Fix a common $T_0>0$ as above and set $z^{n+1}=\rho^{n+1}-\rho^n$, $\mathbf{Z}^n=\mathbf{U}^n-\mathbf{U}^{n-1}$ and $X_n=\|\mathbf{Z}^n\|_{L^\infty(0,T_0;L^2(\Omega))}+\|\mathbf{Z}^n\|_{L^2(0,T_0;H^1(\Omega))}$. Subtraction gives
\begin{align}
z^{n+1}_t + \mathbf{U}^{n}\cdot\nabla z^{n+1} + (\diver \mathbf{U}^{n})z^{n+1} ={}& -\diver\bigl(\rho^{n}\mathbf{Z}^{n}\bigr),\label{eq:iter-diff-z}\\
\mathbf{Z}^{n+1}_t-\nu^{n+1}\Delta \mathbf{Z}^{n+1}={}&(\nu^{n+1}-\nu^n)\Delta \mathbf{U}^n+\mathbf{f}^n-\mathbf{f}^{n-1}.\label{eq:iter-diff-Z}
\end{align}
For $f\in L^2$ and a coefficient $B$ we use
\[
 \|B\nabla f\|_{H^{-1}}
 \le C\bigl(\|B\|_{L^\infty}+\|\nabla B\|_{L^3}\bigr)\|f\|_{L^2}.
\]
This follows by testing against $H^1_0$ functions and integrating by
parts. Write the pressure as $-\nabla G(\rho)$ with $G'=P'/\rho$
and the viscosity correction as $(\alpha/L)\mathcal S(\mathbf U)\nabla H(\rho)$
with $H'=\nu/\rho$.
Apply the estimate componentwise to the differences of the convection
terms and of the viscosity correction in \eqref{eq:F-alpha}.
The uniform $H^3$ bounds control the coefficients and
$\|\Delta\mathbf U^n\|_{L^3}$. Thus the right side of
\eqref{eq:iter-diff-Z} is bounded in $H^{-1}$ by
$C(\|z^{n+1}\|_{L^2}+\|\mathbf Z^n\|_{L^2})$.
Testing \eqref{eq:iter-diff-z} and \eqref{eq:iter-diff-Z} by the
respective differences and using Young's inequality gives
\begin{align}
\frac{1}{2}\frac{d}{dt}\|z^{n+1}\|_{L^{2}(\Omega)}^{2} \le{}& C\|z^{n+1}\|_{L^{2}(\Omega)}^{2} + C\|z^{n+1}\|_{L^{2}(\Omega)}\|\mathbf{Z}^{n}\|_{H^{1}(\Omega)},\label{eq:iter-L2-z}\\
\frac{1}{2}\frac{d}{dt}\|\mathbf{Z}^{n+1}\|_{L^{2}(\Omega)}^{2} + \frac{c}{2}\|\nabla \mathbf{Z}^{n+1}\|_{L^{2}(\Omega)}^{2} \le{}& C\bigl(\|\mathbf{Z}^{n+1}\|_{L^{2}(\Omega)}^{2}+\|z^{n+1}\|_{L^{2}(\Omega)}^{2}+\|\mathbf{Z}^{n}\|_{L^{2}(\Omega)}^{2}\bigr).\label{eq:iter-L2-Z}
\end{align}
Integrating \eqref{eq:iter-L2-z}--\eqref{eq:iter-L2-Z} yields $\|z^{n+1}\|_{L^{\infty}L^{2}}\le CT_0^{1/2}X_n$ and $X_{n+1}^{2}\le C(T_0+T_0^{2})X_n^{2}\le\frac{1}{4}X_n^{2}$ for small $T_0$. Interpolation gives convergence in $C_tH^j$ for $j<3$. Strong convergence identifies the nonlinear terms, and weak compactness gives the stated space and time bounds. The Hilbert trace theorem~\cite{Evans10} gives $\mathbf{U}_t\in C_tH^1_0$ and continuity for the transport equation gives $\rho-\bar\rho\in C_tH^3$. Now \eqref{a:A.2a} applied to $\Delta \mathbf{U}=(\mathbf{U}_t-\mathbf{F}_\alpha)/\nu$ gives $\mathbf{U}\in C_tH^3$. Finally, $\eqref{eq:cns}_1$ gives $\rho_t\in C_tH^2$, completing \eqref{eq:strong-class}.

For two solutions on $[0,T]$, the same estimates hold with $z^{n+1}$
equal to the density difference and both $\mathbf Z^n,\mathbf Z^{n+1}$
equal to the velocity difference. The constants depend only on their
$H^3$ bounds and a common positive lower density bound. Absorb the
mixed term of \eqref{eq:iter-L2-z} into the dissipation in
\eqref{eq:iter-L2-Z} by Young's inequality. Gr\"onwall's inequality
then gives uniqueness.
\end{proof}

\begin{lemma}[Classical regularity at positive times]\label{lem:positive-time}
Every positive strong solution in Definition~\ref{def:strong} is classical for $t>0$. On compact time intervals in $(0,T]$, $\mathbf{U}_t,\nabla^2\mathbf{U},\rho,\rho_t$ and $\nabla\rho$ are continuous in space and time, up to the boundary on the ball.
\end{lemma}

\begin{proof}
Fix $0<\tau<T$ in the interval of existence and $0<\eta<1/2$. For $f=\rho-\bar\rho$ or a component of $\mathbf{U}$, \eqref{eq:strong-class} bounds $f_t$ in $L^\infty(0,T;H^1)$. Interpolating between $H^1$ and $H^3$ gives
\[
 \|f(t)-f(t')\|_{H^{3-\eta}}
 \le C_T |t-t'|^{\eta/2}.
\]
Since $H^{3-\eta}$ embeds continuously in $C^{1,\zeta}$ for $0<\zeta<1/2-\eta$, $\nu(\rho)$ and $\mathbf{F}_\alpha$ in \eqref{eq:parabolic-U} are parabolically H\"older continuous with exponent $0<\delta<\min(\eta,\zeta)$. Also $\nu$ is bounded away from zero.
Choose a smooth time cutoff $\psi$ vanishing near zero and equal to one on $[\tau,T]$. The forcing term for $\psi \mathbf{U}$ is $\psi \mathbf{F}_\alpha+\psi' \mathbf{U}$. On $\R^3$ also localize in space inside a ball. The extra terms involve only $\mathbf{U},\nabla \mathbf{U}$ and are H\"older continuous. Solve the scalar equations with zero initial and boundary data by parabolic Schauder theory~\cite[Chapter~IV]{LSU68}. On the corresponding ball $B$, the difference $\mathbf{Z}$ from the localized velocity satisfies
\[
 \frac{1}{2}\frac{d}{dt}\|\mathbf{Z}\|_{L^2(B)}^2+\int_B\nu|\nabla \mathbf{Z}|^2\,d\mathbf{x}
 =-\int_B \mathbf{Z}\cdot(\nabla\nu\cdot\nabla)\mathbf{Z}\,d\mathbf{x}
 \le\frac{1}{2}\int_B\nu|\nabla \mathbf{Z}|^2\,d\mathbf{x}+C_T\|\mathbf{Z}\|_{L^2(B)}^2.
\]
Thus $\mathbf{Z}=0$, and $\mathbf{U}\in C^{1+\delta/2,2+\delta}$ on $[\tau,T]$, locally in space on $\R^3$. By $\eqref{eq:cns}_1$, $\rho_t$ is continuous. For positive radial classical solutions with $(\rho-\bar\rho,\mathbf{U})\in C([0,T];H^3\times H^3)$, \eqref{eq:parabolic-U} and $\eqref{eq:cns}_1$ give $\mathbf{U}_t\in C_t H^1$ and $\rho_t\in C_t H^2$, which suffice for the uniqueness proof of Proposition~\ref{prop:local}.
\end{proof}
\subsection{Conditional \texorpdfstring{$H^3$}{H3} estimates}\label{subsec:higher-order}

Let $a,\kappa>0$, $2/3\le\alpha\le1$, $b\ge-2a/3$ and $\gamma\ge1$. We consider a positive strong solution on its maximal interval $[0,T_*)$ and assume that for some $0<\underline m\le M<\infty$, $L_0<\infty$ and $q>3$,
\begin{equation}\label{eq:cond-hyp}
0<\underline{m}\le\rho(t,\mathbf{x})\le M<\infty,\qquad \sup_{0\le t<T_*}\|\nabla\log\rho(t)\|_{L^{q}(\Omega)}\le L_0,
\end{equation}
where the first inequality holds for every $0\le t<T_*$ and $\mathbf{x}\in\Omega$.

\begin{proposition}\label{prop:conditional}
Under \eqref{eq:cond-hyp}, on either domain,
\begin{equation}\label{eq:conditional-uniform}
\begin{gathered}
 \sup_{0\le t<T_*}\bigl(E_3(t)^2+\|\mathbf U_t(t)\|_{H^1}^2\bigr)\le C,\\
 \int_0^{T_*}\bigl(\|\nabla\mathbf U\|_{H^3}^2+
 \|\mathbf U_t\|_{H^2}^2+\|\mathbf U_{tt}\|_{L^2}^2\bigr)\,dt\le C .
\end{gathered}
\end{equation}
\begin{enumerate}[label=(\arabic*),leftmargin=2em]
\item If $T_*<\infty$, the solution extends beyond $T_*$.
\item If $T_*=\infty$ and $\Omega=B_R$, then for some $\Lambda_*>0$ and all $t\ge0$,
\begin{align}
 E_3(t)^2+\|\mathbf U_t(t)\|_{H^1}^2+\|\rho_t(t)\|_{H^2}^2
 &\le C e^{-\Lambda_*t},\label{eq:ball-decay}\\
 \int_t^\infty\bigl(\|\mathbf U\|_{H^4}^2+\|\mathbf U_t\|_{H^2}^2+
 \|\mathbf U_{tt}\|_{L^2}^2\bigr)\,d\tau
 &\le C e^{-\Lambda_*t}.\label{eq:ball-tail}
\end{align}
\item If $T_*=\infty$ and $\Omega=\R^3$, then
\begin{equation}\label{eq:whole-decay}
 \lim_{t\to\infty}\bigl(E_3(t)+\|\mathbf U_t(t)\|_{H^1}
 +\|\rho_t(t)\|_{H^2}\bigr)=0 .
\end{equation}
\end{enumerate}
The constants depend on the initial norms in \eqref{eq:data-ball} or \eqref{eq:data-whole}, the domain, the physical coefficients, $\bar\rho,\underline{m},M,L_0$, and $q$.
\end{proposition}

\begin{proof}
We use $\mathbf{A},\mathbf{W},g,\mathbf{V}$ from Lemma~\ref{lem:radial-elliptic}(3). In particular, $\|\mathbf{A}\|_{L^q(\Omega)}\le C$ by \eqref{eq:cond-hyp}. For $1<p<\infty$ and $j=0,1,2$, elliptic regularity~\cite{GT01} gives
\begin{equation*}
\|\nabla^{j+2}\mathbf{Z}\|_{L^{p}(\Omega)} \le C_p\|\nabla^{j}\Delta \mathbf{Z}\|_{L^{p}(\Omega)}
\end{equation*}
for zero Dirichlet data on $B_R$ and for $\mathbf{Z}\in L^2(\R^3)$ with $\nabla^j\Delta\mathbf{Z}\in L^p(\R^3)$. In $\R^3$ the mollified $\nabla^j\Delta\mathbf{Z}$ belongs to $L^2\cap L^p$. Apply the $L^p$ bound for double Riesz transforms and pass to the limit. Both $\mathbf{U}$ and $\mathbf{V}$ belong to $L^2$ by \eqref{eq:strong-class}.
On $B_R$, for $j=1,2$, successive Poincar\'e inequalities give an affine function $\boldsymbol{\Pi}=\boldsymbol{\Pi}_0+\boldsymbol{\Pi}_1$ with constant part $\boldsymbol{\Pi}_0$ and linear part $\boldsymbol{\Pi}_1$ (zero for $j=1$) such that
\[
 \|\Delta \mathbf{Z}-\boldsymbol{\Pi}\|_{W^{j,p}}\le C\|\nabla^j\Delta \mathbf{Z}\|_{L^p}.
\]
Then $\mathbf{Q}=(r^2-R^2)(\boldsymbol{\Pi}_0/6+\boldsymbol{\Pi}_1/10)$ has zero trace, $\Delta \mathbf{Q}=\boldsymbol{\Pi}$ and $\nabla^{j+2}\mathbf{Q}=0$. The usual $W^{j+2,p}$ estimate applied to $\mathbf{Z}-\mathbf{Q}$ gives the claim.

First, by \eqref{eq:energy-id} and \eqref{a:A.3}, $\mathscr D(t)\ge c\|\nabla \mathbf{U}\|_{L^{2}(\Omega)}^{2}$ on both domains (including $b=-2a/3$).
To control convection, put
\[
 Y=\frac14\int_\Omega\rho|\mathbf U|^4\,d\mathbf x,\qquad
 G=\int_\Omega|\mathbf U|^2|\nabla\mathbf U|^2\,d\mathbf x .
\]
Test \eqref{eq:parabolic-U} by $\rho|\mathbf U|^2\mathbf U$.
Using the continuity equation and $\nabla(\rho\nu)=\alpha\rho\mathbf A$ gives
\begin{align*}
 Y'+cG
 &\le C\int_\Omega\bigl(|\mathbf A||\mathbf U|^3+
 |P(\rho)-P(\bar\rho)||\mathbf U|^2\bigr)|\nabla\mathbf U|\,d\mathbf x\\
 &\le \tfrac c4 G+C\|\mathbf A\|_{L^q}^2
 \big\||\mathbf U|^2\big\|_{L^{2q/(q-2)}}^2+C\|\mathbf U\|_{L^2}^2
 \le \tfrac c2 G+C(1+Y).
\end{align*}
Indeed, $\big\||\mathbf U|^2\big\|_{L^6}\le C G^{1/2}$, and
$2q/(q-2)<6$ by \eqref{eq:cond-hyp}. Interpolation between $L^1$
and $L^6$ also gives $Y\le C\|\mathbf U\|_{L^2}^{8/5}G^{3/5}$
by \eqref{eq:energy-id}. Thus $Y'+cY^{5/3}\le C$, proving
\begin{equation}\label{eq:U-Lp-unif}
 \sup_{0\le t<T_*}\|\mathbf U(t)\|_{L^4(\Omega)}\le C .
\end{equation}

Testing $\Dt \mathbf{W}=(hg-K)\mathbf{A}$ in \eqref{a:A.1} by $\rho \mathbf{W}$ and \eqref{eq:parabolic-U} by $-\Delta \mathbf{U}$, we obtain
\begin{gather}
\frac{d}{dt}\int_{\Omega}\left(\frac{1}{2}\rho|\mathbf{W}|^{2}+\mathcal{H}(\rho)\right)\,d\mathbf{x} + \int_{\Omega}\rho K|\mathbf{A}|^{2}\,d\mathbf{x}
= h\int_{\Omega}\rho g\,\mathbf{A}\cdot(\mathbf{U}+\mathbf{A})\,d\mathbf{x},\label{eq:W-L2}\\
\frac{1}{2}\frac{d}{dt}\|\nabla \mathbf{U}\|_{L^2}^{2} + \int_{\Omega}\nu|\Delta \mathbf{U}|^{2}\,d\mathbf{x}
= \int_{\Omega}\left(\mathbf{U}\cdot\nabla \mathbf{U} + K\mathbf{A} - \frac{\alpha}{L}\mathcal{S}(\mathbf{U})\mathbf{A}\right)\cdot\Delta \mathbf{U}\,d\mathbf{x},\label{eq:DU-L2}
\end{gather}
where we used $\rho K \mathbf{A}=\nabla P$ and \eqref{eq:rel-pot-bal}.
For $\mathbf Z=\mathbf U$ or $\mathbf V$, Gagliardo--Nirenberg
interpolation~\cite{Nir59} with exponents $4$ and $2q/(q-2)$,
elliptic regularity and \eqref{eq:U-Lp-unif} give
\begin{equation}\label{eq:GN-sl}
 \|\mathbf U\|_{L^4}\|\nabla\mathbf Z\|_{L^4}
 +\|\mathbf A\|_{L^q}\|\nabla\mathbf Z\|_{L^{2q/(q-2)}}
 \le\varepsilon\|\Delta\mathbf Z\|_{L^2}
    +C_\varepsilon\|\nabla\mathbf Z\|_{L^2}.
\end{equation}
Indeed, $q>3$ and $\|\mathbf A\|_{L^q}\le C$.
By \eqref{eq:ur-elliptic}, \eqref{eq:GN-sl} and Young's inequality,
the right sides of \eqref{eq:W-L2} and \eqref{eq:DU-L2} are bounded,
respectively, by
\begin{gather*}
 \varepsilon_1\|\mathbf A\|_{L^2}^2+
 \varepsilon_2\|\Delta\mathbf U\|_{L^2}^2+
 C_{\varepsilon_1,\varepsilon_2}\|\nabla\mathbf U\|_{L^2}^2,\\
 \frac12\int_\Omega\nu|\Delta\mathbf U|^2\,d\mathbf x
 +C\bigl(\|\nabla\mathbf U\|_{L^2}^2+\|\mathbf A\|_{L^2}^2\bigr).
\end{gather*}
Define
\begin{equation*}
\mathcal{E}_1(t) = \Lambda_E E(t) + \Lambda_W\int_{\Omega}\left(\frac{1}{2}\rho|\mathbf{W}|^{2}+\mathcal{H}(\rho)\right)\,d\mathbf{x} + \frac{1}{2}\|\nabla \mathbf{U}\|_{L^{2}(\Omega)}^{2}.
\end{equation*}
Take $\Lambda_W$ large enough to absorb the $\mathbf{A}$ term from \eqref{eq:DU-L2}, then $\varepsilon_1,\varepsilon_2$ small and finally $\Lambda_E$ large. Then $\mathcal E_1\asymp E+\|\mathbf{A}\|_{L^2}^2+\|\nabla \mathbf{U}\|_{L^2}^2$. Adding the weighted inequalities gives
\[
\mathcal{E}_1'(t) + c\bigl(\|\mathbf{A}\|_{L^{2}(\Omega)}^{2} + \|\nabla \mathbf{U}\|_{L^{2}(\Omega)}^{2} + \|\Delta \mathbf{U}\|_{L^{2}(\Omega)}^{2}\bigr) \le 0,
\]
and integration yields
\begin{equation}\label{eq:H1-bound}
\begin{aligned}
&\sup_{0\le t<T_*}\bigl(\|\mathbf{A}(t)\|_{L^{2}(\Omega)}^{2}+\|\nabla \mathbf{U}(t)\|_{L^{2}(\Omega)}^{2}\bigr)\\
&\quad + \int_{0}^{T_*}\bigl(\|\mathbf{A}(\tau)\|_{L^{2}(\Omega)}^{2}+\|\nabla \mathbf{U}(\tau)\|_{L^{2}(\Omega)}^{2}+\|\Delta \mathbf{U}(\tau)\|_{L^{2}(\Omega)}^{2}\bigr)\,d\tau \le C.
\end{aligned}
\end{equation}
On the ball, conservation of mass, no slip and Poincar\'e's inequality give
\[
 E\le C\bigl(\|\nabla\rho\|_{L^2}^2+\|\nabla\mathbf U\|_{L^2}^2\bigr)
 \le C\bigl(\|\mathbf A\|_{L^2}^2+\|\nabla\mathbf U\|_{L^2}^2\bigr).
\]
Hence $\mathcal E_1'+c\mathcal E_1\le0$. Integrating the dissipation
inequality from $t$ to $T_*$ and using elliptic regularity yields
\begin{equation}\label{eq:ball-E1-exp}
\mathcal{E}_1(t) + \int_{t}^{T_*}\bigl(\|\mathbf{A}(\tau)\|_{L^{2}(B_R)}^{2} + \|\nabla \mathbf{U}(\tau)\|_{H^{1}(B_R)}^{2}\bigr)\,d\tau \le C e^{-c_1 t}.
\end{equation}
If $q>4$, interpolate $L^4$ between $L^2$ and $L^q$ using \eqref{eq:H1-bound} and \eqref{eq:cond-hyp}. We may use $3<q\le4$ in the remaining estimates.

Set $Q_{\mathrm{st}}=S(\rho,\mathbf U)-(P(\rho)-P(\bar\rho))I_3$.
Commuting $\Dt$ with $\partial_j$ in $\rho V_i=\partial_j Q_{\mathrm{st},ij}$
and using the continuity equation gives
\begin{equation}\label{eq:V-eq}
 \rho\Dt\mathbf V=\diver\bigl(S(\rho,\mathbf V)+\mathcal R_V\bigr),
\end{equation}
where
\[
 \mathcal R_V=\Dt Q_{\mathrm{st}}-S(\rho,\mathbf V)
 +(\diver\mathbf U)Q_{\mathrm{st}}-Q_{\mathrm{st}}(\nabla\mathbf U)^\top .
\]
Since $\Dt\nabla\mathbf U=\nabla\mathbf V-(\nabla\mathbf U)^2$
and $\Dt\rho=-\rho\diver\mathbf U$, the remainder consists of terms
linear or quadratic in $\nabla\mathbf U$ with smooth coefficients
depending on $\rho$. Thus \eqref{eq:cond-hyp} and
$\nabla\rho=(\rho/\nu)\mathbf A$ give
\begin{equation}\label{eq:RV-pt}
|\mathcal{R}_V| \le C\bigl(|\nabla \mathbf{U}|+|\nabla \mathbf{U}|^{2}\bigr),\qquad
|\nabla\mathcal{R}_V| \le C(1+|\nabla \mathbf{U}|)\bigl(|\nabla^{2}\mathbf{U}|+|\mathbf{A}||\nabla \mathbf{U}|\bigr).
\end{equation}
The trace of $\mathbf{V}$ vanishes on the ball. Testing \eqref{eq:V-eq} by $\mathbf{V}$ and using \eqref{a:A.3} and \eqref{eq:RV-pt}, we obtain
\begin{equation}\label{eq:V-L2}
\begin{aligned}
\frac{1}{2}\frac{d}{dt}\int_{\Omega}\rho|\mathbf{V}|^{2}\,d\mathbf{x} + c\|\nabla \mathbf{V}\|_{L^{2}(\Omega)}^{2}
\le{}& -\int_{\Omega}\mathcal{R}_V:\nabla \mathbf{V}\,d\mathbf{x}\\
\le{}& \frac{c}{2}\|\nabla \mathbf{V}\|_{L^{2}(\Omega)}^{2} + C\bigl(\|\nabla \mathbf{U}\|_{L^{2}(\Omega)}^{2} + \|\nabla \mathbf{U}\|_{L^{4}(\Omega)}^{4}\bigr).
\end{aligned}
\end{equation}
By \eqref{eq:GN-sl}, $\|\mathcal S(\mathbf U)\mathbf A\|_{L^2}
\le\varepsilon\|\Delta\mathbf U\|_{L^2}+C_\varepsilon\|\nabla\mathbf U\|_{L^2}$.
Thus \eqref{a:A.1} gives
\begin{equation}\label{eq:DeltaU-V-equiv}
\|\Delta \mathbf{U}\|_{L^{2}(\Omega)} + \|\mathbf{V}\|_{L^{2}(\Omega)}
\le C\bigl(\min\{\|\mathbf{V}\|_{L^{2}(\Omega)},\|\Delta \mathbf{U}\|_{L^{2}(\Omega)}\} + \|\nabla \mathbf{U}\|_{L^{2}(\Omega)} + \|\mathbf{A}\|_{L^{2}(\Omega)}\bigr).
\end{equation}
The quartic term in \eqref{eq:V-L2} satisfies
\[
 \|\nabla \mathbf{U}\|_{L^4}^4\le C\|\nabla \mathbf{U}\|_{L^2}\|\Delta \mathbf{U}\|_{L^2}^3
 \le C\|\Delta \mathbf{U}\|_{L^2}^2(1+\|\mathbf{V}\|_{L^2}^2)
\]
by \eqref{eq:DeltaU-V-equiv} and \eqref{eq:H1-bound}. Since $\|\Delta \mathbf{U}\|_{L^2}^2$ is integrable, Gr\"onwall's inequality gives
\begin{equation}\label{eq:V-L2-bound}
\sup_{0\le t<T_*}\bigl(\|\mathbf{V}(t)\|_{L^{2}(\Omega)}^{2}+\|\Delta \mathbf{U}(t)\|_{L^{2}(\Omega)}^{2}\bigr) + \int_{0}^{T_*}\bigl(\|\mathbf{V}(\tau)\|_{L^{2}(\Omega)}^{2}+\|\nabla \mathbf{V}(\tau)\|_{L^{2}(\Omega)}^{2}\bigr)\,d\tau \le C.
\end{equation}
Choose $3<q_0<q$ and $\delta_0=(1/q_0-1/q)/(1/2-1/q)$. Then $\|\mathbf{A}\|_{L^{q_0}}\le\|\mathbf{A}\|_{L^2}^{\delta_0}\|\mathbf{A}\|_{L^q}^{1-\delta_0}\le C$. By \eqref{a:A.1}, elliptic regularity~\cite{GT01} and $H^1\subset L^{q_0}$,
\begin{equation*}
\|\nabla^{2}\mathbf{U}\|_{L^{q_0}(\Omega)}
\le C\|\Delta \mathbf{U}\|_{L^{q_0}(\Omega)}
\le C\bigl(\|\mathbf{V}\|_{H^{1}(\Omega)} + \|\mathbf{A}\|_{L^{q_0}(\Omega)} + \|\mathbf{A}\|_{L^{q_0}(\Omega)}\|\nabla \mathbf{U}\|_{L^{\infty}(\Omega)}\bigr).
\end{equation*}
By Gagliardo--Nirenberg interpolation~\cite{Nir59},
\[
 \|\nabla \mathbf{U}\|_{L^\infty(\Omega)}
 \le\varepsilon\|\nabla^2\mathbf{U}\|_{L^{q_0}(\Omega)}+C_\varepsilon\|\nabla \mathbf{U}\|_{L^2(\Omega)} .
\]
Taking $\varepsilon$ small and using the uniform $L^{q_0}$ bound for $\mathbf{A}$ gives
\begin{equation}\label{eq:D2U-Lq}
\|\nabla^{2}\mathbf{U}\|_{L^{q_0}(\Omega)} + \|\nabla \mathbf{U}\|_{L^{\infty}(\Omega)}
\le C\bigl(\|\mathbf{V}\|_{H^{1}(\Omega)} + \|\nabla \mathbf{U}\|_{L^{2}(\Omega)} + \|\mathbf{A}\|_{L^{q_0}(\Omega)}\bigr).
\end{equation}
On compact intervals of existence \eqref{eq:strong-class} gives $\mathbf{V}\in C_tH^1_0\cap L^2_t H^2$ and $\mathbf{V}_t\in L^2_t L^2$. Thus time regularization justifies testing \eqref{eq:V-eq} by $-\Delta \mathbf{V}/\rho$. By \eqref{eq:RV-pt}, \eqref{eq:D2U-Lq} and \eqref{eq:V-L2-bound},
\[
 \|\nabla\mathcal R_V\|_{L^2}\le C(1+\|\nabla \mathbf{U}\|_{L^\infty})(\|\nabla^2 \mathbf{U}\|_{L^2}+\|\mathbf{A}\|_{L^q}\|\nabla \mathbf{U}\|_{L^{2q/(q-2)}})
 \le C(1+\|\nabla \mathbf{V}\|_{L^2})\|\nabla \mathbf{U}\|_{H^1}.
\]
Applying \eqref{eq:GN-sl} to $\mathbf V$ and absorbing the terms
in $\|\Delta\mathbf V\|_{L^2}^2$ gives
\begin{equation}\label{eq:V-H1}
 \frac12\frac{d}{dt}\|\nabla\mathbf V\|_{L^2}^2+c\|\Delta\mathbf V\|_{L^2}^2
 \le C\|\nabla\mathbf V\|_{L^2}^2+
 C(1+\|\nabla\mathbf V\|_{L^2}^2)\|\nabla\mathbf U\|_{H^1}^2 .
\end{equation}
In \eqref{eq:V-H1}, $C\|\nabla\mathbf{V}\|_{L^2}^2$ is an integrable source by \eqref{eq:V-L2-bound}. The remaining coefficient is integrable by \eqref{eq:H1-bound}. Gr\"onwall's inequality gives $\mathbf{V}\in L^\infty_tH^1\cap L^2_tH^2$, so \eqref{eq:D2U-Lq} bounds $\nabla\mathbf{U}$ in $L^\infty$. Estimating $\mathbf{A}\nabla\mathbf{V}$ and $\mathbf{A}\nabla\mathbf{U}$ in $L^2$ with $q>3$, we obtain from \eqref{eq:V-eq}--\eqref{eq:RV-pt}
\[
 \|\mathbf{V}_t\|_{L^2}\le C\bigl(\|\mathbf{V}\|_{H^2}+\|\nabla \mathbf{U}\|_{H^1}\bigr).
\]
Consequently,
\begin{equation}\label{eq:V-H1-bound}
\sup_{0\le t<T_*}\|\mathbf{V}(t)\|_{H^{1}(\Omega)}^{2} + \int_{0}^{T_*}\bigl(\|\mathbf{V}(\tau)\|_{H^{2}(\Omega)}^{2}+\|\mathbf{V}_t(\tau)\|_{L^{2}(\Omega)}^{2}\bigr)\,d\tau \le C.
\end{equation}

We estimate the first two derivatives of $\mathbf A$ successively.
Write $X_j=\|\nabla^j\mathbf A\|_{L^2}$ and
$f_*=\|\nabla\mathbf U\|_{L^\infty}+\|\mathbf A\|_{L^{q_0}}$.
By interpolation, $\|\mathbf A\|_{L^{q_0}}\le C\|\mathbf A\|_{L^2}^{\delta_0}$.
Hence \eqref{eq:H1-bound}, \eqref{eq:D2U-Lq} and \eqref{eq:V-H1-bound}
give $f_*\in L^\infty_t\cap L^{2/\delta_0}_t$.
For $j=1,2$ we prove
\begin{equation}\label{eq:A-orders}
 \frac{d}{dt}\int_\Omega\rho|\nabla^j\mathbf A|^2\,d\mathbf x+cX_j^2
 \le C f_* X_j^2+
 C\bigl(\|\mathbf V\|_{H^j}^2+\|\mathbf A\|_{H^{j-1}}^2\bigr).
\end{equation}
For any inequality $y'+c_1y\le Cf_*y+g_*$ with $y,g_*\ge0$,
Young's inequality gives $Cf_*\le c_1/2+C'f_*^{2/\delta_0}$. Thus
\begin{equation}\label{eq:damped-gronwall}
 y(t)\le C e^{-c_1t/2}y(0)+C\int_0^t e^{-c_1(t-\tau)/2}g_*(\tau)\,d\tau ,
\end{equation}
with $C$ independent of $T_*$.

Differentiate $\Dt\mathbf A+K\mathbf A=hg\mathbf A-\mathbf V$ in
\eqref{a:A.1} and test by $\rho\nabla^j\mathbf A$. On compact time
intervals the differentiated source is in $L^1_tL^2$ by
\eqref{eq:strong-class} and \eqref{eq:ur-elliptic}. At order two,
pullback by the Lipschitz flow transporting $\rho\,d\mathbf x$
justifies the test. For $2\le p\le6$, elliptic regularity,
\eqref{a:A.1}, \eqref{eq:ur-elliptic} and the uniform bound on
$\nabla\mathbf U$ give
\[
 \|\nabla g\|_{L^p}+\|\nabla^2\mathbf U\|_{L^p}
 \le C\bigl(\|\mathbf V\|_{H^1}+\|\mathbf A\|_{H^1}\bigr).
\]
For $j=1$, take $p=2q_0/(q_0-2)$. Since $|\nabla K|\le C|\mathbf A|$,
the terms on the right before absorption are bounded by
\[
 C\bigl(\|\nabla\mathbf U\|_{L^\infty}X_1+\|\mathbf V\|_{H^1}
 +\|\mathbf A\|_{L^{q_0}}(\|\nabla g\|_{L^p}+\|\mathbf A\|_{L^p})\bigr)X_1 .
\]
Young's inequality and $\inf\rho K>0$ give \eqref{eq:A-orders}.
By \eqref{eq:damped-gronwall}, $X_1\in L^\infty_t\cap L^2_t$.
In particular, $\mathbf A$ and $\nabla^2\mathbf U$ are uniformly bounded in $L^6$.

For $j=2$, differentiate \eqref{a:A.1}$_1$ and use the preceding
$L^6$ bounds to obtain
\[
 \|\nabla^2 g\|_{L^3}+\|\nabla^3\mathbf U\|_{L^3}
 \le C\bigl(\|\mathbf V\|_{H^2}+\|\nabla\mathbf A\|_{L^3}
                +\|\mathbf A\|_{H^1}\bigr).
\]
Using $|\nabla^2K|\le C(|\nabla\mathbf A|+|\mathbf A|^2)$ and
H\"older's inequality with exponents $6,3$, we bound the right side by
\[
 C\bigl(\|\nabla\mathbf U\|_{L^\infty}X_2+\|\nabla\mathbf A\|_{L^3}
           +\|\mathbf V\|_{H^2}+\|\mathbf A\|_{H^1}\bigr)X_2 .
\]
Since $\|\nabla\mathbf A\|_{L^3}\le\varepsilon X_2+C_\varepsilon X_1$,
we again obtain \eqref{eq:A-orders}. Now \eqref{eq:damped-gronwall}
gives $X_2\in L^\infty_t\cap L^2_t$.
It follows from \eqref{a:A.1} that
$\|\nabla\rho\|_{H^2}\le C\|\mathbf A\|_{H^2}$ and
\[
 \Delta\mathbf U=\nu^{-1}\bigl(\mathbf V-(\alpha/L)\mathcal S(\mathbf U)\mathbf A
                                   +K\mathbf A\bigr),
\]
so $\|\Delta \mathbf{U}\|_{H^j}\le C(\|\mathbf{V}\|_{H^j}+\|\mathbf{A}\|_{H^2})$ for $j=1,2$. Indeed, $\nu^{-1}$ and $K$ are constants plus uniformly bounded $H^2$ functions. For $j=1$ use $H^2\cdot H^1\subset H^1$ and the uniform $H^1$ bound for $\nabla \mathbf{U}$. Elliptic regularity then bounds $\nabla \mathbf{U}$ uniformly in $H^2$, which is an algebra, giving the case $j=2$. Together with
\[
 \mathbf{U}_t=\mathbf{V}-\mathbf{U}\cdot\nabla \mathbf{U},\qquad
 \mathbf{U}_{tt}=\mathbf{V}_t-\mathbf{U}_t\cdot\nabla \mathbf{U}-\mathbf{U}\cdot\nabla \mathbf{U}_t,
\]
these bounds give \eqref{eq:conditional-uniform}. Here the time integral
controls $\nabla\mathbf U$ in $H^3$, and on the ball it also controls
$\mathbf U$ in $H^4$ by Poincar\'e's inequality.

If $T_*<\infty$, take an increasing sequence $t_n\to T_*^-$. On the ball \eqref{eq:parabolic-U} holds in $C_tH^1$, so the compatibility condition at $t_n$ follows from $\mathbf{U}_t(t_n)\in H^1_0(B_R)$. The uniform bounds on $E_3(t_n)$ and $1/\rho(t_n)$ give a common existence time by Proposition~\ref{prop:local}. Uniqueness then gives an extension beyond $T_*$.

For $T_*=\infty$ we have \eqref{eq:ball-E1-exp} on the ball. In $\R^3$ set
$\varrho=\rho-\bar\rho$, $\mathbf M=\rho\mathbf U$ and $r_t=(1+t)^{-1/2}$.
By \eqref{eq:cond-hyp}, \eqref{eq:conditional-uniform} and Fourier splitting~\cite{Sch85}
with $r_t\le\min\{1,|\boldsymbol\xi|\}$ outside $B_{r_t}$,
\begin{align*}
 \|\nabla\mathbf M\|_{L^2}
 \le{}& C\|\nabla\mathbf U\|_{L^2}+\|\mathbf U\|_{L^6}\|\nabla\rho\|_{L^3}
 \le C\|\nabla\mathbf U\|_{L^2},\\
 r_t^2\mathcal E_1
 \le{}& C\bigl(\|\mathbf A\|_{L^2}^2+\|\nabla\mathbf U\|_{L^2}^2\bigr)
 +Cr_t^2\|(\widehat\varrho,\widehat{\mathbf M})(t)\|_{L^2(B_{r_t})}^2 .
\end{align*}
Hence
\begin{equation}\label{eq:ws-mod-E}
 \mathcal E_1'+c r_t^2\mathcal E_1
 \le C r_t^2\|(\widehat\varrho,\widehat{\mathbf M})(t)\|_{L^2(B_{r_t})}^2 .
\end{equation}
In fact, the right side is $o(r_t^2)$. By \eqref{eq:cons-mom},
\[
 \varrho_t+\diver\mathbf M=0,\qquad
 \mathbf M_t+P'(\bar\rho)\nabla\varrho
 =\diver\left(S-\rho\mathbf U\otimes\mathbf U
 -[P(\rho)-P(\bar\rho)-P'(\bar\rho)\varrho]I_3\right).
\]
At each frequency the homogeneous system preserves
$P'(\bar\rho)|\widehat\varrho|^2+|\widehat{\mathbf M}|^2$.
The convection and pressure remainders are uniformly bounded in $L^1$
by \eqref{eq:energy-id} and Taylor's formula. For fixed $t$, applying Duhamel's formula
in $L^2(B_{r_t})$ and using $\||\boldsymbol\xi|\|_{L^2(B_{r_t})}=Cr_t^{5/2}$ gives
\begin{align*}
 \|(\widehat\varrho,\widehat{\mathbf M})(t)\|_{L^2(B_{r_t})}
 \le{}& C\|(\widehat\varrho,\widehat{\mathbf M})(0)\|_{L^2(B_{r_t})}
 +Ct r_t^{5/2}+Cr_t\int_0^t\|S(\tau)\|_{L^2}\,d\tau .
\end{align*}
The first two terms tend to zero. For the last, split at fixed $T$.
The part up to $T$ tends to zero and the rest is at most
$C\|S\|_{L^2(T,\infty;L^2)}$, which tends to zero as $T\to\infty$
by \eqref{eq:H1-bound}. A positive limit of the decreasing energy
$\mathcal E_1$ would now imply $\mathcal E_1'\le-c/(1+t)$ at late
times by \eqref{eq:ws-mod-E}. Thus $\mathcal E_1(t)\to0$.

On either domain, integration of the inequality for $\mathcal E_1$
and \eqref{eq:DeltaU-V-equiv} give
\[
 \int_t^\infty\bigl(\|\mathbf A\|_{L^2}^2+
 \|\nabla\mathbf U\|_{H^1}^2+\|\mathbf V\|_{L^2}^2\bigr)\,d\tau
 \le C\mathcal E_1(t).
\]
If $y'+D\le f$ with $y,D,f\ge0$, integration and averaging the
initial time over $[t-1,t]$ give
\[
 y(t)+\int_t^\infty D\,d\tau
 \le 2\int_{t-1}^t y\,d\tau+2\int_{t-1}^\infty f\,d\tau\qquad(t\ge1).
\]
Apply this first to \eqref{eq:V-L2} and then to \eqref{eq:V-H1}.
Since $\|\nabla\mathbf U\|_{L^\infty}+\|\mathbf V\|_{H^1}\le C$,
the right sides after absorption are bounded by
$C\|\nabla\mathbf U\|_{H^1}^2$ and
$C(\|\nabla\mathbf U\|_{H^1}^2+\|\nabla\mathbf V\|_{L^2}^2)$, respectively.
Consequently, for $t\ge2$,
\[
 \|\mathbf V(t)\|_{H^1}^2+
 \int_t^\infty\bigl(\|\mathbf V\|_{H^2}^2+\|\mathbf V_t\|_{L^2}^2\bigr)\,d\tau
 \le C\mathcal E_1(t-2),
\]
where we also used the estimate preceding \eqref{eq:V-H1-bound}.
Finally, apply \eqref{eq:damped-gronwall} to \eqref{eq:A-orders},
first with $j=1$ and then with $j=2$. Splitting the convolution at $t/2$
bounds it by $Ce^{-ct}+C\int_{t/2}^\infty g_*(\tau)\,d\tau$.
The same bound holds for its time integral from $t$ to infinity by
Fubini's theorem. Thus $X_1^2+X_2^2$ and its time integral over
$[t,\infty)$ tend to zero, exponentially on the ball.
Reconstructing the derivatives as above and using
$\rho_t=-\diver(\rho\mathbf U)$ proves \eqref{eq:ball-decay},
\eqref{eq:ball-tail} and \eqref{eq:whole-decay}.
\end{proof}

\subsection{Comparison and pressure estimates}\label{sec:common}

Assume \eqref{eq:coeff}. For $h\le0$ we prove \eqref{eq:cond-hyp} directly. For $0<h\le1/2+3s$ we first bound $\rho$ from above and then apply Lemma~\ref{lem:upper-to-full}.

On $B_R(0)$ let $R_{\mathrm c}(t)=R_-=R_+=R$ and $m_{\mathrm c}=m(0,R)$. On $\R^3$ take $R_{\mathrm c}(t)=R_2(t)\in[R_-,R_+]$ and $m_{\mathrm c}=m_2$ as in Lemma~\ref{lem:exterior}. In either case the material core is $0\le r\le R_{\mathrm c}(t)$.
\subsubsection{Comparison and weighted integral estimates}
\begin{lemma}\label{lem:outward-scaled}
For a positive strong solution, assume $0<h_w<1$, $1+2\beta>0$ and $0<\rho\le M$ on the material core up to time $T$.
Let $d=\gamma-\alpha$, $A,M\ge1$, $R_A=(AM^{d+s})^{-1/2}$ and $K_*=\kappa\gamma/L$.
Suppose that $u/(AM^dr)\le B'$ initially and at the outer boundary, and fix
$B>\max\{B',K_*/[A\alpha(1+2\beta)]\}$. If
\[
 \frac{w_+}{AM^d R_A}\le \xi(r/R_A)^{h_w}
\]
for sufficiently small $\xi>0$, then $u_+\le BAM^dr$ on the core.
For fixed $B,B'$ the smallness requirement is uniform in $A$ if
$B-K_*/[A\alpha(1+2\beta)]$ stays bounded away from zero.
\end{lemma}

\begin{proof}
Set $z=r/R_A$, $\tau'=AM^dt$, $(U_1,W_1)=(u,w)/(AM^d R_A)$,
$R_1=\rho/M$ and $\mathcal L f=f''+2f'/z-2f/z^2$. Then \eqref{eq:u-expanded} becomes
\[
 (\partial_{\tau'}+U_1\partial_z)U_1-LR_1^{-s}\mathcal L U_1
 =\left[\alpha\left(\partial_z U_1+\frac{2\beta U_1}{z}\right)-\frac{K_* R_1^d}{A}\right](W_1-U_1).
\]
Choose $\max(0,-2\beta)<\omega<1$ and put
\[
 P_0(z)=\int_0^z\frac{v^{h_w}}{1+v^{h_w+4}}\,dv,\qquad
 f=Bz(1-\varepsilon_0 P_0)+\delta z^\omega,\qquad \delta>0.
\]
Since $P_0+zP_0'$ is bounded, fix $\varepsilon_0>0$ small so that $f>B'z$, $f\ge Bz/2$, $f'>0$ and
\[
 G=\alpha\left(f'+\frac{2\beta f}{z}\right)-\frac{K_* R_1^d}{A},\qquad 0<G\le C(1+\delta z^{\omega-1}).
\]
For $z\ge1$, $W_1\le f$ if $\xi<B/2$. For $0<z\le1$,
\[
 ff'-LR_1^{-s}\mathcal L f-G(W_1-f)
 \ge LB\varepsilon_0\frac{(h_w+4)z^{h_w}}{(1+z^{h_w+4})^2}
     +L\delta(1-\omega)(\omega+2)z^{\omega-2}
     -C\xi(z^{h_w}+\delta z^{\omega+h_w-1})>0
\]
for $\xi$ small independently of $\delta$. Both diffusion terms are also positive on $z\ge1$.
Since $U_1=O_T(z)$ at zero, $U_1$ cannot first touch $f$ from below. Let $\delta\to 0^{+}$.
\end{proof}

\begin{lemma}\label{lem:canonical-comparisons}
Let $(\rho,\mathbf{U})$ be a positive strong solution on $[0,T]\times\Omega$ under \eqref{eq:coeff}.
\begin{enumerate}[label=(\arabic*),leftmargin=2em]
\item Suppose there exist constants $C_w>0$, $h_w\ge 0$, and $\lambda_w\in[0,1-\alpha]$ with $1+h_w-3\lambda_w>0$, independent of $T$, such that
\[
w_+(t,r) \le C_w r^{h_w}m(t,r)^{-\lambda_w}\qquad \text{for all }0\le t\le T,\ 0<r\le R_{\mathrm{c}}(t).
\]
Then there exists $c_1>0$, depending only on $(a,b,\kappa,\alpha,\gamma,C_w,h_w,\lambda_w)$ and the initial and outer mass bounds, such that
\begin{equation}\label{eq:cubic-mass-canon}
m(t,r) \ge c_1 r^{3}\qquad \text{for all }0\le t\le T,\ 0\le r\le R_{\mathrm{c}}(t).
\end{equation}
\item Suppose $h\ge0$, $b>-2a/3$, $\rho\le M_1$ and $w_+\le C_1 r^{h_w}$ on the material core for $0\le t\le T_1$, with $0<h_w<1$. Then $u_+\le Cr$ there. In this part the constants are independent of $T_1$ and may depend on $M_1,C_1,h_w$, the bound on $|u_0|/r$ and the initial and outer bounds on $u,w_-$.
\begin{itemize}[leftmargin=1.5em]
\item If $\beta>0$, then $|u|\le C_{\ell_1}r^{\ell_1}$ for each fixed $\ell_1\in(1/2,1)$.
\item If $\beta\le0$, then $\min\{u,w\}\ge-N_0 e^{C_2t}$ on the core.
\end{itemize}
\end{enumerate}
\end{lemma}

\begin{proof}
By \eqref{eq:defs-basic}, $m_t=-u m_r$ and $m_{rr}-2m_r/r=r^2\rho_r$. Substituting $u=w-L\rho^{\alpha-2}\rho_r$ gives
\begin{equation}\label{eq:mass-pde}
m_t = L\left(\frac{m_r}{r^{2}}\right)^{-(1-\alpha)}\left(m_{rr}-\frac{2m_r}{r}\right) - w m_r.
\end{equation}
Fix $\xi_0\in(0,\min\{\frac{3}{2},1+h_w-3\lambda_w\})$ and define $\Phi(r) = c_1 r^{3}\exp(A_1 r^{\xi_0})$ on $[0,R_{+}]$, which satisfies
\begin{equation*}
\frac{\Phi_r(r)}{r^{2}} = c_1 e^{A_1 r^{\xi_0}}\bigl(3+\xi_0 A_1 r^{\xi_0}\bigr),\qquad
\frac{\Phi_{rr}(r)-2\Phi_r(r)/r}{\Phi_r(r)}
= \xi_0 A_1 r^{\xi_0-1} + \frac{\xi_0^{2}A_1 r^{\xi_0-1}}{3+\xi_0 A_1 r^{\xi_0}}
\ge \xi_0 A_1 r^{\xi_0-1}.
\end{equation*}
At any positive-radius first lower contact $m(t,r)=\Phi(r)$ with $m_r=\Phi_r$, $m_{rr}\ge\Phi_{rr}$, and $m_t\le 0$, the ratio of the diffusive term to $C_w r^{h_w}\Phi^{-\lambda_w}\Phi_r$ in \eqref{eq:mass-pde} satisfies
\begin{align*}
 \frac{L(\Phi_r/r^2)^{-(1-\alpha)}(\Phi_{rr}-2\Phi_r/r)}
      {C_w r^{h_w}\Phi^{-\lambda_w}\Phi_r}
 \ge{}& \frac{L\xi_0}{C_w}c_1^{\lambda_w-(1-\alpha)}
       e^{-(1-\alpha-\lambda_w)A_1 r^{\xi_0}}\\
 &\quad{}\times\frac{A_1 r^{\xi_0-(1+h_w-3\lambda_w)}}
       {(3+\xi_0 A_1 r^{\xi_0})^{1-\alpha}} .
\end{align*}
The power of $r$ in the numerator is negative. If $\lambda_w<1-\alpha$, take $A_1=1$ and $c_1$ small. If $\lambda_w=1-\alpha$, first take $A_1$ large. In both cases the ratio exceeds $2$ throughout $(0,R_+]$, contradicting $m_t\le0$. Decrease $c_1$ further to ensure strict separation initially and at the outer boundary. At the origin,
\[
 m(t,r)/r^3=\rho(t,0)/3+O_T(r^{3/2}),\qquad
 \Phi(r)/r^3=c_1(1+A_1r^{\xi_0}+O(r^{2\xi_0})).
\]
Equality of the limits would force $m<\Phi$ for small $r>0$ since $\xi_0<3/2$. This excludes first contact at zero and proves \eqref{eq:cubic-mass-canon}.

For (2), let $\mathscr L f=f_{rr}+2f_r/r-2f/r^2$, so $\mathscr L(r^{-p})=(p-2)(p+1)r^{-p-2}$. At an interior contact $u=f$ consider the residual in \eqref{eq:u-expanded},
\begin{equation}\label{eq:contact-res}
\mathfrak{R}[f] = f_t + f f_r - \nu(\rho)\mathscr{L}f - \bigl[\alpha\bigl(f_r+2\beta f/r\bigr)-K(\rho)\bigr](w-f),
\end{equation}
where $\nu\ge\nu_1=L M_1^{-(1-\alpha)}>0$ and $K\le K_1$.
Use Lemma~\ref{lem:outward-scaled} with $M=\max(1,M_1)$, $B=1$,
$B'=1/2$ and large fixed $A$. The initial and outer boundary bounds give the trace
condition, and $w_+\le C_1r^{h_w}$ gives the required coefficient
$O_M(A^{-(1+h_w)/2})$. Hence $u_+\le Cr$.

If $\beta>0$, take $2\alpha\beta/(1+\alpha)<p<\min(1,2\beta)$.
For $f=-Dr^{-p}$ the coefficient of $w-f$ in \eqref{eq:contact-res}
is positive. Using the upper bound for $w$ we get
\[
 \mathfrak R[f]
 \le -(2-p)(p+1)\nu_1 D r^{-p-2}
     -[(1+\alpha)p-2\alpha\beta]D^2r^{-2p-1}
     +C\bigl(Dr^{h_w-p-1}+r^{h_w}+Dr^{-p}\bigr)<0
\]
for large $D$. This gives $u_-\le Dr^{-p}$. Now test $f=-B_3r^{\ell_1}$.
At contact $r\le(D/B_3)^{1/(p+\ell_1)}$, so $B_3r^{1+\ell_1}=o(1)$
uniformly as $B_3\to\infty$. Consequently
\[
 \mathfrak R[f]\le
 -(1-\ell_1)(\ell_1+2)\nu_1 B_3r^{\ell_1-2}
 +C(B_3^2r^{2\ell_1-1}+B_3r^{\ell_1+h_w-1}+r^{h_w}+B_3r^{\ell_1})<0 .
\]
The barriers dominate the initial and outer boundary values and cannot touch at
zero since $u=O_{T_1}(r)$. This proves the assertion for $\beta>0$.

For $\beta\le0$, \eqref{eq:ext-traces} bounds $w_-$ at the outer edge in $\R^3$.
At the fixed wall, \eqref{eq:w-transport} gives $w_t+Kw=0$. Take $N(t)=N_0e^{C_2t}$ with $N_0>1$ exceeding the initial and outer bounds for $u_-,w_-$. At a first
lower contact with $-N$ at $r_*$, we have
\begin{equation*}
\begin{gathered}
\Dt w \ge -h\frac{u_+}{r}(u+N) \ge -C(1+N)\quad (w=-N),\\
u_t \ge \frac{2\nu(\rho)}{r_*^{2}}N + \left(-\frac{2\alpha\beta}{r_*}N-K(\rho)\right)(w+N)\quad (u=-N).
\end{gathered}
\end{equation*}
Since $w\le C$ and $K\le K_1$, both lower bounds exceed $-N'$ for large $C_2$, precluding contact.
\end{proof}

\begin{lemma}\label{lem:radial-density-weight}
Under \eqref{eq:coeff}, let $h\le0$. Every positive strong solution on $[0,T]$ satisfies
\begin{equation}\label{eq:ball-weighted-cap}
 \sup_{0\le t\le T,\ 0<r\le R_{\mathrm c}(t)} r^\sigma\rho(t,r)^\alpha\le C,
\end{equation}
independently of $T$ and the lower density bound.
\end{lemma}

\begin{proof}
On the ball put $H_*=Y_H$ from \eqref{eq:DtY-ball}. In the whole space let $H_*$ be the average of $H_B$ in \eqref{eq:DtHB} over fixed radii $B\in[B_1,2B_1]$ with $B_1>R_+$. Since $\sigma=2-h\ge2$, the momentum term satisfies
\[
 \left|\int_r^{R_{\mathrm c}(t)}\rho u y^\sigma\,dy\right|^2
 \le\int_0^{R_{\mathrm c}(t)}\rho u^2y^2\,dy
      \int_0^{R_{\mathrm c}(t)}\rho y^{2\sigma-2}\,dy\le C
\]
by \eqref{eq:energy-id} and conservation of the core mass. Thus in either domain
\[
 H_*=\frac{L}{\alpha} r^\sigma\rho^\alpha
      +4a\int_r^{R_{\mathrm c}(t)}\rho^\alpha y^{\sigma-1}\,dy+O(1).
\]
Since $h\le0$, the integral of $h\rho u^2 y^{\sigma-1}$ is nonpositive. On the ball the remaining averages are bounded by $C(1+\mathscr D^{1/2})$ by Lemma~\ref{lem:radial-energy}(3) and its proof. In $\R^3$, use Lemma~\ref{lem:exterior} on $[B_1,2B_1]$. In the boundary stress write $\diver \mathbf{U}=(u_r-u/r)+3u/r$. Cauchy--Schwarz bounds the average of the first term with weight $\rho^\alpha$ by $C\mathscr D^{1/2}$ and \eqref{eq:ext-traces} bounds that of the second by $C$, even at $b=-2a/3$. Hence
\[
 \Dt H_*+r^\sigma P(\rho)+\sigma\int_r^{R_{\mathrm c}(t)}
       P(\rho)y^{\sigma-1}\,dy\le C(1+\mathscr D^{1/2}).
\]
Since $P(\rho)\ge c\rho^\alpha-C$, we have $\Dt H_*+cH_*\le C(1+\mathscr D^{1/2})$. Integration along trajectories and \eqref{eq:energy-id} give \eqref{eq:ball-weighted-cap}.
\end{proof}

For $l>1$ and $z\in\R$ define
\begin{equation}\label{eq:det-inward}
\mathfrak{D}(l,z,\beta) = (l-1)\bigl(2+2\beta(1+z)\bigr) - \left(\beta l+\frac{z}{2}\right)^{2}
= 2(1-\beta)(1+2\beta)(l-1) - \left(\frac{z}{2}-\beta(l-2)\right)^{2},
\end{equation}
the determinant of the quadratic form in the next lemma.

\begin{lemma}\label{lem:radial-stress-coercivity}
Let $(\rho,\mathbf{U})$ be a positive strong solution on $[0,T]\times\Omega$ under \eqref{eq:coeff}.
Let $B\in(0,\infty)\cap(0,R_{\Omega}]$, and let $\chi\in C^{\infty}([0,B])$ be nonnegative with $\chi(B)=0$, or $\chi\equiv 1$ when $\Omega=B_R(0)$ and $B=R$. For any $l\ge 2$ and $z\in\R$ satisfying $l+z+1>0$ and $\mathfrak{D}(l,z,\beta)>0$, and for $\zeta\in\{u,-u_{-}\}$, there exists $c_{l,z,\beta}>0$ such that
\begin{equation}\label{eq:stress-coercive}
\begin{aligned}
\MoveEqLeft[2]\int_{0}^{B}\bigl(-\partial_r(r^{2}\sigma_{rr})+2r\sigma_{\vartheta\vartheta}\bigr)\chi r^{z}|\zeta|^{l-2}\zeta\,dr\\
\ge{}& c_{l,z,\beta}\int_{0}^{B}\rho^{\alpha}\chi r^{2+z}|\zeta|^{l-2}\left(\zeta_r^{2}+\frac{\zeta^{2}}{r^{2}}\right)\,dr
+ \int_{0}^{B}\sigma_{rr}\chi' r^{2+z}|\zeta|^{l-2}\zeta\,dr.
\end{aligned}
\end{equation}
\end{lemma}

\begin{proof}
The boundary term $r^{2+z}\sigma_{rr}\chi|\zeta|^{l-2}\zeta$ is $O_T(r^{l+z+1})$ at zero and vanishes at $B$ since $\chi(B)=0$ or $u(t,B)=0$. Integration by parts gives
\begin{align*}
\MoveEqLeft[2]\int_{0}^{B}\bigl(-\partial_r(r^{2}\sigma_{rr})+2r\sigma_{\vartheta\vartheta}\bigr)\chi r^{z}|\zeta|^{l-2}\zeta\,dr\\*
={}& \int_{0}^{B}\left(r^{2}\sigma_{rr}\bigl((l-1)\zeta_r + z\frac{\zeta}{r}\bigr) + 2r\sigma_{\vartheta\vartheta}\zeta\right)\chi r^{z}|\zeta|^{l-2}\,dr
+ \int_{0}^{B}\sigma_{rr}\chi' r^{2+z}|\zeta|^{l-2}\zeta\,dr.
\end{align*}
Where $\zeta\ne0$, \eqref{eq:radial-stress} gives $\sigma_{rr}=L\rho^\alpha(\zeta_r+2\beta\zeta/r)$ and $\sigma_{\vartheta\vartheta}=L\rho^\alpha(\beta\zeta_r+(1+\beta)\zeta/r)$. Since $\zeta_r=0$ almost everywhere on $\{\zeta=0\}$,
\[
r^{2}\sigma_{rr}\left((l-1)\zeta_r + z\frac{\zeta}{r}\right) + 2r\sigma_{\vartheta\vartheta}\zeta
= L\rho^{\alpha}r^{2}\left[(l-1)\zeta_r^{2} + 2\left(\beta l+\frac{z}{2}\right)\zeta_r\frac{\zeta}{r} + \bigl(2+2\beta(1+z)\bigr)\frac{\zeta^{2}}{r^{2}}\right].
\]
The leading coefficient $l-1$ and determinant $\mathfrak D(l,z,\beta)$ are positive. This proves \eqref{eq:stress-coercive}.
\end{proof}

\subsubsection{A pressure comparison at a density maximum}\label{sec:sharedcomparison}

Let $0<\sigma=2-h\le3\alpha$, $d=\gamma-\alpha\ge0$ and $a_\sigma=\alpha-\sigma/3$. Write $D(t)=\rho(t,0)$ and set
\[
 \widehat\rho=3m/r^3,\quad X=(L/\alpha)\rho^\alpha,\quad
 Y=(L/\alpha)\widehat\rho^\alpha,\quad p_\sigma=\sigma/(3\alpha),\quad
 W_\sigma=Y^{-p_\sigma}.
\]
For $0<m_B\le m_{\mathrm c}$ let $\chi$ be a smooth nonincreasing function of $m$, equal to one near zero and zero for $m\ge m_B$. Define
\begin{equation}\label{eq:three-errors}
 \begin{aligned}
 \mathfrak T(t)={}&\int_0^{m_B}W_\sigma\frac{|u|+w_+}{r^2}\,dm,\qquad
 \mathfrak A(t)=\int_0^{m_B}W_\sigma\frac{u^2}{r^3}\,dm,\\
 \mathfrak B(t)={}&\int_0^{m_B}(-\chi_m)W_\sigma P\,dm .
 \end{aligned}
\end{equation}

For later use, we first derive an identity valid for either sign of $h$.
Set
\[
 F(t)=-\int_0^{m_B}\chi W_\sigma\frac{w}{r^2}\,dm,\qquad
 c_0=\kappa(L/\alpha)^{-p_\sigma}.
\]
At fixed mass, $\partial_t W_\sigma=\sigma W_\sigma u/r$. Since
$\sigma+h=2$, \eqref{eq:w-transport} gives
\[
 \Dt(W_\sigma w/r^2)=-W_\sigma P_m-hW_\sigma u^2/r^3 .
\]
Integrating by parts yields
\begin{equation}\label{eq:Fsigma-id}
 F'=-c_0D^{a_\sigma+d}
   -\int_0^{m_B}\chi (\partial_m W_\sigma)P\,dm+\mathfrak B
   +h\int_0^{m_B}\chi W_\sigma\frac{u^2}{r^3}\,dm.
\end{equation}
To justify the integration at zero, first restrict to $m\ge\varepsilon$.
On compact time intervals, \eqref{eq:strong-class} and radial symmetry give
$u=O(r)$ and $\rho_r,w=O(r^{1/2})$~\cite[Theorem~4.12]{adams}.
Thus $\widehat\rho_r=3(\rho-\widehat\rho)/r=O(r^{1/2})$.
The differentiated integrands are $O(m^{-1/2})$ and
$W_\sigma P\to c_0D^{a_\sigma+d}$ as $m\to0^+$,
so we may let $\varepsilon\to0^+$.
\begin{lemma}\label{lem:peak-pressure}
Let $0<h<2$ and $a_\sigma>0$. Suppose a positive strong solution attains successive density maxima $M\to\infty$ at times $t_M$ bounded away from zero, with $\rho\le M$ on the material core up to $t_M$. For each $M$ choose $m_B,\chi$ so that at $t_M$, $\chi=1$ from the origin through a maximum point to the first subsequent radius where $\rho=M/2$. For $T_0>0$ set $I=[(t_M-T_0M^{-d})_+,t_M]$. For some fixed $T_0$, the quantity
\begin{equation}\label{eq:peak-cost}
 M^{-a_\sigma}\left(\sup_{\tau\in I}\mathfrak T(\tau)+\int_I(\mathfrak A(\tau)+\mathfrak B(\tau))\,d\tau\right)
\end{equation}
is bounded below by a positive constant for all large $M$, uniformly in these cutoffs. In particular, for cutoffs depending on $\delta>0$, its limit superior as $M\to\infty$ cannot tend to zero as $\delta\to0^+$.
\end{lemma}
\begin{proof}
As $\partial_m W_\sigma/W_\sigma=\sigma(\widehat\rho/\rho-1)/(3m)$, only $\rho>\widehat\rho$ contributes to the positive part of $-P\partial_m W_\sigma$. There $1-\widehat\rho/\rho\le[1-(\widehat\rho/\rho)^\alpha]/\alpha$ and $P\le\kappa M^d\rho^\alpha$, so $(-P\partial_m W_\sigma)_+\le C M^d W_\sigma(X-Y)_+/m$. By concavity of $y^\alpha$ and $X_r=\rho(w-u)$,
\[
 X-Y\le X-\frac{3}{r^3}\int_0^r X(t,y)y^2\,dy
 =\frac{1}{r^3}\int_0^m r(t,\tilde m)(w-u)(t,\tilde m)\,d\tilde m .
\]
Since $W_\sigma/r^3$ is proportional to $m^{-\sigma/3}r^{\sigma-3}$, reversing the order of integration gives
\[
 \int_0^{m_B} W_\sigma(X-Y)_+\frac{dm}{m}
 \le\int_0^{m_B} r(t,n)(w_++|u|)(t,n)
  \int_n^{m_B}\frac{W_\sigma(t,m)}{r(t,m)^3}\frac{dm}{m}\,dn
 \le\frac{3}{\sigma}\mathfrak T.
\]
Substituting in \eqref{eq:Fsigma-id} yields
\begin{equation}\label{eq:peak-loss}
 F'+c_0D^{a_\sigma+d}\le C M^d\mathfrak T+\mathfrak B+h\mathfrak A.
\end{equation}

Next, $w/r^2=u/r^2+X_m$ and
\[
 -W_\sigma X_m=-\partial_m\left(W_\sigma X+\frac{p_\sigma}{1-p_\sigma}Y^{1-p_\sigma}\right)
             +(\partial_m W_\sigma)(X-Y).
\]
The last term is nonpositive, as is the contribution from $\chi_m$.
Evaluating at the origin yields $F(t)\le C_\sigma D(t)^{a_\sigma}+\mathfrak T(t)$,
where $C_\sigma=(L/\alpha)^{1-p_\sigma}/(1-p_\sigma)$.
At $t_M$, $-w/r^2+(|u|+w_+)/r^2\ge(-X_m)_+$. Integrate over the
fall from $M$ to $M/2$ using $W_\sigma\ge(L/\alpha)^{-p_\sigma}M^{-\sigma/3}$
to get
\[
 F(t_M)\ge c_* M^{a_\sigma}-\mathfrak T(t_M),\qquad
 c_*=(L/\alpha)^{1-p_\sigma}(1-2^{-\alpha}).
\]
Set $b_0=(c_*/(4C_\sigma))^{1/a_\sigma}$ and fix
$T_0>(C_\sigma+c_*)/(c_0b_0^{a_\sigma+d})$. If \eqref{eq:peak-cost}
can be made sufficiently small, both the maximum of $\mathfrak T$ on $I$ and
the integral of the right side of \eqref{eq:peak-loss} are at most
$c_*M^{a_\sigma}/4$, since $M^d|I|\le T_0$. Integrating backwards from
$t_M$ gives $F\ge c_*M^{a_\sigma}/2$ and then $D\ge b_0M$ on $I$.
If $0\in I$, this contradicts the fixed initial value for large $M$.
Thus $M^d|I|=T_0$ even when $d=0$.
Keeping the pressure term in a second integration gives
\[
 M^{-a_\sigma}F(t_M)\le C_\sigma+\frac{c_*}{2}-c_0b_0^{a_\sigma+d}T_0<0,
\]
a contradiction.
\end{proof}

\section{Uniform density bounds}\label{sec:apriori}

\subsection{At and below the BD curve}\label{sec:below-bd}

Assume \eqref{eq:coeff} and $b\le2a(\alpha-1)$. We use the material core of Subsection~\ref{sec:common}. At $R_{\mathrm c}(t)$, \eqref{a:R.3}, the wall condition and Lemma~\ref{lem:exterior} bound $\rho$ and $u$ uniformly.

We use the following compactness observation twice. On a fixed annulus
$J$ and a compact time interval $I$, suppose that the density slices
of a sequence of solutions lie in a common compact subset of
$X=L^1(J)$ or $C(J)$. If the mass and kinetic energy on $J$ are
uniformly bounded, the densities are relatively compact in $C(I;X)$.
Indeed, the continuity equation gives
\[
 \left|\frac{d}{dt}\int_J \rho\,\phi r^2\,dr\right|
 =\left|\int_J \rho u\,\phi' r^2\,dr\right|\le C_\phi
 \qquad(\phi\in C_c^\infty(\operatorname{int}J)).
\]
These pairings separate points of $X$. Failure of equicontinuity
would therefore give distinct limits with identical pairings at
two sequences of times approaching one another. The claim follows
by Arzel\`a--Ascoli.

\begin{lemma}\label{lem:crit-compact}
Assume \eqref{eq:coeff} with $\gamma=6\alpha-3>1$. There is no sequence of positive radial solutions $(\rho_j, u_j)$ of \eqref{eq:radial-sys} on $[-1,0]\times(0,R_j)$, $R_j\to\infty$, with the following properties. We require the regularity in \eqref{eq:strong-class} on each smaller ball, with $H^1$ in place of $H^1_0$ and no boundary condition.
\begin{enumerate}[label=(\arabic*),leftmargin=2em]
\item The energy satisfies
\begin{equation}\label{eq:crit-en-hyp}
\sup_{j}\sup_{\tau\in[-1,0]}\int_{0}^{R_j}\bigl(\rho_j u_j^{2}+\rho_j^{\gamma}\bigr)y^{2}\,dy \le C.
\end{equation}
\item For $w_j=u_j+L\rho_j^{\alpha-2}(\rho_j)_y$, every compact interval $J\Subset(0,\infty)$ and all sufficiently large $j$,
\begin{equation}\label{eq:crit-ann-hyp}
\sup_{\tau\in[-1,0],\,y\in J}\rho_j(\tau,y) \le C_J,\qquad
  w_j(\tau,y)\ge-C_J\qquad(\tau\in[-1,0],\ y\in J).
\end{equation}
\item For some $0<c_*<C_*<\infty$ and $y_j\in[c_*,C_*]$, $\rho_j(0,y_j)\ge c_0>0$, while
\begin{equation}\label{eq:crit-diss-hyp}
\mathcal{E}_j=\int_{-1}^{0}\int_{0}^{R_j}\rho_j^{\alpha}\left[\frac{4a}{3}\left((u_j)_y-\frac{u_j}{y}\right)^{2}+\left(\frac{2a}{3}+b\right)\left((u_j)_y+\frac{2u_j}{y}\right)^{2}\right]y^{2}\,dy\,d\tau\to 0.
\end{equation}
\end{enumerate}
\end{lemma}

\begin{proof}
Suppose such a sequence exists. Fix a compact interval $J\Subset(0,\infty)$.
By \eqref{eq:crit-ann-hyp} and $\alpha\le1$,
\[
 ((\rho_j)_y)_-=L^{-1}\rho_j^{2-\alpha}(u_j-w_j)_+
 \le C_J(1+\sqrt{\rho_j}|u_j|).
\]
Hence \eqref{eq:crit-en-hyp} bounds the negative part in $L^2(J)$
uniformly in time. Since $|z|=2z_-+z$, the densities are bounded
in $BV(J)$, and
\begin{equation}\label{eq:crit-outward-mod}
 \rho_j(\tau,y)\ge\rho_j(\tau,x)-C_J\sqrt{y-x}
 \qquad (x<y,\ x,y\in J).
\end{equation}
By compactness of $BV(J)$ in $L^1(J)$ and the observation above,
a diagonal subsequence satisfies $y_j\to y_\infty>0$ and
$\rho_j\to\rho_\infty$ in $C([-1,0];L^1(J))$ on every such $J$.
In particular,
\begin{equation}\label{eq:crit-pres-int}
 \int_0^\infty \rho_\infty(\tau,y)^\gamma y^2\,dy\le C
 \qquad(-1\le\tau\le0).
\end{equation}

Let $\mathcal O$ be the union of the interiors of the closed rational
rectangles $Q=I\times J\Subset(-1,0)\times(0,\infty)$ on which
$\rho_j\ge c_Q>0$ for all large $j$. To see that $\mathcal O\ne\varnothing$,
fix an annulus $J$ containing $y_\infty$ in its interior and
choose $\delta>0$ small. By \eqref{eq:crit-outward-mod},
$\rho_j(0,\cdot)\ge 3c_0/4$ on $y_\infty+[\delta,2\delta]$
for large $j$. By uniform continuity in time in $L^1(J)$, at each
time sufficiently close to zero some point of this interval has
density at least $c_0/2$. Applying \eqref{eq:crit-outward-mod} again
gives a lower bound $c_0/4$ on $y_\infty+[2\delta,3\delta]$.

For every $b\ge-2a/3$, \eqref{eq:crit-diss-hyp} controls
$\partial_y(u_j/y)$ on each such $Q$, and the stresses tend to zero
in $L^2(Q)$ by \eqref{eq:dissip-decomp}. Fix $0\le\phi\in C_c^\infty(\operatorname{int}J)$,
$\phi\not\equiv0$, and set
\[
 M_j=\int_J\phi\rho_j u_j y^2\,dy,\qquad
 N_j=\int_J\phi\rho_j y^3\,dy,\qquad V_j=M_j/N_j .
\]
Apply Poincar\'e's inequality with $N_j\ge c>0$ and test \eqref{eq:radial-sys}$_1$
and \eqref{eq:cons-mom} with $y\phi$ and $\phi\mathbf e_r$, respectively.
By \eqref{eq:crit-en-hyp}--\eqref{eq:crit-diss-hyp},
\begin{gather*}
 \int_I\|u_j-V_j y\|_{H^1(J)}^2\,d\tau\le C_Q\mathcal E_j\to0,\\
 |N_j'|\le C_Q,\qquad
 |M_j(t)-M_j(s)|\le C_Q\bigl(|t-s|+\mathcal E_j^{1/2}|t-s|^{1/2}\bigr).
\end{gather*}
Along a diagonal subsequence, $V_j\to V$ uniformly on $I$ with $V$ Lipschitz
and $u_j\to Vy$ in $L^2(I;H^1(J))$. The limits agree on overlaps.
Strong convergence and \eqref{eq:crit-ann-hyp} give both conservation laws on
$\operatorname{int}Q$. By smooth approximation of $V$ we may subtract $Vy$ times
the continuity equation from the radial momentum equation. Thus
$\partial_y P(\rho_\infty)=-\rho_\infty(V'+V^2)y$ in distributions.
This derivative is bounded and $\rho_\infty\ge c_Q$, so for almost every time
the Sobolev chain rule~\cite{Evans10} gives
\begin{equation}\label{eq:crit-lim-pde}
 \partial_y(\rho_\infty^{\gamma-1})
 =-\frac{\gamma-1}{\kappa\gamma}(V'+V^2)y .
\end{equation}
On any fixed annulus $J'\supset J$, \eqref{eq:crit-ann-hyp} gives
$(\log\rho_j)_y=L^{-1}\rho_j^{1-\alpha}(w_j-u_j)\ge-C_{J'}(1+|u_j|)$.
Passing to the limit on $Q$ yields
\begin{equation}\label{eq:crit-lim-slope}
 (\log\rho_\infty)_y\ge-C_{J'}(1+|V|y).
\end{equation}

By countability, choose $(\tau_0,y_0)\in\mathcal O$ where both spatial
relations hold at time $\tau_0$ on every relevant rational rectangle
and for every larger rational annulus. On the connected component
of the time slice containing $y_0$, $V(\tau_0)$ and $V'(\tau_0)$
are common to all overlapping rectangles. If the right endpoint $y_+$
were finite, \eqref{eq:crit-lim-slope} on one annulus containing
$[y_0,y_+]$ would give $\rho_\infty(\tau_0,\cdot)\ge c>0$ on $[y_0,y_+)$.
For small $\delta>0$, uniform $L^1$ convergence and time continuity
then give a point of density at least $c/2$ in
$[y_+-3\delta,y_+-2\delta]$ at each nearby time for all large $j$.
By \eqref{eq:crit-outward-mod} the density is at least $c/4$ on
$[y_+-\delta,y_++\delta]$, contradicting the definition of $y_+$.
Thus $y_+=\infty$. By \eqref{eq:crit-lim-pde},
$\rho_\infty(\tau_0,y)^{\gamma-1}$ is positive and affine in $y^2$
on $[y_0,\infty)$, contrary to \eqref{eq:crit-pres-int}.
\end{proof}

\begin{lemma}\label{lem:annular-conv}
Let $(\rho,\mathbf U)$ be a global positive strong solution under
\eqref{eq:coeff}. On each compact interval $J\subset(0,R_\Omega)$,
also allowing $J=[a_0,R]$ on the ball, assume that $\rho(t,\cdot)$
is uniformly bounded and equicontinuous for $t\ge0$ and that
\begin{equation}\label{eq:ann-diss-gen}
 \int_0^\infty\int_J \rho u^2 r^2\,dr\,dt<\infty .
\end{equation}
Then on every such interval
\begin{equation}\label{eq:ann-conv-conc}
 \lim_{t\to\infty}\sup_{r\in J}|\rho(t,r)-\bar\rho|=0.
\end{equation}
\end{lemma}

\begin{proof}
Given $t_j\to\infty$, set $(\rho_j,u_j)(\tau,r)=(\rho,u)(t_j+\tau,r)$.
The spatial hypotheses give compactness of the density slices in $C(J)$.
By the observation preceding Lemma~\ref{lem:crit-compact} and
\eqref{eq:energy-id}, a diagonal subsequence satisfies
$\rho_j\to\rho_\infty$ uniformly on every $[-1,1]\times J$.
By \eqref{eq:dissip-decomp},
$|S|^2\le C\rho^\alpha S:\nabla\mathbf U$, including at $b=-2a/3$.
Thus \eqref{eq:energy-id} and \eqref{eq:ann-diss-gen} give on $(-1,1)\times J$
\[
 \rho_j u_j,\ \rho_j u_j^2\to0\quad\text{in }L^1,\qquad
 \sigma_{rr,j},\ \sigma_{\vartheta\vartheta,j}\to0\quad\text{in }L^2.
\]
Hence \eqref{eq:radial-sys}$_1$ and \eqref{eq:cons-mom} give $\partial_{\tau}\rho_\infty=\partial_rP(\rho_\infty)=0$. In $\R^3$, Fatou's lemma and \eqref{eq:energy-id} force this constant to be $\bar\rho$. On $B_R(0)$ the same conclusion follows by conservation of mass, since \eqref{eq:energy-id} gives uniform integrability of $\rho$ with respect to $r^2\,dr$ through $\rho^\gamma$ for $\gamma>1$ or $\rho\log\rho$ for $\gamma=1$. This proves \eqref{eq:ann-conv-conc}, including the wall.
\end{proof}

By Proposition~\ref{prop:local}, each solution in the next three propositions is the restriction to $[0,T]$, $T<T_*$, of the unique maximal solution for its data.
When we invoke \eqref{eq:cond-hyp} on a shorter time interval, both bounds refer to that interval.

The next estimate will be used both on and below the BD line.
\begin{lemma}\label{lem:nonpositive-pressure}
Assume \eqref{eq:coeff}, $\alpha>2/3$, $h_-=-h\in[0,1)$ and $k=-2\beta>0$.
Let $d=\gamma-\alpha>0$, $Q=r^{1+h_-}\rho^d$, and let $H(t)$ be its
maximum on the material core up to time $t$. Suppose that $\rho$ is uniformly
bounded on the core away from zero radius and that
\[
 r^{h_-}w(t,r)\ge-C(1+H(t)).
\]
Then $H(t)\le C$ for $t<T_*$.
\end{lemma}

\begin{proof}
Suppose $Q(t_j,r_j)=H(t_j)=H_j\to\infty$. Then $r_j\to0$.
Put $p=(1+h_-)/d$. At time $t_j$, up to the first outward point
$b_j$ with $Q=H_j/2$, we have $H_jr^{-h_-}\le2r\rho^d$.
Such a point exists for large $j$ and $b_j\to0$.

If $pq_\alpha>1$, then $\gamma<3q_\alpha$, since
$3q_\alpha-\alpha-(1+h_-)q_\alpha=3\alpha-2-h_-q_\alpha>0$
by $h_-\le3\alpha-2$ and $h_-<1$. Integrate
$(\log Q)_r=(1+h_-)/r+(d/L)\rho^s(w-u)$ on $[r_j,b_j]$.
Using $\rho\ge cH_j^{1/d}r^{-p}$ and the kinetic energy gives
\[
 \log 2\le C\int_0^{b_j}\rho^{\gamma-q_\alpha}r\,dr
 +CH_j^{-q_\alpha/(2d)}
 \left(\int_0^{b_j}r^{pq_\alpha-2}\,dr\right)^{1/2}.
\]
Both terms tend to zero. For the first use H\"older's inequality with
$\int_0^{R_{\mathrm c}(t_j)}\rho^\gamma r^2\,dr\le C$ and
$(\gamma-q_\alpha)/\gamma<2/3$.

Assume now $pq_\alpha\le1$. Set
\[
 a_\gamma=\frac{2}{d+s},\qquad
 \ell_\gamma=\frac{\gamma-1}{d+s}=1-a_\gamma s,\qquad
 \delta=1-h_--ps .
\]
We have $\delta>0$ since $1-h_-\ge3s$, $p\le1/q_\alpha<3$
and $h_-<1$. Thus $\ell_\gamma-h_-=d\delta/(d+s)>0$.
Put $\epsilon_j=H_j^{-1/(\ell_\gamma-h_-)}$ and rescale the core
over the entire time interval $[0,t_j]$ by
\begin{equation}\label{eq:crit-rescale}
 (\widetilde\rho_j,\widetilde u_j)(\tilde\tau,y)
 =(\epsilon_j^{a_\gamma}\rho,\epsilon_j^{\ell_\gamma}u)
 \bigl(t_j+\epsilon_j^{1+\ell_\gamma}\tilde\tau,\epsilon_j y\bigr).
\end{equation}
Since $2\ell_\gamma=a_\gamma(\gamma-1)$ and $a_\gamma d=1+\ell_\gamma$,
\eqref{eq:radial-sys} is invariant and $\widetilde w_j=\epsilon_j^{\ell_\gamma}w$.
Suppressing tildes and indices for the rescaled functions, we have
\[
 y^{1+h_-}\rho^d\le1,\qquad w\ge-Cy^{-h_-},\qquad
 \int_{\text{rescaled core}}(\rho^\gamma+\rho u^2)y^2\,dy
 \le C\epsilon_j^{a_\gamma\gamma-3}.
\]
The last exponent is $(3q_\alpha-\gamma)/(d+s)\ge0$.
Equality in the first bound holds at $(0,x_j)$, where $x_j=r_j/\epsilon_j$.

For $f=y^{-h_-}+By^k$, the $By^k$ term cancels in $f_y-kf/y$
and contributes nonnegatively to $-\mathscr L f$ since $k\le1$.
By \eqref{eq:contact-res}, $yK\le Cy^{-h_-}$ and Young's inequality,
\begin{equation}\label{eq:below-bd-fplus}
 y\mathfrak R[f]\ge \frac{k}{2}B^2y^{2k}
       +(c\nu y^{h_--1}-C)y^{-2h_-}.
\end{equation}
As $\nu y^{h_--1}\ge Ly^{-\delta}$, this is positive near zero
and then everywhere for large fixed $B$. The initial and outer velocities
are bounded uniformly after rescaling. Hence comparison gives
$u_+\le Cy^{-h_-}$ for $y\le1$.

At the final time write $Q=y^{1+h_-}\rho^d$ in the scaled variables.
On $(0,1]$ we have $(\log Q)_y\ge-Cy^{\delta-1}$.
Thus $Q(z_j)\ge c>0$ for $z_j=\max(1,x_j)$.
Starting at $z_j$, stop when $Q$ first drops to $Q(z_j)/2$ or at
$2z_j$, whichever occurs first. This interval lies in the scaled core
since $\epsilon_j z_j\to0$. Denote its length in $\log y$ by $l_j$.
There $\rho\asymp z_j^{-p}$. If the drop occurs, integration as above
and Cauchy--Schwarz with the scaled kinetic energy give
\[
 \log 2\le C z_j^\delta l_j+C z_j^{(pq_\alpha-1)/2}l_j^{1/2}.
\]
In either case $l_j\ge c z_j^{-\delta}$. Thus
\[
 C\epsilon_j^{a_\gamma\gamma-3}\ge c z_j^{3-p\gamma}l_j
 \ge c z_j^{1-pq_\alpha}.
\]
This is impossible for $\gamma<3q_\alpha$. At $\gamma=3q_\alpha$ we
have $pq_\alpha<1$, so $1\le z_j\le C$ and $\widetilde\rho_j(0,z_j)\ge c$.
Local regularity gives $t_j>\epsilon_j^{1+\ell_\gamma}$ for large $j$.
On $[-1,0]\times(0,R_-/(2\epsilon_j))$ the scaled bounds give
\eqref{eq:crit-en-hyp} and \eqref{eq:crit-ann-hyp}. Since
$a_\gamma\alpha+\ell_\gamma=2$ at this endpoint,
\[
 \mathcal E_j\le C\int_{t_j-\epsilon_j^{1+\ell_\gamma}}^{t_j}
 \mathscr D(\tau)\,d\tau\longrightarrow0
\]
by \eqref{eq:energy-id} and absolute continuity of the integral.
This contradicts Lemma~\ref{lem:crit-compact}.
\end{proof}

We now convert the bounds on $w_-$ and $K$ into a density bound.

\begin{lemma}\label{lem:nonpositive-cap}
Under \eqref{eq:coeff}, suppose $h_-=-h\in[0,1)$ and $k=-2\beta>0$.
If $r^{h_-}w_-$ and $r^{1+h_-}K$ are uniformly bounded on the material
core, then so are $\rho$ and $r^{h_-}u_+$.
\end{lemma}

\begin{proof}
Put $m_\eta=m(t,2\eta)$ for $0<2\eta<R_-$. The superlinear growth
of $\mathcal H$ and \eqref{eq:energy-id} imply $m_\eta\to0$ uniformly
in time. Averaging $\rho r^3$ against $dr/r$ on $[\eta,2\eta]$ gives
$r_a$ there with $\rho(t,r_a)r_a^3\le m_\eta/\log 2$. Integrating
\[
 ((\rho r^3)^\alpha)_r
 =\frac{\alpha}{L}\rho(w-u)r^{3\alpha}+3\alpha\rho^\alpha r^{3\alpha-1}
\]
from $r\le\eta$ to $r_a$ and using the kinetic energy yields
\[
 \sup_{r\le\eta}(\rho r^3)^\alpha
 \le C\bigl(m_\eta^\alpha+\eta^{3\alpha-h_--2}m_\eta
                +\eta^{3\alpha-2}m_\eta^{1/2}\bigr).
\]
Since $2+h_-\le3\alpha$ and $h_-<1$, uniformly in time as $r\downarrow0$,
\begin{equation}\label{eq:rho-r3-vanish}
 \rho r^3\to0,\qquad
 \nu r^{h_--1}=L(\rho r^3)^{\alpha-1}r^{h_-+2-3\alpha}\to\infty .
\end{equation}
For $f=r^{-h_-}+Br^k$, the calculation in \eqref{eq:below-bd-fplus}
applies with the assumed bounds on $w_-$ and $K$. The second limit
makes the residual positive near zero, and a fixed large $B$ ensures
positivity elsewhere and dominates the initial and outer values.
Thus $u\le f$ and
\begin{equation}\label{eq:below-bd-slope}
 \nu(\log\rho)_r=w-u\ge-Cr^{-h_-}.
\end{equation}
For $\alpha<1$, integration gives
$\rho(t,r)^{\alpha-1}\ge\rho(t,r_1)^{\alpha-1}-Cr_1^{1-h_-}$
for $r\le r_1$. By \eqref{eq:rho-r3-vanish} choose $r_1$ so small
that the first term is at least twice the error. For $\alpha=1$
integrate the logarithmic bound directly. In both cases
Lemma~\ref{lem:radial-density-weight} controls $\rho$ for $r\ge r_1$ on the core.
\end{proof}
\begin{proposition}\label{prop:below-bd}
Assume \eqref{eq:coeff}, $b<2a(\alpha-1)$ and $(\alpha,b)\ne(1,-2a/3)$. Every positive strong solution on $[0,T]\times\Omega$ satisfies \eqref{eq:cond-hyp} for some $q>3$, with $\underline m,M,L_0$ independent of $T$.
\end{proposition}

\begin{proof}
Let $h_-=-h\in(0,1)$ and $k=-2\beta\in[h_-,1]$. For $z_w=r^{h_-}w$, \eqref{eq:w-weighted} gives
\begin{equation}\label{eq:z-below-bd}
 \Dt z_w+K(\rho)z_w=K(\rho)r^{h_{-}}u+h_{-}r^{h_{-}-1}u^{2}=h_{-}r^{h_{-}-1}\left(u+\frac{K(\rho)r}{2h_{-}}\right)^{2}-\frac{K(\rho)^{2}r^{1+h_{-}}}{4h_{-}},
\end{equation}
and \eqref{eq:ball-weighted-cap} gives $r^{2+h_-}\rho^\alpha\le C$ on the core. Integrating \eqref{eq:z-below-bd} along trajectories yields
\begin{equation}\label{eq:z-lower-sq}
 z_{w,-}(t,r(t,m))\le C+\frac{1}{4h_{-}}\sup_{0\le\tau\le t,\,0<y\le R_{\mathrm{c}}(\tau)}\bigl(y^{1+h_{-}}K(\rho(\tau,y))\bigr).
\end{equation}

If $\gamma>\alpha$, Lemma~\ref{lem:nonpositive-pressure} now gives
$r^{1+h_-}K(\rho)\le C$. This bound is immediate for $\gamma=\alpha$.

Thus \eqref{eq:z-lower-sq} bounds $z_{w,-}$. Lemma~\ref{lem:nonpositive-cap} gives $\rho\le M$ and
$u_+\le Cr^{-h_-}$. In particular, $\nu\ge\nu_*>0$ and $K\le C$.
For $f=-M_0r^{-h_-}$ with $M_0$ large, $w\ge f$ and
$\alpha(f_r-kf/r)\ge K$. Since $ff_r<0$ and $\mathscr L f>0$,
\eqref{eq:contact-res} gives $u\ge f$. Thus $|u|\le Cr^{-h_-}$.

Take $\ell\in(0,k)$ with $\ell>\alpha(k-\ell)$ and $f_\pm=\pm Br^\ell$. At first contact, $Br^{\ell+h_-}\le C$, so $r+Br^{1+\ell}\to0$ as $B\to\infty$. In \eqref{eq:contact-res}, $\alpha(f_\pm'-kf_\pm/r)-K$ has sign $\mp$ for large $B$. Dropping the favourable $w_+$ term and using $w_-\le Cr^{-h_-}$ gives
\[
 \pm\mathfrak R[f_\pm]\ge Br^{\ell-2}
 \bigl[\nu_*(1-\ell)(\ell+2)-C(Br^{1+\ell}+r^{1-h_-})\bigr]>0.
\]
Hence
\begin{equation}\label{eq:below-bd-u}
 |u(t,r)|\le C_u r^{\ell}\qquad(0\le t\le T,\ 0\le r\le R_{\mathrm{c}}(t)).
\end{equation}
By \eqref{eq:below-bd-slope}, $(\log\rho)_r\ge-C_0r^{-h_-}$. For fixed $t$ put
\[
 \mu_*(r)=\rho(t,r)^\alpha\exp\left(\frac{\alpha C_0}{1-h_-}r^{1-h_-}\right),\qquad
 g_{\mathrm s}(r)=\frac{u(t,r)}{r}-\frac{u(t,R_{\mathrm c}(t))}{R_{\mathrm c}(t)}.
\]
Then $\rho^\alpha\le\mu_*\le C\rho^\alpha$ and $\mu_*'\ge0$. Since $g_{\mathrm s}(R_{\mathrm c}(t))=0$ and $g_{\mathrm s}=O_t(1)$ at zero, integration by parts gives
\begin{equation*}
\int_{0}^{R_{\mathrm{c}}(t)}\mu_* g_{\mathrm{s}}^{2}r^{2}\,dr
+ \frac{1}{3}\int_{0}^{R_{\mathrm{c}}(t)}\mu_*' g_{\mathrm{s}}^{2}r^{3}\,dr
= -\frac{2}{3}\int_{0}^{R_{\mathrm{c}}(t)}\mu_* g_{\mathrm{s}}\left(u_r-\frac{u}{r}\right)r^{2}\,dr,
\end{equation*}
where $r g_{\mathrm s}'=u_r-u/r$. Cauchy--Schwarz, $\rho\le M$ and $u_r^2\le 2(u_r-u/r)^2+2u^2/r^2$ imply
\begin{equation}\label{eq:below-bd-strain}
 \int_{0}^{R_{\mathrm{c}}(t)}\rho^{\alpha}\left(u_r^{2}+\frac{u^{2}}{r^{2}}\right)r^{2}\,dr\le C\mathscr D(t)+C|u(t,R_{\mathrm{c}}(t))|^{2}\mathbf{1}_{\{\Omega=\R^{3}\}}.
\end{equation}
Test \eqref{eq:z-below-bd} by $z_w\,dm$. Substitute
$\rho w=\rho u+(L/\alpha)(\rho^\alpha)_r$ in the quadratic term
and integrate by parts. The boundary term at zero vanishes, giving
\begin{align*}
\MoveEqLeft[2]\frac{1}{2}\frac{d}{dt}\int_{0}^{m_{\mathrm{c}}}z_w^{2}\,dm
 + \int_{0}^{m_{\mathrm{c}}}K(\rho)z_w^{2}\,dm\\*
={}& \int_{0}^{m_{\mathrm{c}}}K(\rho)r^{h_{-}}u z_w\,dm
 + h_{-}\int_{0}^{R_{\mathrm{c}}(t)}\rho u^{3}r^{2h_{-}+1}\,dr
 + \frac{h_{-}L}{\alpha}\Bigl[\rho^{\alpha}u^{2}r^{2h_{-}+1}\Bigr]_{r=R_{\mathrm{c}}(t)}\\
&\quad - \frac{h_{-}L}{\alpha}\int_{0}^{R_{\mathrm{c}}(t)}\rho^{\alpha}\bigl(2u u_r r^{2h_{-}+1} + (2h_{-}+1)u^{2}r^{2h_{-}}\bigr)\,dr.
\end{align*}
Using \eqref{eq:below-bd-u}, $K\le C$ and $\rho\le M$, we obtain
\begin{align*}
 \frac{1}{2}\frac{d}{dt}\int_0^{m_{\mathrm c}}z_w^2\,dm
 +\frac{1}{2}\int_0^{m_{\mathrm c}}Kz_w^2\,dm
 \le{}& C\int_0^{R_{\mathrm c}(t)}\rho^\alpha(u^2+r|uu_r|)\,dr+C|u(t,R_{\mathrm c}(t))|^2\\
 \le{}& C\mathscr D(t)+C|u(t,R_{\mathrm c}(t))|^2,
\end{align*}
where we used \eqref{eq:below-bd-strain}. Integrating in time and using \eqref{eq:ext-traces} or $u(t,R)=0$, we get
\begin{equation}\label{eq:zsq-unweighted}
 \sup_{0\le t\le T}\int_{0}^{m_{\mathrm{c}}}z_w(t,m)^{2}\,dm+\int_{0}^{T}\int_{0}^{m_{\mathrm{c}}}K(\rho)z_w^{2}\,dm\,d\tau\le C.
\end{equation}

\emph{Global existence and the lower density bound.} Set $N_z(t)=1+\max_{[0,t]\times[0,m_{\mathrm c}]}z_{w,+}$, $\ell_1=(1-h_-)/2$ and $\chi_1=\max\{0,1-\ell/\ell_1\}<1$.
If $\ell\ge\ell_1$, then $r^{h_--1}u^2\le C$ by \eqref{eq:below-bd-u}.
Otherwise fix $0<t_1<T_*$ and compare $u$ on $[0,t_1]$ with $f_{\pm,1}=\pm D_1 N_z(t_1)^{\chi_1/2}r^{\ell_1}$. At first contact \eqref{eq:below-bd-u} gives $r^{1-h_-}N_z(t_1)\le(C_u/D_1)^{2/\chi_1}$, so \eqref{eq:contact-res} yields
\begin{align*}
 \pm\mathfrak{R}[f_{\pm,1}]
 \ge{}& (1-\ell_1)(\ell_1+2)\nu_* D_1 N_z(t_1)^{\chi_1/2}r^{\ell_1-2}
 - C D_1^{2}N_z(t_1)^{\chi_1}r^{2\ell_1-1}\\*
 &\quad- C D_1 N_z(t_1)^{\chi_1/2+1}r^{\ell_1-1-h_{-}}
 - C N_z(t_1)r^{-h_{-}} > 0
\end{align*}
for large $D_1$ independent of $t_1$, since $D_1N_z(t_1)^{\chi_1/2}r^{1+\ell_1}\le C_u r^{1+\ell}$. Thus $r^{h_--1}u^2\le C N_z(t_1)^{\chi_1}$ in either case. Along trajectories \eqref{eq:z-below-bd} gives
\[
\begin{gathered}
 D^+N_z(t)\le C N_z(t)^{\chi_1}
 \quad\Longrightarrow\quad N_z(t)\le C(1+t)^{1/(1-\chi_1)},\\
 |(\log\rho)_r|\le C(1+t)^{1/(1-\chi_1)}r^{-h_-}.
\end{gathered}
\]
Integrate from a point with $\rho\ge c>0$ given by mass conservation on the ball or \eqref{eq:ext-band} in $\R^3$. If $T_*<\infty$, this gives \eqref{eq:cond-hyp} for $3<q<3/h_-$ up to $T_*$. Hence $T_*=\infty$ by Proposition~\ref{prop:conditional}(1).

On each fixed annulus \eqref{eq:below-bd-strain} and \eqref{eq:ext-traces}
give \eqref{eq:ann-diss-gen}. By \eqref{eq:zsq-unweighted} in the core
and \eqref{eq:ext-traces} outside, $\sqrt\rho(w-u)$ is bounded in
$L^2$ there, uniformly in time. Since $\rho_r=\rho^{2-\alpha}(w-u)/L$
and $\rho\le M$, this gives spatial equicontinuity. Lemma~\ref{lem:annular-conv}
and dominated convergence now imply
\[
 \sup_{0\le r\le R_-}|3m(t,r)-\bar\rho r^3|
 \le3\int_0^{R_-}|\rho(t,y)-\bar\rho|y^2\,dy\longrightarrow0.
\]
Fix $0<m_B<\bar\rho R_-^3/6$. On $[m_B/2,m_B]$, we have
$r(t,m)\asymp m^{1/3}$ and $\rho,\widehat\rho\to\bar\rho$ uniformly as $t\to\infty$.
Take $\chi$ decreasing from one to zero there and set $r_B=r(t,m_B)$.
In \eqref{eq:Fsigma-id} take $\sigma=2+h_-\le3\alpha$ and $D=\rho(t,0)$.
Since $h=-h_-$, we need upper bounds for $((W_\sigma)_m)_+P$
and $W_\sigma u^2/r^3$.
Since $(\log\rho)_r\ge-Cr^{-h_-}$, $\widehat\rho\le e^{Cr^{1-h_-}}\rho$. Where $(W_\sigma)_m>0$, we have $\rho<\widehat\rho=3m/r^3$, so $(W_\sigma)_mP\le C m^{-1}W_\sigma P r^{1-h_-}\le C m^{-\sigma/3}\rho^{\gamma-1}$. By $W_\sigma\asymp r^\sigma m^{-\sigma/3}$, $r\ge cm^{1/3}$ and \eqref{eq:below-bd-u}, $W_\sigma u^2/r^3\le C(m^{-\sigma/3}+m^{-1+2\ell/3})$. Since $\sigma<3$,
\[
 \int_0^{m_B}W_\sigma\left(\frac{u^2}{r^3}+\frac{|u|}{r^2}\right)\,dm\le C(m_B^{1-\sigma/3}+m_B^{2\ell/3}).
\]
Below $e=o(1)$ means $\lim_{m_B\downarrow0}\limsup_{t\to\infty}|e|=0$. Since $-\chi_m$ has unit integral, $\mathfrak B\to c_0\bar\rho^{\gamma-\sigma/3}$ for fixed $m_B$. Thus $F'\ge c_0(\bar\rho^{\gamma-\sigma/3}-D^{\gamma-\sigma/3})-o(1)$.
Let $G(Y)=Y^{1-p_\sigma}/(1-p_\sigma)$ for $p_\sigma<1$ and $G(Y)=\log Y$ for $p_\sigma=1$. Since $G'=W_\sigma$ and $(W_\sigma)_m(X-Y)\le0$, we integrate
\[
 -W_\sigma X_m=-[W_\sigma(X-Y)+G(Y)]_m+(W_\sigma)_m(X-Y)
\]
against $\chi$ to obtain $F\le G((L/\alpha)D^\alpha)-G((L/\alpha)\bar\rho^\alpha)+o(1)$. Thus $D\le\bar\rho/2$ implies $F\le-c_*<0$. Conversely, if $D\ge\bar\rho-\delta$ with $\delta<\bar\rho/4$, the lower bound on $(\log\rho)_r$ gives $\rho\ge\bar\rho/2$ on $[0,r_B]$ for small $m_B$ at late times. Hence
\[
 \int_0^{r_B}|\rho_r|\,dr=\rho(t,r_B)-D+2\int_0^{r_B}(\rho_r)_-\,dr\le\delta+Cr_B^{1-h_{-}}+o(1),
\]
so $F\ge-C\delta-o(1)$. Choose $C\delta<c_*/4$, then fix $m_B$ sufficiently small. At all sufficiently late times, $F\le-c_*/2$ implies $D<\bar\rho-\delta$, hence $F'\ge c_\delta>0$. Thus $F$ eventually stays above $-c_*/2$ and $D>\bar\rho/2$. This, $(\log\rho)_r\ge-Cr^{-h_-}$ and positivity on finite intervals give $\rho\ge\underline m>0$. Now $K\ge c>0$ and $r^{h_--1}u^2\le C N_z^{\chi_1}$, so \eqref{eq:z-below-bd} yields $N_z\le C+C N_z^{\chi_1}$, hence $N_z\le C$. Together with \eqref{eq:ext-band}--\eqref{eq:ext-traces} this proves \eqref{eq:cond-hyp} for $3<q<3/h_-$.
\end{proof}

\begin{proposition}\label{prop:bd-line}
Assume \eqref{eq:coeff} and $b=2a(\alpha-1)$, i.e., $h=0$. Every positive strong solution on $[0,T]\times\Omega$ satisfies \eqref{eq:cond-hyp} for some $q>3$, with $\underline m,M,L_0$ independent of $T$.
\end{proposition}

\begin{proof}
In this case $L=2a\alpha$, $\beta=(\alpha-1)/\alpha\in[-\frac{1}{2},0]$, and \eqref{eq:w-transport} reduces to
\begin{equation}\label{eq:bd-w}
 \Dt w+K(\rho)w=K(\rho)u.
\end{equation}
For $h=0$, the identity \eqref{eq:W-L2} has zero right-hand side.
It holds on each compact existence interval by \eqref{eq:strong-class},
without a uniform lower density bound. Since
$\rho K(w-u)^2=L\kappa\gamma\rho^{\alpha+\gamma-1}|\nabla\log\rho|^2$
and $\rho(w-u)^2=(L/(\alpha-1/2))^2|\nabla\rho^{\alpha-1/2}|^2$,
combining it with \eqref{eq:energy-id} yields
\begin{equation}\label{eq:bd-entropy}
\begin{aligned}
 &\sup_{0\le t\le T}\int_{\Omega}\left(\frac{1}{2}\rho|w|^{2}+|\nabla\rho^{\alpha-1/2}|^{2}\right)\,d\mathbf{x}
 +\int_0^T\mathscr D(\tau)\,d\tau\\
 &\quad +\int_{0}^{T}\int_{\Omega}\rho^{\alpha+\gamma-1}|\nabla\log\rho|^{2}\,d\mathbf{x}\,d\tau\le C.
\end{aligned}
\end{equation}
Integrating $(\rho^{\alpha-1/2})_r$ from $R_{\mathrm c}(t)$ gives $\rho(t,r)\le C(1+r^{-1/(2\alpha-1)})$ on the core. The Sobolev inequality applied to $(\rho^{\alpha-1/2}-(A_0/2)^{\alpha-1/2})_+$, extended by zero in the ball case, gives for large $A_0$
\begin{equation}\label{eq:bd-L6a3}
 \sup_{0\le t\le T}\int_{\{\rho>A_0\}}\rho^{6\alpha-3}\,d\mathbf{x}\le C.
\end{equation}

\emph{Case 1. $2/3\le\alpha<1$.}
Put $A_1=C_0(1+\max r\rho^{\gamma-\alpha})$,
with the maximum taken on the core up to time $T$.
Take $C_0$ so large that $u,w>-A_1$ initially and on the outer trajectory, and $2(1-\alpha)A_1\ge rK(\rho)$. At the wall $w_t+Kw=0$,
and in $\R^3$ we use \eqref{eq:ext-traces}. Until the first contact of $u$ with $-A_1$, \eqref{eq:bd-w} gives along each trajectory
\[
 w(t)+A_1\ge (w(0)+A_1)\exp\Bigl(-\int_0^t K(\rho)\,d\tau\Bigr)>0 .
\]
At an interior contact $u_r=0$, $u_{rr}\ge0$ and $2\alpha\beta=-2(1-\alpha)$, so \eqref{eq:u-expanded} gives
\[
 u_t \ge \frac{2\nu}{r^{2}}A_1 + \left(\frac{2(1-\alpha)}{r}A_1 - K(\rho)\right)(w+A_1) > 0
\]
contrary to $u_t\le0$. Thus $u,w\ge-A_1$.
If $\gamma\le3\alpha-1$, the pointwise bound following
\eqref{eq:bd-entropy} gives $rK\le C$. Otherwise $\alpha>2/3$.
Taking $T=t$ in the lower bound for $w$ verifies the hypothesis of
Lemma~\ref{lem:nonpositive-pressure} with $h_-=0$ and
$k=2(1-\alpha)/\alpha$. Hence $rK\le C$ in this case as well.

Now $A_1\le C$, so Lemma~\ref{lem:nonpositive-cap} bounds $\rho$
and $u_+$, including at $\alpha=2/3$. Equation \eqref{eq:bd-w}
then gives $|w|\le C$. Thus $|(\log\rho)_r|=|w-u|/\nu\le C$
on the core. Integrating from a point with $\rho\ge c>0$ gives
the lower density bound. Together with \eqref{eq:ext-band} and
\eqref{eq:ext-traces} in $\R^3$, this proves \eqref{eq:cond-hyp}.

\emph{Case 2. $\alpha=1$, $b=0$.}
We use the same velocity moments for both density bounds. For $p\ge4$ set
\[
 Y_p(t)=\int_\Omega\rho(|u|^p+|w|^p)\,d\mathbf x .
\]
Test \eqref{eq:radial-sys}$_2$ by $|u|^{p-2}u$ and \eqref{eq:bd-w}
by $\rho|w|^{p-2}w$. Since $P_r=\rho K(w-u)$,
$P_r(|w|^{p-2}w-|u|^{p-2}u)\ge0$. Hence
\begin{align*}
 \frac{Y_p'}p+L\int_\Omega\rho|u|^{p-2}
 \left((p-1)u_r^2+2\frac{u^2}{r^2}\right)d\mathbf x
 \le -2\int_\Omega P_r|u|^{p-2}u\,d\mathbf x .
\end{align*}
On the ball put $\chi\equiv0$. In $\R^3$ take a smooth radial cutoff and write
$P=(P-\chi P(\bar\rho))+\chi P(\bar\rho)$, where $\chi$ vanishes
on $B_{R_+}$ and equals one outside $B_{2R_+}$. The term with $\chi'$
is bounded by $C^p\mathscr D$ by \eqref{eq:ext-traces} and
$Q_{\mathrm{ext}}^2\le C\mathscr D$.
Integrating the other term by parts and absorbing half the dissipation
by Young's inequality leaves
$Cp\int_\Omega\rho^{-1}|P-\chi P(\bar\rho)|^2|u|^{p-2}\,d\mathbf x$.
Outside $B_{R_+}$ this is bounded by $C^p\mathscr D$ since
$\rho\ge c$, $\|P-\chi P(\bar\rho)\|_{L^2}\le C$ there and
$|u|^{p-2}\le C^{p-4}Q_{\mathrm{ext}}^2$.
Thus on either domain, with $C$ independent of $p$,
\begin{equation}\label{eq:linear-moments}
 \frac{Y_p'}p+L\int_\Omega\rho\frac{|u|^p}{r^2}\,d\mathbf x
 \le C^p\mathscr D+Cp\int_{B_{R_+}}\rho^{2\gamma-1}|u|^{p-2}\,d\mathbf x .
\end{equation}

First take $p=4$. On $\rho\le A_0$ the last integral is bounded
by $C\mathscr D$. Choose $A_0$ so large that $\rho>A_0/2$ only
in the interior of the core. There $r\rho\le C$ by \eqref{eq:bd-entropy}.
Hence $r^4\rho^{3\gamma-5}=(r\rho)^4\rho^{3\gamma-9}\le C$ for $\gamma\le3$.
Young's inequality gives on $\rho>A_0$
\[
 \rho^{2\gamma-1}u^2\le\varepsilon\rho u^4/r^2
 +C_\varepsilon\rho^{4\gamma-3}r^2
 \le\varepsilon\rho u^4/r^2+C_\varepsilon\rho^{\gamma+2}/r^2 .
\]
Apply Hardy's inequality~\cite{HLP52} to
$(\rho^{\gamma/2}-(A_0/2)^{\gamma/2})_+$, extended by zero. It follows that
\[
 Y_4'\le C\mathscr D+C\|\rho\|_{L^\infty}^2
                   \|\nabla\rho^{\gamma/2}\|_{L^2}^2 .
\]
For $g=(\rho^{1/4}-A_0^{1/4})_+$, \eqref{eq:bd-L6a3} gives
$\|g\|_{L^{12}}\le C$, and $4L|g_r|\le\rho^{1/4}|w-u|$.
Gagliardo--Nirenberg interpolation~\cite{Nir59} yields
\[
 \|\rho\|_{L^\infty}^2\le C(1+\|g\|_{L^\infty}^8)
 \le C(1+\|g\|_{L^{12}}^4\|\nabla g\|_{L^4}^4)\le C(1+Y_4).
\]
Thus \eqref{eq:bd-entropy} and Gr\"onwall's inequality bound $Y_4$ and $\rho$ uniformly.

Now $\rho^{2\gamma-1}\le C\rho$. For $p>4$, Young's inequality on
$r\le R_+$ gives
\[
 Cp|u|^{p-2}\le \frac L2\frac{|u|^p}{r^2}
              +(C_1p)^{(p-2)/2}\frac{u^2}{r^2}.
\]
This follows by writing $|u|^{p-2}=(u^2)^{2/(p-2)}(|u|^p)^{(p-4)/(p-2)}$.
Since $Y_p(0)\le C^p$, integrating \eqref{eq:linear-moments} gives
\[
 Y_p(t)\le(Cp)^{p/2},\qquad
 \|\nabla\rho^{1/p}\|_{L^p}
 =\frac{\|\rho^{1/p}(w-u)\|_{L^p}}{Lp}\le Cp^{-1/2}.
\]
There is $r_0\le R_{\mathrm c}(t)$ with $\rho(t,r_0)\ge c_0>0$.
By H\"older's inequality the oscillation of $\rho^{1/p}$ on the core is at most
\[
 C p^{-1/2}\left(\int_0^{R_+}r^{-2/(p-1)}\,dr\right)^{1-1/p}
 \le C p^{-1/2}.
\]
Fix $p$ large enough that this is below $c_0^{1/p}/2$.
The resulting lower bound and $Y_4\le C$ give \eqref{eq:cond-hyp} with $q=4$.
\end{proof}

\begin{proposition}\label{prop:linear-stokes}
Let $\alpha=1$, $b=-2a/3$ and $1\le\gamma\le3$. Every positive strong solution on $[0,T]\times\Omega$ extends globally and satisfies \eqref{eq:cond-hyp} for some $q>3$, with $\underline m,M,L_0$ independent of $T$.
\end{proposition}

\begin{proof}
Now $L=4a/3$, $\beta=-1/2$, $h=-1$, $\nu=L$ and $K=(\kappa\gamma/L)\rho^{\gamma-1}$. Since $\sigma_{rr}=L\rho(u_r-u/r)=-2\sigma_{\vartheta\vartheta}$, we have $\rho\Dt u=(\sigma_{rr})_r+3\sigma_{rr}/r-P_r$. For $z_w=rw=ru+Lr(\log\rho)_r$, \eqref{eq:w-weighted} reads
\begin{equation}\label{eq:stokes-z}
\Dt z_w + K(\rho)z_w = K(\rho)ru + u^{2} = \left(u+\frac{K(\rho)r}{2}\right)^{2} - \frac{K(\rho)^{2}r^{2}}{4}.
\end{equation}

\emph{Step 1. An estimate for $z_w$.} Take $B=R$, $\chi=1$ on the ball. In $\R^3$ choose $B>4R_+$ and a smooth cutoff $0\le\chi\le1$ supported in $[0,B)$ and equal to one on $[0,B/2]$. Multiply \eqref{eq:stokes-z} by $\chi\rho z_wr^2$ and \eqref{eq:radial-sys}$_2$ by $-\chi r^4u$. Adding and integrating by parts gives
\begin{equation}\label{eq:stokes-diff-id}
\begin{aligned}
\MoveEqLeft[2]\frac{d}{dt}\int_{0}^{B}\frac{1}{2}\chi\rho\bigl(z_w^{2}-r^{2}u^{2}\bigr)r^{2}\,dr
+ L\kappa\gamma\int_{0}^{B}\chi\rho^{\gamma-2}\rho_r^{2}r^{4}\,dr\\*
={}& \int_{0}^{B}\chi\rho u^{2}(z_w-ru)r^{2}\,dr
- \int_{0}^{B}\chi u r(r^3\sigma_{rr})_r\,dr
+ \frac{1}{2}\int_{0}^{B}\chi'\rho u\bigl(z_w^{2}-r^{2}u^{2}\bigr)r^{2}\,dr\\*
={}& L\int_{0}^{B}\chi\rho\left(u_r-\frac{u}{r}\right)^{2}r^{4}\,dr
- 5L\int_{0}^{B}\chi\rho u^{2}r^{2}\,dr\\*
&\quad + L\int_{0}^{B}\chi'\rho\left(u\left(u_r-\frac{u}{r}\right)r^{4}-u^{2}r^{3}\right)\,dr
+ \frac{1}{2}\int_{0}^{B}\chi'\rho u\bigl(z_w^{2}-r^{2}u^{2}\bigr)r^{2}\,dr,
\end{aligned}
\end{equation}
where we used $\Dt(ru)=u^2+r\Dt u$ and $P_r=L K(\rho)\rho_r$ to cancel the mixed term. On the ball $u(t,R)=0$. In $\R^3$, by Young's inequality and Lemma~\ref{lem:exterior}(2)--(3), the terms with $\chi'$ are bounded by the integrable function
\begin{equation*}
C_B\left(\mathscr D(t) + \int_{B/2}^{B}\bigl(u^{2}+w^{2}\bigr)\,dr\right).
\end{equation*}
Using $r^4\le B^2r^2$ and \eqref{eq:energy-id}, we move the term with coefficient $-5L$ to the left of \eqref{eq:stokes-diff-id} and integrate in time to obtain
\begin{equation}\label{eq:stokes-diff-energy}
\sup_{0\le t<T_*}\int_{0}^{B/2}\rho z_w^{2}r^{2}\,dr
+ \int_{0}^{T_*}\int_{0}^{B/2}\bigl(\rho^{\gamma-2}\rho_r^{2}r^{4}+\rho u^{2}r^{2}\bigr)\,dr\,d\tau \le C_B
\end{equation}
with $B/2$ replaced by $R$ on the ball. Integrating $\partial_r(\rho r^{3})=\rho r^{2}(3+(z_w-ru)/L)$ from $0$ to $r\in(0,R_{\mathrm{c}}(t)]$ via Cauchy--Schwarz against \eqref{eq:energy-id} and \eqref{eq:stokes-diff-energy} gives
\begin{equation}\label{eq:stokes-mass-cap}
\rho(t,r)r^{3} \le 3m(t,r) + \frac{m(t,r)^{1/2}}{L}\bigl(\|z_w(t)\|_{L^{2}(0,m_{\mathrm{c}})}+\|ru(t)\|_{L^{2}(0,m_{\mathrm{c}})}\bigr) \le C m(t,r)^{1/2},
\end{equation}
so $\rho\le C\delta^{-3}$ on $[\delta,R_{\mathrm c}(t)]$.

\emph{Step 2. Bounds near the origin.} Consider $I=[\tau_0,\tau_1)\subset[0,T_*)$, starting from a regular state at $\tau_0$. By \eqref{eq:contact-res},
\begin{equation*}
\mathfrak{R}[A r^{p}] = L(1-p)(p+2)A r^{p-2} + (2p-1)A^{2}r^{2p-1} + \left((1-p)A r^{p-2}+\frac{K(\rho)}{r}\right)z_w - K(\rho)A r^{p}.
\end{equation*}
Suppose $K\le K_1 r^{-2\eta_1}$, $\eta_1<1/8$, and $z_{w,-}\le M_-$ on the core throughout $I$, with $z_{w,-}\le Cr^{\eta_s}$ for some $\eta_s>0$ or $z_{w,-}\le L/8$ on $0<r\le\delta$. For $f_{+,\mathrm s}=B_1r^{3/4}$, $f_{-,\mathrm s}=-B_1r^{1/4}$ and $B_1>(4/3)K_1R_+^{3/4-2\eta_1}$ sufficiently large, we obtain
\begin{equation}\label{eq:stokes-barriers}
\begin{aligned}
\mathfrak{R}[f_{+,\mathrm{s}}]
\ge{}& \left(\frac{11}{16}L-\frac{1}{4}z_{w,-}\right)B_1 r^{-5/4} + \frac{1}{2}B_1^{2}r^{1/2} - K_1 r^{-2\eta_1}\bigl(z_{w,-}r^{-1}+B_1 r^{3/4}\bigr) > 0,\\
\mathfrak{R}[f_{-,\mathrm{s}}]
\le{}& \left(-\frac{27}{16}L+\frac{3}{4}z_{w,-}\right)B_1 r^{-7/4} - \frac{1}{2}B_1^{2}r^{-1/2} + K_1 B_1 r^{1/4-2\eta_1} < 0,
\end{aligned}
\end{equation}
where we used $(3/4)B_1 r^{-3/4}>K$ to discard the $z_{w,+}$ term. The quadratic terms dominate on $[\delta,R_{\mathrm c}(t)]$ for fixed small $\delta$. Since $u=O_T(r)$ on $[\tau_0,T]\subset I$, first contact at zero is impossible. Thus $u_+\le B_1r^{3/4}$ and $u_-\le B_1r^{1/4}$ on $I$.

We next show that \eqref{eq:cond-hyp} holds uniformly on $I$ if $z_{w,-}\le M_-$,
\begin{equation}\label{eq:stokes-z-small}
\lim_{\delta\to 0^{+}}\sup_{t\in I,\,0<r\le\delta}z_{w,-}(t,r) = 0,
\end{equation}
and one of the following conditions holds. In case (a), $1<\gamma\le3$, $\tau_1<\infty$ and $K(\rho)r^2\to0$ uniformly on $I$ as $r\to0^+$. In case (b), $\gamma=1$ and $\tau_1\le\infty$. In (a) the upper density bound is independent of $\tau_1$ for fixed initial values at $\tau_0$, $M_-$ and uniform moduli at zero.

Take $\varepsilon_2=L/64$, $\varepsilon_1=L/1024$ and $\delta$ small so that $z_{w,-}\le\varepsilon_1$ on $I\times(0,\delta]$. In (a) require also $Kr^2\le\varepsilon_1$ there. For $f_+=\varepsilon_2 r^{-1}+B_1r^{3/4}$ we have
\begin{align*}
-L\mathscr{L}f_+ ={}& 2L\varepsilon_2 r^{-3}+\frac{11}{16}LB_1 r^{-5/4},\\
f_+\left(2f_{+,r}-\frac{f_+}{r}\right) ={}& -3\varepsilon_2^{2}r^{-3}-\frac{5}{2}\varepsilon_2 B_1 r^{-5/4}+\frac{1}{2}B_1^{2}r^{1/2},
\end{align*}
so in (a), dropping the nonnegative $z_{w,+}$ term, we get on $(0,\delta]$
\[
\mathfrak{R}[f_+]
\ge \bigl(2L\varepsilon_2-3\varepsilon_2^{2}-3\varepsilon_1\varepsilon_2-\varepsilon_1^{2}\bigr)r^{-3}
+ \frac{1}{2}B_1^{2}r^{1/2}
+ \left(\frac{11}{16}L-\frac{5}{2}\varepsilon_2-\frac{5}{4}\varepsilon_1\right)B_1 r^{-5/4} > 0,
\]
and the quadratic term dominates on $[\delta,R_{\mathrm c}(t)]$ for large $B_1$. Hence $u_+\le f_+$. Integrating $((\log\rho)_r)_-\le z_{w,-}/(Lr)+u_+/L$ from $\delta$ inwards and using \eqref{eq:stokes-mass-cap} gives $\rho\le Cr^{-\eta_1}$, $\eta_1=(\varepsilon_1+\varepsilon_2)/L<1/8$, so $K\le K_1r^{-2\eta_1}$. In (b), $K=\kappa/L$ and we take $\eta_1=0$.

In either case \eqref{eq:stokes-barriers} yields $u_+\le B_1r^{3/4}$ and $u_-\le B_1r^{1/4}$. Integrating again gives $\rho\le Cr^{-\eta}$ and $m\le Cr^{3-\eta}$ with $\eta=\varepsilon_1/L$. In (a), put $a_1=\min\{\gamma-1,1/2\}$. By \eqref{eq:stokes-mass-cap},
\begin{equation*}
K(\rho)r^{2} = \frac{\kappa\gamma}{L}(\rho r^{3})^{a_1}\rho^{\gamma-1-a_1}r^{2-3a_1}
\le C m^{a_1/2}r^{2-3a_1-\eta(\gamma-1-a_1)} \le C m^{a_1/2},
\end{equation*}
since $2-3a_1-\eta(\gamma-1-a_1)>0$. Integration of \eqref{eq:stokes-z} along trajectories with $|z_w(\tau_0,m)|\le C_{\tau_0}m^{1/2}$ yields
\begin{equation}\label{eq:stokes-zminus-pow}
z_{w,-}(t,m) \le C m^{a_1/2} \le C r^{\eta_{-}},\qquad \eta_{-} = \frac{(3-\eta)a_1}{2} > 0,
\end{equation}
so $((\log\rho)_r)_{-}\le C r^{-1+\eta_{-}}+C r^{3/4}$ is integrable at $0$ and \eqref{eq:stokes-mass-cap} yields $\rho\le M$ on $I$ independently of $\tau_1$.

Thus $K\le K_M$ in both cases. From \eqref{eq:stokes-z} and $|u|\le Cr^{1/4}$ we get $|z_w|\le C_I$ by finiteness of $\tau_1$ in (a) and constant damping in (b). Take $r_a<R_-/2$ with $Cr_a^{3-\eta}\le m_{\mathrm c}/2$. By mass conservation and \eqref{eq:stokes-mass-cap}, some $y(t)\in[r_a,R_{\mathrm c}(t)]$ satisfies $c_a\le\rho(t,y(t))\le C_a$. Integrating $|(\log\rho)_r|\le C_I/(Lr)+Cr^{1/4}$ from $y(t)$ and using $m_r=\rho r^2$ gives, for some $A_I\ge1$,
\begin{equation*}
\rho(t,r) \ge c_I r^{A_I},\qquad
m(t,r) \ge c_I r^{3+A_I}\qquad (t\in I,\ 0<r\le R_{\mathrm c}(t)).
\end{equation*}
Taking $t=\tau\in I$ and $r=r(\tau,m)$ gives $r(\tau,m)\le C_I m^{1/(3+A_I)}$ for $0<m\le m_{\mathrm c}$.
Substituting $|K(\rho)ru|+u^{2}\le C r^{1/2}\le C_I m^{1/(2(3+A_I))}$ into Duhamel's formula for \eqref{eq:stokes-z} yields
\begin{equation*}
|z_w(t,m)| \le C_I m^{\zeta_I} \le C_I r^{\sigma_I},\qquad \zeta_I = \frac{1}{2(3+A_I)},\qquad \sigma_I = (3-\eta)\zeta_I > 0.
\end{equation*}
Thus $|(\log\rho)_r|\le C_I r^{-1+\sigma_I}+C r^{1/4}$ is integrable from $y(t)$, giving $0<\underline{\rho}_I\le\rho\le\overline{\rho}_I$, and belongs to $L^{q}(\Omega)$ for $3<q<\min\{4,3/(1-\sigma_I)\}$ by Lemma~\ref{lem:exterior} on $\R^{3}$, proving the claim.

\emph{Step 3. Global existence.}

For $1<\gamma\le3$ we first prove
\begin{equation}\label{eq:stokes-Kr2-vanish}
\lim_{\delta\to 0^{+}}\sup_{0\le t<T_*,\,0<r\le\delta}K(\rho(t,r))r^{2} = 0.
\end{equation}
When $1<\gamma<3$, fix $p\in(\gamma-1,\frac{2\gamma}{3})$ and $\delta_p=\frac{\gamma-1}{p}\in(0,1)$, and for any $T\in(0,T_*)$ set
\begin{equation*}
H_T = 1 + \sup_{0\le t\le T,\,0<r\le R_{\mathrm{c}}(t)}r^{2}\bigl(\rho(t,r)^{p}-1\bigr)_+.
\end{equation*}
By \eqref{eq:stokes-z}, $z_{w,-}+K(\rho)r^2\le C(1+H_T^{\delta_p})$. Since
\[
 \partial_r\bigl(r^2(\rho^p-1)_+\bigr)
 =2r(\rho^p-1)_++\frac{p}{L}\mathbf{1}_{\{\rho>1\}}\rho^p r(z_w-ru),
\]
integration up to $R_{\mathrm c}(t)$ and \eqref{eq:energy-id} give
\begin{align*}
 r^2(\rho^p-1)_+
 \le{}& C+C(1+H_T^{\delta_p})\int_{\{\rho>1\}\cap(0,R_{\mathrm c}(t))}\rho^p y\,dy
 +C\int_{\{\rho>1\}\cap(0,R_{\mathrm c}(t))}\rho^p|u|y^2\,dy\\
 \le{}& C(1+H_T^{\delta_p})\left(\int_0^{R_+} y^{(\gamma-2p)/(\gamma-p)}\,dy\right)^{1-p/\gamma}
 +C\left(\int_0^{R_{\mathrm c}(t)}(1+\rho^\gamma)y^2\,dy\right)^{1/2}\\
 \le{}& C(1+H_T^{\delta_p}),
\end{align*}
where we used $p<2\gamma/3$ and $2p-1<\gamma$.
Hence $H_T\le C$ uniformly in $T$ and $K(\rho)r^{2}\le C r^{2-2(\gamma-1)/p}$, proving \eqref{eq:stokes-Kr2-vanish}. When $\gamma=3$, set $Q_{\mathrm{cr}}=r\rho$ and
\begin{equation*}
S_* = \sup_{0\le t\le T,\,0\le r\le R_{\mathrm{c}}(t)}Q_{\mathrm{cr}}(t,r),
\end{equation*}
so $z_{w,-}\le C(1+S_*^2)$ by \eqref{eq:stokes-z}. Since $R_{\mathrm c}(t)\rho(t,R_{\mathrm c}(t))\le C_e$, for $S_*>2C_e$ take the interval $I$ in $\zeta_r=\log r$ from a maximum to the first outward level $S_*/2$. Integrating $(\log Q_{\mathrm{cr}})_{\zeta_r}=1+(z_w-ru)/L$ gives
\begin{align*}
\log 2
\le{}& \int_{I}\frac{z_{w,-}+ru_+}{L}\,d\zeta_r
\le C\bigl(1+S_*^{2}\bigr)|I| + C S_*^{-1/2}\left(\int_{I}Q_{\mathrm{cr}}(ru)^{2}\,d\zeta_r\right)^{1/2}|I|^{1/2}\\
\le{}& C\bigl(1+S_*^{2}\bigr)|I| + C S_*^{-1/2}|I|^{1/2},
\end{align*}
hence $|I|\ge c(1+S_*^{2})^{-1}$ and
\begin{equation*}
C \ge \int_{I}Q_{\mathrm{cr}}^{3}\,d\zeta_r \ge c\frac{S_*^{3}}{1+S_*^{2}},
\end{equation*}
so $S_*\le C$. If $r_j\to0$ and $r_j\rho(t_j,r_j)\ge c_0>0$, use \eqref{eq:crit-rescale} with $\epsilon_j=r_j$, $a_3=\ell_3=1$ and $R_j=R_-/(2r_j)$. Now $\widetilde\rho_j(0,1)\ge c_0$, $\widetilde\rho_j\le C/y$ and $\widetilde w_j\ge-C/y$. The same local energy and dissipation estimates give a contradiction to Lemma~\ref{lem:crit-compact}. This proves \eqref{eq:stokes-Kr2-vanish} at $\gamma=3$.

For $1<\gamma\le3$, \eqref{eq:stokes-mass-cap} gives
$Kr^2\le C_\delta m^{(\gamma-1)/2}$ where $r\ge\delta>0$.
Together with \eqref{eq:stokes-Kr2-vanish}, this implies
$\sup_{0\le t<T_*}K(\rho(t,m))r(t,m)^2\to0$ as $m\downarrow0$.
Since $z_{w,-}(0,m)\le Cm^{1/2}$ and $m(t,r)\le Cr^{3-3/\gamma}$, \eqref{eq:stokes-z} gives \eqref{eq:stokes-z-small} uniformly up to $T_*$. Apply Step 2(a) on intervals $[0,T)$ with $T<T_*$. For finite $T_*$ all bounds are uniform up to $T_*$, contradicting Proposition~\ref{prop:conditional}(1). The bound $\rho\le M$ and \eqref{eq:stokes-zminus-pow} are uniform even for $T_*=\infty$.

For $\gamma=1$ we have $K=\kappa/L$. Splitting at $\rho=r^{-3/2}$ and using \eqref{eq:energy-id} gives
\begin{equation}\label{eq:stokes-iso-mass}
\sup_{0\le t<T_*}m(t,r) \le C\left(r^{3/2}+\frac{1}{\log(e+r^{-3/2})}\right) \to 0\qquad (r\to 0^{+}).
\end{equation}
If $T_*<\infty$, choose $t_0\in(0,T_*)$ with $T_*-t_0<\pi/(2K)$. By \eqref{eq:strong-class}, $z_{w,-}(t_0,m)\le C_0m^{1/2}$. With $A(t)=(K/2)\tan(K(t-t_0)/2)$, $A(t_0)=0$, $A'=A^2+K^2/4$ and $0\le A\le K/2$. By \eqref{eq:stokes-z},
\begin{equation*}
(\Dt+K)\bigl(z_w + C_0 m^{1/2} + A(t)r^{2}\bigr)
= \left(u + \left(\frac{K}{2}+A(t)\right)r\right)^{2} + K C_0 m^{1/2} \ge 0.
\end{equation*}
Integrating along characteristics from $t=t_0$ gives
\begin{equation*}
z_{w,-}(t,m) \le C_0 m^{1/2} + \frac{K}{2}r(t,m)^{2}\qquad \bigl(t_0\le t<T_*,\ 0<m\le m_{\mathrm{c}}\bigr),
\end{equation*}
which with \eqref{eq:stokes-iso-mass} gives \eqref{eq:stokes-z-small} on $[t_0,T_*)$. Step 2(b) and Proposition~\ref{prop:conditional}(1) contradict $T_*<\infty$.

\emph{Step 4. Uniform bounds.}
On fixed annuli, \eqref{eq:stokes-mass-cap} and \eqref{eq:ext-band}
bound $\rho$ from above. Taking $B$ large in $\R^3$,
\eqref{eq:stokes-diff-energy} gives \eqref{eq:ann-diss-gen}
and a uniform $L^2$ bound on $\sqrt\rho\,w=\sqrt\rho\,z_w/r$ there.
Thus $\rho_r=\rho(w-u)/L$ is uniformly bounded in $L^2$
by \eqref{eq:energy-id}. Lemma~\ref{lem:annular-conv} gives
$\rho\to\bar\rho$ uniformly on each such annulus, up to the wall.

For $\gamma=1$ and $0<\delta<R_-$, $\rho\ge\bar\rho/2$ on $[\delta/2,\delta]$ for large $t$. Positivity on compact time intervals then gives
\begin{equation*}
\inf_{t\ge 0}m(t,\delta) > 0,\qquad
\lim_{m\to 0^{+}}\sup_{t\ge 0}r(t,m) = 0,
\end{equation*}
because $0<m<\inf_{t\ge 0}m(t,\delta)$ forces $r(t,m)<\delta$ for all $t\ge 0$. Integrating \eqref{eq:stokes-z} from $t=0$ gives
\begin{equation*}
z_{w,-}(t,m) \le C m^{1/2} + \frac{K}{4}\sup_{\tau\ge 0}r(\tau,m)^{2} \to 0\qquad (m\to 0^{+}),
\end{equation*}
so \eqref{eq:stokes-iso-mass} gives \eqref{eq:stokes-z-small} on $[0,\infty)$. Step 2(b) now proves \eqref{eq:cond-hyp}.

For $1<\gamma\le3$, $\rho\le M$ and $K\le K_M$ globally. By \eqref{eq:stokes-zminus-pow} and $u_+\le B_1r^{3/4}$, with $\eta_0=\min\{\eta_-,1/4\}$ we have
\begin{equation}\label{eq:stokes-neg-slope}
\bigl((\log\rho)_r\bigr)_{-} \le \frac{z_{w,-}}{Lr} + \frac{u_+}{L} \le C_0 r^{-1+\eta_0}\qquad \bigl(0<r\le R_{\mathrm{c}}(t)\bigr),
\end{equation}
so $\mu_*(r)=\rho(t,r)\exp\bigl(\frac{C_0}{\eta_0}r^{\eta_0}\bigr)$ satisfies $\rho\le\mu_*\le C\rho$ and $\mu_*'\ge 0$ on $(0,R_{\mathrm{c}}(t)]$. Repeating the integration by parts of \eqref{eq:below-bd-strain} with $\alpha=1$ and this weight $\mu_*$ yields
\begin{equation}\label{eq:stokes-strain}
\int_{0}^{R_{\mathrm{c}}(t)}\rho\left(u_r^{2}+\frac{u^{2}}{r^{2}}\right)r^{2}\,dr \le C\mathscr D(t) + C Q_{\mathrm{ext}}(t)^{2}\mathbf{1}_{\{\Omega=\R^{3}\}}.
\end{equation}
Take $Q_{\mathrm{ext}}=0$ on the ball. Fix $R_0>R_+$ and set $\ell_s(r)=1+\log(R_0/r)$. For $v_s=u/r$, \eqref{eq:u-expanded} gives
\begin{equation}\label{eq:vs-eq}
v_{s,t} = L\left(v_{s,rr}+\frac{4}{r}v_{s,r}\right) + \bigl(L(\log\rho)_r - u\bigr)v_{s,r} - v_s^{2} - \frac{P'(\rho)(\log\rho)_r}{r}.
\end{equation}
Take $0<e_s<\min\{\eta_0,1/2\}$ and $LB_s>\max_{0\le y\le M}P'(y)$.
Choose $r_0$ small and then $A_s$ large enough for strict comparison initially and at $r_0$.
At first contact in $0<r<r_0$ with $g_+=A_s-r^{e_s}$ or $g_-=-A_s+B_s\log(r/r_0)$, use \eqref{eq:vs-eq}, \eqref{eq:stokes-neg-slope} and the bounds $u_+\le B_1r^{3/4}$, $u_-\le B_1r^{1/4}$ from \eqref{eq:stokes-barriers}. Since $u<0$ at lower contact,
\begin{align*}
 v_{s,t}\big|_{v_s=g_+}
 \le{}& -Le_s(e_s+3)r^{e_s-2}+Cr^{e_s-1/4}+C(r^{e_s-2+\eta_0}+r^{-2+\eta_0})<0,\\
 v_{s,t}\big|_{v_s=g_-}
 \ge{}& \frac{3LB_s}{r^2}+(LB_s-P'(\rho))\frac{(\log\rho)_r}{r}-\frac{B_su}{r}-\frac{u_-^2}{r^2}\\
 \ge{}& \frac{3LB_s}{r^2}-C_{B_s}r^{-2+\eta_0}-B_1^2r^{-3/2}>0 .
\end{align*}
At zero, $v_s(t,r)=u_r(t,0)+O_T(r^{1/2})$ on $[0,T]$, excluding first upper contact since $e_s<1/2$. Hence
\begin{equation}\label{eq:stokes-signed-u}
u_+(t,r) \le C r,\qquad u_{-}(t,r) \le C r\ell_s(r)\qquad \bigl(0<r\le R_{\mathrm{c}}(t)\bigr).
\end{equation}

Choose $0<c_0<\bar\rho$ with $\rho(t,R_{\mathrm c}(t))>c_0$ for all $t$. Let $s_*(t)$ be the largest radius in the core with $\rho\le c_0/2$, or zero if none exists. Interpret $s_*^p\ell_s(s_*)^k$ by continuity at zero for $p>0$. By annular convergence $s_*\to0$. For large $t$, $2s_*<R_{\mathrm c}(t)$. Testing \eqref{eq:stokes-z} by $m^{-1/3}z_w$ gives
\begin{equation}\label{eq:stokes-zw-m}
\begin{aligned}
\MoveEqLeft[2]\frac{1}{2}\frac{d}{dt}\int_{0}^{m_{\mathrm{c}}}m^{-1/3}z_w^{2}\,dm + \frac{1}{2}\int_{0}^{m_{\mathrm{c}}}m^{-1/3}K(\rho)z_w^{2}\,dm\\*
\le{}& \frac{1}{2}\int_{0}^{m_{\mathrm{c}}}m^{-1/3}K(\rho)r^{2}u^{2}\,dm + \int_{\{m\in(0,m_{\mathrm{c}}):\,r(t,m)\ge 2s_*(t)\}}m^{-1/3}u^{2}z_w\,dm\\
&\quad + \int_{\{m\in(0,m_{\mathrm{c}}):\,r(t,m)<2s_*(t)\}}m^{-1/3}u^{2}z_w\,dm
= I_1 + I_2 + I_3.
\end{aligned}
\end{equation}
On $\{r\ge 2s_*(t)\}$, we have $m\ge c r^{3}$ and $K(\rho)\ge c>0$. By Cauchy--Schwarz, \eqref{eq:stokes-signed-u} and \eqref{eq:stokes-strain},
\begin{equation}\label{eq:stokes-I2}
\begin{aligned}
I_2
\le{}& \frac{1}{4}\int_{0}^{m_{\mathrm{c}}}m^{-1/3}K(\rho)z_w^{2}\,dm + C\int_{2s_*(t)}^{R_{\mathrm{c}}(t)}\rho r^3\ell_s(r)^2u^2\,dr\\
\le{}& \frac{1}{4}\int_{0}^{m_{\mathrm{c}}}m^{-1/3}K(\rho)z_w^{2}\,dm + C\bigl(\mathscr D(t)+Q_{\mathrm{ext}}(t)^{2}\bigr),
\end{aligned}
\end{equation}
and the same region contributes at most $C(\mathscr D+Q_{\mathrm{ext}}^2)$ to $I_1$. For $r<2s_*$, use $m^{-1/3}\le Cr^{-2}\rho^{-2/3}$ from \eqref{eq:stokes-mass-cap}, $z_w=ru+Lr(\log\rho)_r$, \eqref{eq:stokes-neg-slope} and \eqref{eq:stokes-signed-u} to obtain
\begin{equation*}
\begin{aligned}
\MoveEqLeft[2]\int_{\{m\in(0,m_{\mathrm{c}}):\,r(t,m)<2s_*(t)\}}m^{-1/3}\left(\frac{1}{2}K r^{2}u^{2} + u^{2}z_w\right)\,dm\\*
\le{}& C\int_{0}^{2s_*(t)}\bigl(\rho^{\gamma-2/3}r^{4}\ell_s(r)^{2} + \rho^{1/3}r^{4}\ell_s(r)^{3}\bigr)\,dr + C\int_{\{\rho_r>0\}\cap(0,2s_*(t))}r u^{2}(\rho^{1/3})_r\,dr\\
\le{}& C s_*(t)^{5}\ell_s(s_*(t))^{3} + C s_*(t)^{3}\ell_s(s_*(t))^{2}\left(M^{1/3}+\int_{0}^{2s_*(t)}r^{-1+\eta_0}\,dr\right)\\
\le{}& C s_*(t)^{3}\ell_s(s_*(t))^{2}.
\end{aligned}
\end{equation*}
For $s_*(t)>0$, the difference of $\rho^{\gamma/2}$ between $s_*(t)$ and $R_{\mathrm c}(t)$ is bounded below by a positive constant. Set
\begin{equation*}
D_{\rho,3}(t) = \int_{0}^{R_{\mathrm{c}}(t)}\left|\bigl(\rho^{\gamma/2}\bigr)_r\right|^{2}r^{3}\,dr.
\end{equation*}
Cauchy--Schwarz with weight $r^3$, $m^{-1/3}\ge cr^{-1}$ and \eqref{eq:stokes-strain} give
\begin{equation}\label{eq:stokes-sstar}
\begin{aligned}
s_*(t)^{2} \le{}& C D_{\rho,3}(t)
\le C\int_{0}^{m_{\mathrm{c}}}m^{-1/3}K(\rho)(z_w-ru)^{2}\,dm\\
\le{}& C\left(\int_{0}^{m_{\mathrm{c}}}m^{-1/3}K(\rho)z_w^{2}\,dm + \mathscr D(t) + Q_{\mathrm{ext}}(t)^{2} + s_*(t)^{5}\ell_s(s_*(t))^{2}\right).
\end{aligned}
\end{equation}
The term $Cs_*^5\ell_s(s_*)^2$ in \eqref{eq:stokes-sstar} is $o(s_*^2)$. Substituting \eqref{eq:stokes-I2}--\eqref{eq:stokes-sstar} and the remaining bound on $I_1$ into \eqref{eq:stokes-zw-m} gives, for $t\ge T_1$ large,
\[
 \frac{1}{2}\frac{d}{dt}\int_0^{m_{\mathrm c}}m^{-1/3}z_w^2\,dm
 +\left(\frac{1}{4}-C s_*\ell_s(s_*)^2\right)\int_0^{m_{\mathrm c}}m^{-1/3}Kz_w^2\,dm
 \le C\bigl(\mathscr D(t)+Q_{\mathrm{ext}}^2\bigr).
\]
Choose $T_1$ so that the coefficient on the left is at least $1/8$. Integrating and using \eqref{eq:stokes-sstar} again yields
\begin{equation}\label{eq:stokes-Drho3}
\int_{0}^{\infty}D_{\rho,3}(\tau)\,d\tau < \infty.
\end{equation}

By \eqref{eq:stokes-signed-u} we may choose $C_1$ so that
$\Phi_s'\ge u_-$, where
\begin{equation*}
\Phi_s(r) = \int_{0}^{r}C_1 y\ell_s(y)\,dy,
\end{equation*}
and set $\widetilde{z}_w=z_w+\Phi_s(r)$ together with
\begin{equation*}
N_r(t) = \max\Bigl\{N_0,\ \sup_{0\le\tau\le t,\,0\le m\le m_{\mathrm{c}}}\widetilde{z}_w(\tau,m)\Bigr\}.
\end{equation*}
By \eqref{eq:stokes-z} and \eqref{eq:stokes-signed-u},
\begin{equation*}
\Dt\widetilde{z}_w + K(\rho)\widetilde{z}_w
= K(\rho)\bigl(ru+\Phi_s\bigr) + u^{2} + \Phi_s'u
\le K(\rho)\bigl(ru+\Phi_s\bigr) + C r^{2}\ell_s(r).
\end{equation*}
Choose $N_0\ge1$ above the initial and outer values of $\widetilde z_w$. Indeed, $\partial_t z_w+Kz_w=0$ at the wall, while \eqref{eq:ext-traces} bounds $z_w$ at $R_2(t)$. Require also $N_0\ge2(ru+\Phi_s)$ and $(\kappa\gamma/L)(c_0/4)^{\gamma-1}(r/R_0)N_0\ge2Cr^2\ell_s(r)$ throughout the core.
Since $\Dt\widetilde z_w$ is bounded on compact time intervals, $N_r$ is locally Lipschitz.
Where $N_r'(t)>0$, the maximum must occur at $t$ and some $0<m<m_{\mathrm c}$, since an earlier maximum would make $N_r$ constant to the left.
For this fixed $m$, $N_r-\widetilde z_w(\cdot,m)$ has a minimum at $t$. Thus at $r=r(t,m)$,
\[
 0<N_r'(t)=\Dt\widetilde z_w(t,m)\le Cr^2\ell_s(r)-K(\rho)(N_r(t)-ru-\Phi_s)
 \le Cr^2\ell_s(r)-\frac{1}{2}K(\rho)N_r(t),
\]
which by the choice of $N_0$ forces $K(\rho)\le \frac{\kappa\gamma}{L}(\frac{c_0}{4})^{\gamma-1}(r/R_0)$, i.e., $\rho(t,r)\le\frac{c_0}{4}(r/R_0)^{1/(\gamma-1)}$.

Letting $y>r$ be the first outward radius with $\rho(t,y)=c_0/2$, integrating $(\log\rho)_r\le C N_r/r$ over $[r,y]$ yields
\begin{equation*}
\frac{1}{\gamma-1}\log\frac{R_0}{r}
\le \log\frac{\rho(t,y)}{\rho(t,r)}
\le C N_r(t)\log\frac{y}{r}.
\end{equation*}
Since $N_r\ge1$ and $z^2(1+\log(1/z))$ is bounded for $0<z\le1$,
\[
 r^{2}\ell_s(r) \le C r^2\left(1+N_r(t)\log\frac{y}{r}\right)
 \le C N_r(t)y^{2}\left(\frac{r}{y}\right)^{2}\left(1+\log\frac{y}{r}\right)
 \le C N_r(t)y^{2}.
\]
Since $y\le s_*(t)$, \eqref{eq:stokes-sstar} gives $y^2\le C D_{\rho,3}(t)$. Thus $N_r'\le C D_{\rho,3}N_r$. By \eqref{eq:stokes-Drho3}, Gr\"onwall's inequality and \eqref{eq:stokes-zminus-pow}, $|z_w|\le C$ uniformly. It follows that $(\log\rho)_r\le K_{\mathrm m}/r$. Integrating from $R_{\mathrm c}(t)$ yields $\rho(t,r)\ge c r^{K_{\mathrm m}}$ and
\begin{equation*}
c r^{3+K_{\mathrm{m}}} \le m(t,r) \le C r^{3}\qquad \bigl(0\le r\le R_{\mathrm{c}}(t)\bigr).
\end{equation*}
Fix $0<\delta_s<\min\{1/2,(1+(\gamma-1)K_{\mathrm m})^{-1}\}$.
We claim
\[
 |Kru|+u^2\le Cr^{\delta_s}\bigl(K+D_{\rho,3}(t)\bigr).
\]
Indeed, by \eqref{eq:stokes-signed-u} only $r^2\ell_s(r)^2$ needs
attention. If $\rho\ge(c_0/4)(r/R_0)^{K_{\mathrm m}\delta_s}$, then
$r^2\ell_s(r)^2\le Cr^{\delta_s}K$ by the choice of $\delta_s$.
Otherwise, at the first outward radius $y$ with $\rho(t,y)=c_0/2$,
integration of $(\log\rho)_r\le K_{\mathrm m}/r$ gives
$y/r\ge c(R_0/r)^{\delta_s}$. Hence
$r^2\ell_s(r)^2\le Cr^{\delta_s}y^2\le Cr^{\delta_s}D_{\rho,3}(t)$
by \eqref{eq:stokes-sstar}. Integrating \eqref{eq:stokes-z} with
$r(\tau,m)\le Cm^{1/(3+K_{\mathrm m})}$ and using \eqref{eq:stokes-Drho3} gives
\begin{align*}
 |z_w(t,r(t,m))|
 \le{}& C m^{\delta_s/(3+K_{\mathrm m})}
 \left(1+\int_0^t e^{-\int_\tau^t K\,d\tilde\tau}
                 \bigl(K+D_{\rho,3}(\tau)\bigr)\,d\tau\right)\\
 \le{}& C r(t,m)^{3\delta_s/(3+K_{\mathrm m})},
\end{align*}
so $|(\log\rho)_r|\le Cr^{-1+3\delta_s/(3+K_{\mathrm m})}$. Integrating from $R_{\mathrm c}(t)$ gives $\rho\ge\underline m>0$. Taking $3<q<3/(1-3\delta_s/(3+K_{\mathrm m}))$ and using \eqref{eq:ext-traces} in $\R^3$ proves \eqref{eq:cond-hyp}.
\end{proof}

\subsection{Positive radial weights above the BD curve}\label{sec:lower-trans}

Set $H=2h$ and define
\begin{equation}\label{eq:Rw-region}
\mathcal R_w=\left\{(\alpha,h):\frac{2}{3}<\alpha\le1,\quad 0<H\le1+6s<3,\quad
  \alpha\ge\frac{3}{4}\ \text{or}\ H\ge\frac{1}{2}\right\}.
\end{equation}
Proposition~\ref{prop:iso-weight} treats $\alpha=2/3$, $1/2\le H\le3$. We consider $0<H<1/2$, $\alpha<3/4$ in Section~\ref{sec:smallcoupling}.
With the notation of \eqref{eq:coefficients} and Subsection~\ref{sec:common}, set
\[
\begin{gathered}
c_\alpha = 3\alpha-2 = q_\alpha-s,\qquad p_* = \frac{c_\alpha}{q_\alpha},\qquad v_* = 1-p_* = \frac{s}{q_\alpha},\\
d = \gamma-\alpha,\qquad p_S = \alpha+\gamma-1,\qquad n = 3-H,\qquad k_0 = \frac{1-H}{q_\alpha}.
\end{gathered}
\]
On the ball let $B=R$ and $\chi\equiv1$. In $\R^3$ fix $B>16R_+$ and a smooth radial cutoff $0\le\chi\le1$, equal to one on $[0,B/2]$ and supported in $[0,B)$.

By \eqref{eq:energy-id} and Lemma~\ref{lem:exterior},
\begin{equation*}
\Xi(t) = \mathscr D(t) + \mathbf{1}_{\{\Omega=\R^{3}\}}\int_{B/4}^{B}w(t,r)^{2}\,dr,
\qquad \int_{0}^{T}\Xi(\tau)\,d\tau \le C.
\end{equation*}
For $0\le n<3$, $j>2$ and $z\ge0$, define
\[
\begin{gathered}
Y(t) = 1+\frac12\int_0^B\chi\rho(3u^2+w^2)r^{n-1}\,dr,\\
\mathcal{C}(t) = \int_{0}^{B}\chi\rho u_{-}^{3}r^{n-2}\,dr,\qquad
S_1(t) = \int_{0}^{B}\chi\rho^{p_S}|(\log\rho)_r|^{2}r^{n-1}\,dr,\\
D_w(t) = \int_{0}^{B}\chi\rho^{\alpha}\left(u_r^{2}+\frac{u^{2}}{r^{2}}\right)r^{n-1}\,dr,\qquad
M_{j,z}(t) = \frac{1}{j}\int_{0}^{B}\chi\rho u_{-}^{j}r^{2+z}\,dr,\\
N_{j,z}(t) = \int_{0}^{B}\chi\rho u_{-}^{j+1}r^{1+z}\,dr,\qquad
D_{j,z}(t) = \int_{0}^{B}\chi\rho^{\alpha}u_{-}^{j-2}\left(u_r^{2}+\frac{u^{2}}{r^{2}}\right)r^{2+z}\,dr,
\end{gathered}
\]
where $D_w$ is used only for $n>0$. At $n=0$ we replace it by the
dissipation in Proposition~\ref{prop:iso-weight}. The viscous quadratic form is
\begin{equation}\label{eq:Q-visc}
 Q_{\mathrm{visc}}(\xi_1,\xi_2)
 =3\xi_1^2+2\left(6\beta-3h-\frac h\alpha\right)\xi_1\xi_2
 +\left(6(1+\beta-2\beta h)+\frac h\alpha(2h-1)\right)\xi_2^2 .
\end{equation}
The factor $3$ in $Y$ works throughout the range $0<h\le1/2+3s$.
Indeed, $h\le1/2+3s$ and $\alpha\ge2/3$ give
\[
 0\le\frac{3\alpha-2}{6\alpha}
 \le\frac{2(3-h)}{3\alpha}-\frac32\le\frac32-h .
\]
Substituting $2\alpha\beta=h-2s$ in \eqref{eq:Q-visc} gives
\begin{equation}\label{eq:det-Q-visc}
 \frac{\det Q_{\mathrm{visc}}}{9}
 =\frac94-h^2-\left(\frac{2(3-h)}{3\alpha}-\frac32\right)^2
 \ge h(3-2h).
\end{equation}
Thus the form is positive definite for $0<h<3/2$ in this range.
At $h=3/2$ we have $\alpha=2/3$, $\beta=5/8$ and
$Q_{\mathrm{visc}}(\xi_1,\xi_2)=3(\xi_1-\xi_2)^2$.
We use the following local estimate twice. Put $B_0=B$ on the ball
and $B_0=B/2$ in $\R^3$. For $0<r<B_0$, $l=2,3$ and
$0\le V\in H^1_{\mathrm{loc}}(0,B_0)$, we have
\begin{equation}\label{eq:local-power-trace}
 \rho(r)^\alpha V(r)^l
 \le C\left(\frac1r+\frac{Y}{\rho(r)^{q_\alpha}r^{n-1}}\right)
 \int_{r/2}^r\rho^\alpha V^{l-2}(V^2+y^2V_y^2)\,dy .
\end{equation}
Indeed let $I$ be the largest interval ending at $r$ in $[r/2,r]$
on which $\rho\ge\rho(r)/2$. Averaging $V^l$ on $I$ and integrating
its derivative bounds the left side by $C/|I|$ times the integral.
If $|I|<r/2$, the density at the left endpoint is $\rho(r)/2$.
Cauchy--Schwarz and $(\rho^{q_\alpha/2})_y=q_\alpha\sqrt\rho\,(w-u)/(2L)$
give $\rho(r)^{q_\alpha}\le C|I|r^{1-n}Y$, proving \eqref{eq:local-power-trace}.
\begin{lemma}\label{lem:lower-coarse}
Suppose $2/3<\alpha\le1$, $0<H\le1+6s<3$ and $1\le\gamma\le6\alpha-3$.
\begin{enumerate}[label=(\arabic*),leftmargin=2em]
\item Every positive strong solution on $[0,T]\times\Omega$ satisfies
\begin{equation}\label{eq:Y-density-cap}
\rho(t,r)^{q_\alpha} \le C Y(t)
\begin{cases}
1, & 0<n<2,\\
1+\log(B/r), & n=2,\\
r^{H-1}, & 2<n<3,
\end{cases}
\qquad (0<r\le B).
\end{equation}
For some fixed $M_1>1$ and every $0<e\le n+1$ with $e\ge n-2$,
\begin{equation}\label{eq:large-density-point}
 \rho^{p_S+\gamma(e+2-n)/3}r^e\le C_e S_1(t)
 \qquad (0<r\le B,\ \rho(t,r)>M_1).
\end{equation}
Moreover,
\begin{equation}\label{eq:Y-cubic}
 Y'+c_1(D_w+S_1)\le C\mathcal C+C\Xi Y .
\end{equation}
Furthermore, for any $j>2$ and $z\ge 0$ with $\mathfrak{D}(j,z,\beta)>0$,
\begin{equation}\label{eq:Mj-gen}
(M_{j,z})'(t) + c D_{j,z}(t) + \frac{z}{j}N_{j,z}(t)
\le \int_{0}^{B}\chi P_r u_{-}^{j-1}r^{2+z}\,dr + C\Xi(t),
\end{equation}
and if $z\le p_*(j-2)-H$, then for every $\varepsilon>0$,
\begin{align}
\int_{\{r\rho^{q_\alpha}\le 1\}\cap(0,B)}\chi\rho u_{-}^{3}r^{n-2}\,dr
\le{}& \varepsilon D_w(t) + C_{\varepsilon}N_{j,z}(t),\label{eq:cubic-low}\\
\int_{\{r\rho^{q_\alpha}>1\}\cap(0,B)}\chi\rho u_{-}^{3}r^{n-2}\,dr
\le{}& \varepsilon D_w(t) + C_{\varepsilon}\mathscr D(t)Y(t).\label{eq:cubic-high}
\end{align}
\item Suppose in addition that there is a $j\ge4$ such that
\begin{equation}\label{eq:unshifted-j-cond}
z = p_*(j-2) - H > 0,\qquad
\mathfrak{D}(j,z,\beta) > 0,\qquad
0 \le z + \frac{j-4}{3} + H - 1 \le 3.
\end{equation}
Then there exists $C>0$, independent of $T$ and $\inf_{[0,T]\times\Omega}\rho$, such that
\begin{equation}\label{eq:lower-budget}
\sup_{0\le t\le T}\bigl(Y(t)+M_{j,z}(t)\bigr) + \int_{0}^{T}\bigl(D_w+S_1+D_{j,z}+N_{j,z}\bigr)\,d\tau \le C.
\end{equation}
Thus $Y(t)\le C$. If $2<n<3$, \eqref{eq:Y-density-cap} gives $\rho\le Cr^{-k_0}$ and $m\le Cr^{3-k_0}$ for $0<r\le B$.
\end{enumerate}
\end{lemma}

\begin{proof}
(1) Since $\rho(t,B_0)\le C$ by \eqref{a:R.3} or \eqref{eq:ext-band}, integrating $(\rho^{q_\alpha/2})_r$ gives
\begin{align*}
\rho(t,r)^{q_\alpha/2}
\le{}& C + \frac{q_\alpha}{2L}\left(\int_{r}^{B_0}\rho(w-u)^{2}y^{n-1}\,dy\right)^{1/2}\left(\int_{r}^{B_0}y^{1-n}\,dy\right)^{1/2}\\
\le{}& C Y(t)^{1/2}\left(1 + \int_{r}^{B_0}y^{1-n}\,dy\right)^{1/2},
\end{align*}
which gives \eqref{eq:Y-density-cap} for $r\le B_0$. In $\R^3$ use \eqref{eq:ext-band} for $r>B_0$.
We also need a bound that uses the pressure energy. By \eqref{eq:energy-id},
$\int_0^B\rho^\gamma y^2\,dy\le C$. Integrating the derivative of
$\rho^{(q_\alpha+\gamma)/2}$ gives, for $0<r\le B_0$,
\[
 \rho(r)^{(q_\alpha+\gamma)/2}
 \le C+C\left(\int_r^{B_0}\rho^\gamma y^2\,dy\right)^{1/2}
 \left(\int_r^{B_0}|(\rho^{q_\alpha/2})_y|^2 y^{-2}\,dy\right)^{1/2}.
\]
Since $y^{-2}\le r^{-n-1}y^{n-1}$, it follows that
\begin{equation}\label{eq:weighted-density-point}
 r^{n+1}\rho^{q_\alpha+\gamma}\le CY \qquad (0<r\le B).
\end{equation}

To prove \eqref{eq:large-density-point}, take $M_1$ larger than twice the
upper bound for $\rho$ on $[B_0,B]$. If $N=\rho(t,r)>M_1$, let $r_o>r$
be the first radius where $\rho=N/2$. Then $r_o\le B_0$ and
$r_o^3-r^3\le CN^{-\gamma}$. Cauchy--Schwarz applied to
$(\rho^{p_S/2})_y$ gives
\[
 N^{p_S}r^e\le C S_1 r^e\int_r^{r_o}y^{1-n}\,dy .
\]
For $r\le N^{-\gamma/3}$ the last factor, including $r^e$, is at most
$C_e r_o^{e+2-n}\le C_e N^{-\gamma(e+2-n)/3}$.
This includes $n=2$ since $x^e\log(1/x)$ is bounded on $(0,1]$.
For $r>N^{-\gamma/3}$ use $r_o-r\le CN^{-\gamma}r^{-2}$ to bound
the same factor by $CN^{-\gamma}r^{e-n-1}\le CN^{-\gamma(e+2-n)/3}$.

On $[\epsilon,B]$, test \eqref{eq:w-transport} and \eqref{eq:radial-sys}$_2$
by $\chi\rho w r^{n-1}$ and $3\chi u r^{n-1}$, respectively.
Since $n-3=-2h$, the terms in $\rho w^2u$ cancel. Integrating by parts
with $\rho(w-u)=(L/\alpha)(\rho^\alpha)_r$ gives viscous terms of order
$O_T(\epsilon^n)$ at $r=\epsilon$. The transport flux is $O_T(\epsilon^{n+1})$
since $u=O_T(r)$ and $w=O_T(r^{1/2})$. As $n>0$, we integrate in time and
let $\epsilon\to0^+$ to obtain
\begin{equation}\label{eq:Aw-sum}
\begin{aligned}
 \MoveEqLeft[2]Y'+L\kappa\gamma S_1
 +L\int_0^B\chi\rho^\alpha Q_{\mathrm{visc}}(u_r,u/r)r^{n-1}\,dr\\
 ={}&-4\int_0^B\chi\left(P_r u+h\rho\frac{u^3}{r}\right)r^{n-1}\,dr\\
 &+\int_0^B\chi'\left[\frac{\rho u}{2}(w^2+3u^2)
 -3\sigma_{rr}u+\frac{hL}{\alpha}\rho^\alpha\frac{u^2}{r}\right]r^{n-1}\,dr .
\end{aligned}
\end{equation}
The viscous integral controls $D_w$ by \eqref{eq:det-Q-visc}.
Lemma~\ref{lem:exterior} bounds the terms with $\chi'$ by $C\Xi$.
For the pressure we use
\[
 4\left|\int_0^B\chi P_r u r^{n-1}\,dr\right|
 \le \varepsilon S_1+C_\varepsilon I,\qquad
 I=\int_0^B\chi\rho^{\gamma+1-\alpha}u^2 r^{n-1}\,dr .
\]
On $r^2\rho^{\gamma-q_\alpha}\le\delta$ the contribution to $I$ is at
most $\delta D_w$. On the complementary set, if $\rho\ge1$, then
\eqref{eq:weighted-density-point} and $\gamma\le3q_\alpha$ give
\[
 \rho^{\gamma-q_\alpha}r^{n-1}
 \le\frac{CY}{r^2\rho^{2q_\alpha}}
 \le C\delta^{-1}Y\rho^{\gamma-3q_\alpha}\le C\delta^{-1}Y .
\]
If $\rho<1$, then $r>\sqrt\delta$ and the left side is bounded by
$C_\delta$. Thus, by \eqref{eq:energy-id},
\begin{equation}\label{eq:weighted-pressure-cost}
 I\le\delta D_w+C_\delta Y\mathscr D .
\end{equation}
Choosing first $\varepsilon$ and then $\delta$ small proves \eqref{eq:Y-cubic}.
The proof of \eqref{eq:weighted-density-point} also applies at $n=0$,
and both \eqref{eq:weighted-density-point} and \eqref{eq:weighted-pressure-cost}
hold for $\alpha=2/3$, $\gamma=1$ when $n>0$.

Next test \eqref{eq:radial-sys}$_2$ with $-\chi u_{-}^{j-1}r^{2+z}$. Since
\[
 \Dt\left(\frac{u_{-}^{j}}{j}r^{z}\right)
 = -u_{-}^{j-1}r^{z}\Dt u
   -\frac{z}{j}u_{-}^{j+1}r^{z-1},
\]
Lemma~\ref{lem:radial-stress-coercivity} gives
\[
\begin{aligned}
 \MoveEqLeft[2]\frac{d}{dt}M_{j,z}(t)
 +\frac{z}{j}N_{j,z}(t)
 +cD_{j,z}(t)\\
 \le{}& \int_0^B\chi P_r u_-^{j-1}r^{2+z}\,dr
      +\int_0^B\left(-\frac{1}{j}\rho u_-^{j+1}+\sigma_{rr}u_-^{j-1}\right)
            \chi' r^{2+z}\,dr.
\end{aligned}
\]
Lemma~\ref{lem:exterior}(2) bounds the last integral by $C\Xi(t)$, proving \eqref{eq:Mj-gen}.
For $r\rho^{q_\alpha}\le1$ we have $\rho^sr^{v_*}\le1$. If $z\le p_*(j-2)-H$, then
\begin{align*}
\rho u_{-}^{3}r^{n-2}
={}& \bigl(\rho^{\alpha}u_{-}^{2}r^{n-3}\bigr)^{(j-2)/(j-1)}\bigl(\rho u_{-}^{j+1}r^{1+z}\bigr)^{1/(j-1)}
\bigl(\rho^{s}r^{v_*}\bigr)^{(j-2)/(j-1)}r^{(p_*(j-2)-H-z)/(j-1)}\\*
\le{}& \varepsilon\rho^{\alpha}u_{-}^{2}r^{n-3} + C_{\varepsilon}\rho u_{-}^{j+1}r^{1+z},
\end{align*}
proving \eqref{eq:cubic-low}. For \eqref{eq:cubic-high}, Young's inequality gives
\begin{equation*}
\int_{\{r\rho^{q_\alpha}>1\}\cap(0,B)}\chi\rho u_{-}^{3}r^{n-2}\,dr
\le \varepsilon D_w(t) + C_{\varepsilon}\int_{\{r\rho^{q_\alpha}>1\}\cap(0,B)}\chi\rho^{2-\alpha}u_{-}^{4}r^{n-1}\,dr.
\end{equation*}
In $\R^3$ the exterior part $r>B_0$ is bounded by $C\mathscr D$ by
Lemma~\ref{lem:exterior}. On $r<B_0$ apply \eqref{eq:local-power-trace}
with $l=2$ and $V=u_-$. For $r\rho^{q_\alpha}>1$ we obtain
\[
 \rho^{2-\alpha}u_-^4r^{n-1}
 \le C\mathscr D\left(
 \frac{\rho u_-^2 r^{n-1}}{r\rho^{q_\alpha}}+
 \frac{Y\rho u_-^2 r^2}{(r\rho^{q_\alpha})^2}\right).
\]
Integration and \eqref{eq:energy-id} prove \eqref{eq:cubic-high}.

(2) Integrate the pressure term of
\eqref{eq:Mj-gen} by parts before splitting the integral. The term with
$\chi'$ is bounded by $C\mathscr D$. The remaining integrand is bounded by
\[
 C\chi\rho^\gamma u_-^{j-2}(|u_r|+u_-/r)r^{2+z}.
\]
For $\rho\le M_1$, Young's inequality bounds its integral by
\begin{align*}
 &\varepsilon D_{j,z}
 +C_\varepsilon\int_{\{\rho\le M_1\}\cap(0,B)}
        \chi\rho^{2\gamma-\alpha}u_-^{j-2}r^{2+z}\,dr\\
 &\qquad\le\varepsilon(D_{j,z}+N_{j,z})
       +C_\varepsilon\mathscr D .
\end{align*}
Indeed $2\gamma-\alpha\ge1\ge\alpha$ and
$u_-^{j-2}\le C_\delta u_-^2+\delta u_-^{j+1}$ since $j\ge4$.

On $\{\rho>M_1\}$ take $\theta=(j-4)/(j-1)$. Since $h>0$ implies
$b>-2a/3$, H\"older's inequality and Lemma~\ref{lem:radial-energy}(1)
bound the integral by
\[
 C(D_{j,z}N_{j,z})^{\theta/2}
 \left(\mathscr D\int_{\{\rho>M_1\}\cap(0,B)}\chi\rho u_-^j r^{2+z}
              \rho^{p_I}r^{e}\,dr\right)^{(1-\theta)/2},
\]
where $p_I=(j-1)(2\gamma-\alpha-1)/3$ and $e=z+(j-4)/3>0$.
We used $\chi\le\chi^{(1+\theta)/2}$,
$1+\alpha+(1-\theta)p_I=2\gamma$,
$\theta(2j-1)+(1-\theta)j=2(j-2)$ and
$\theta(3+2z)+(1-\theta)(4+z+e)=4+2z$. For $j=4$ omit the first factor.
By \eqref{eq:unshifted-j-cond}, $n-2\le e\le n+1$ and
\begin{equation*}
p_I - p_S - \frac{\gamma}{3}(e+2-n)
= -\frac{(6\alpha-\gamma-3)(\alpha j+2\alpha+j-4)}{9q_\alpha} \le 0.
\end{equation*}
Hence $\rho^{p_I}r^{e}\le C S_1$ on $\{\rho>M_1\}$ by \eqref{eq:large-density-point}.
The contribution from $\rho>M_1$ is therefore at most
\[
 \varepsilon(D_{j,z}+N_{j,z}+S_1)
 +C_\varepsilon\mathscr D M_{j,z} .
\]
First apply \eqref{eq:cubic-low} and \eqref{eq:cubic-high} in \eqref{eq:Y-cubic}, retaining $c_1D_w/2$.
Choose $C_2$ so that $C_2z/(2j)$ exceeds the resulting coefficient of $N_{j,z}$.
Adding $C_2$ times \eqref{eq:Mj-gen} and taking $\varepsilon$ small in
the pressure estimates, we obtain
\[
 (Y+C_2M_{j,z})'+c(D_w+S_1+D_{j,z}+N_{j,z})\le C\Xi(Y+C_2M_{j,z}).
\]
Gr\"onwall's inequality gives \eqref{eq:lower-budget}.
\end{proof}

When \eqref{eq:unshifted-j-cond} fails, we use two moments of the inward velocity after subtracting a pressure correction.

\begin{lemma}\label{lem:weighted-cubic-budget}
Let $2/3\le\alpha<1$, $0<H\le1+6s$, $H<3$ and $1\le\gamma\le6\alpha-3$. For $U_1\in W^{1,2}_{\mathrm{loc}}(0,B)$ with $0\le U_1\le u_-$, set
\begin{equation*}
D_w(U_1) = \int_{0}^{B}\chi\rho^{\alpha}\left(|(U_1)_r|^{2}+\frac{U_1^{2}}{r^{2}}\right)r^{n-1}\,dr,\qquad
D_3(U_1) = \int_{0}^{B}\chi\rho^{\alpha}\bigl(U_1|(U_1)_r|^{2}r^{2}+U_1^{3}\bigr)\,dr.
\end{equation*}
Then, for all $N,\varepsilon>0$ and with $C_\varepsilon$ independent of $T$, $N$ and $\inf_{[0,T]\times\Omega}\rho$,
\begin{equation}\label{eq:dense-cubic-trace}
\int_{\{\rho>N\}\cap(0,B)}\chi\rho U_1^{3}r^{n-2}\,dr
\le \varepsilon D_w(U_1) + C_{\varepsilon}Y(t)N^{-c_\alpha}D_3(U_1) + C_{\varepsilon}\mathscr D(t).
\end{equation}
\end{lemma}

\begin{proof}
For $r>B_0$ use $U_1\le u_-$ and Lemma~\ref{lem:exterior} to bound the
integral by $C\mathscr D$. Where $r\rho^sU_1\le\varepsilon$, the integrand
is at most $\varepsilon\chi\rho^\alpha U_1^2r^{n-3}$.
On the remaining set with $\rho>N$ and $r<B_0$, write $g$ for
the integrand of $D_3(U_1)$. Since $s+c_\alpha=q_\alpha$,
\eqref{eq:local-power-trace} with $l=3$ gives
\begin{align*}
 \rho U_1^3r^{n-2}
 &\le N^{-c_\alpha}\rho^\alpha U_1^3\rho^{q_\alpha}r^{n-2}\\
 &\le C N^{-c_\alpha}
 \left(\rho^{q_\alpha}r^{n-3}+\frac Yr\right)\int_{r/2}^r g(y)\,dy .
\end{align*}
Here $\rho^{q_\alpha}r^{n-3}\le\varepsilon^{-2}\rho U_1^2r^{n-1}$
since $q_\alpha+2s=1$. The integral of the latter expression is
bounded by $C_\varepsilon Y$. For the second term use Fubini's theorem,
\[
 \int_0^{B_0}\frac1r\int_{r/2}^r g(y)\,dy\,dr
 \le(\log 2)D_3(U_1).
\]
This proves \eqref{eq:dense-cubic-trace}.
\end{proof}

\subsubsection{Pressure correction for inward velocity moments}

Write $q=q_\alpha$ and $E_P=2\gamma-3\alpha$. If $\alpha>2/3$, take $P_H=P$ for $E_P\ge0$. For $E_P<0$
multiply $P$ by a smooth cutoff taking values in $[0,1]$, zero on $\rho\le1$ and
one on $\rho\ge2$. If $\alpha=2/3$ and $\gamma=1$, take
\begin{equation}\label{eq:iso-cut}
 P_H=P\,\zeta(r\rho^{1/3}),\qquad
 0\le\zeta\le1,\quad \zeta|_{[0,1]}=0,\quad \zeta|_{[2,\infty)}=1,
\end{equation}
with $\zeta$ smooth. Set
\[
 P_L=P-P_H,\qquad f_P=\frac{P_H}{L\rho^\alpha},\qquad
 \Phi(t,r)=\int_r^{R_{\mathrm c}(t)} f_P(y,\rho(t,y))\,dy .
\]
Choose $N_0\ge1$ larger than $u_-$ initially on the core and at $R_{\mathrm c}(t)$ for all $t$.
For a positive time-independent function $J$ put
\[
\begin{gathered}
 \mathcal B=N_0+\Phi+J,\qquad X=(u_--\mathcal B)_+,\\
 F=\int_0^{m_{\mathrm c}}r^zX^j\,dm,\qquad
 D_X=\int_0^{R_{\mathrm c}(t)}\rho^\alpha r^z X^{j-2}(r^2X_r^2+X^2)\,dr .
\end{gathered}
\]

\begin{lemma}\label{lem:common-shift}
Assume $2/3\le\alpha\le1$, $b>-2a/3$, $1\le\gamma\le3q$ and
\begin{equation}\label{a:N5}
 j>2,\quad z\ge0,\quad
 \mathfrak D(j,z,\beta)>0.
\end{equation}
For positive strong solutions on $[0,T]$, the constants below are
independent of $T$ and $\inf_{[0,T]\times\Omega}\rho$.
\begin{enumerate}[label=(\roman*)]
\item Let $\alpha>2/3$ and $J=r^{-\xi}$ with $(E_P)_+/\gamma\le\xi\le p_*$,
$\xi>0$ if $E_P=0$, $z\ge(j-2)\xi$ and
$c_J=2+\xi-\xi^2+(2\beta-\xi)(1+z-\xi)>0$. Then $\Phi\le CJ$ and
\begin{equation}\label{a:N7}
 \sup_{[0,T]}F+\int_0^T\left(D_X+z\int_0^{m_{\mathrm c}}r^{z-1}u_-X^j\,dm\right)\,d\tau\le C .
\end{equation}
\item Let $M\ge1$. Assume $\rho\le M$ and $m(t,r)\le C_m r^{2p_*}$ on the core up to time $T$, with $C_m$ independent of $T$, $M$ and the lower density bound.
For $z=0$ and $J=S=M^{\gamma/3-s}$, there is a constant $C$ depending on $C_m$ but independent of $M$ such that $\Phi\le CS$ and
\begin{equation}\label{a:N8}
 \sup_{[0,T]}F+\int_0^T D_X\,d\tau\le CS^{j-2}.
\end{equation}
\end{enumerate}
\end{lemma}

\begin{proof}
At $\alpha=2/3$ only (ii) applies, with $S=1$ and $p_*=0$. The spatial cutoff in \eqref{eq:iso-cut} gives
\[
 \Phi\le C\int_{\{y\rho^{1/3}\ge1\}\cap(0,R_{\mathrm c})}
             \rho^{1/3}\,dy
 \le C\int_0^{R_{\mathrm c}}\rho y^2\,dy\le C .
\]
For $\alpha>2/3$, H\"older's inequality, \eqref{eq:energy-id} and mass conservation give
\begin{align}
 \Phi\le{}& C\left(\int_r^{R_{\mathrm c}(t)}\rho^\gamma y^2\,dy\right)^{d/\gamma}
       \left(\int_r^{R_+} y^{-2d/\alpha}\,dy\right)^{\alpha/\gamma}
 \le C\begin{cases}
 1,&E_P<0,\\
 (1+\log(R_+/r))^{2/3},&E_P=0,\\
 r^{-E_P/\gamma},&E_P>0 .
 \end{cases}\label{eq:Phi-bounds}
\end{align}
Omit the first factor if $d=0$. For (ii) with $\alpha>2/3$, split at $l=M^{-\gamma/3}$.
The inner portion is bounded by $CM^dl=CM^{2\gamma/3-\alpha}\le CS$
and the outer portion by \eqref{eq:Phi-bounds}, since $\gamma/3-s>0$.
Differentiating along the flow at both limits and using \eqref{eq:radial-sys}$_1$, we obtain, with $\partial_y f_P$ taken at fixed density,
\begin{align}
 \Dt\Phi={}&\int_r^{R_{\mathrm c}(t)}
 [(f_P-\rho\partial_\rho f_P)u_y+(y\partial_y f_P-2\rho\partial_\rho f_P)u/y]\,dy,\notag\\
 |\Dt\Phi|^2\le{}& C\mathscr D\int_r^{R_{\mathrm c}}
 y^{-2}\rho^{-\alpha}(f_P+\rho|\partial_\rho f_P|+y|\partial_y f_P|)^2\,dy
 \le C\mathscr D\int_r^{R_{\mathrm c}}y^{-2}\rho^{(E_P)_+}\,dy .
 \label{eq:transport-derivative}
\end{align}
When $E_P<0$ the cutoff removes the negative density power at zero.
In \eqref{eq:iso-cut} all three terms in parentheses are bounded by $C\rho^{1/3}$.

Write the radial viscous operator as
\[
 \mathcal A_{\rho,\beta}v
 =\frac{L}{\rho r^2}(r^2\rho^\alpha v_r)_r-2\nu v/r^2
       +2\beta L(\rho^\alpha)_r v/(\rho r).
\]
On $\{u<0\}$, \eqref{eq:radial-sys}$_2$ reads
\begin{equation}\label{eq:transport-inward}
 \Dt u_-=\mathcal A_{\rho,\beta}u_-+P_r/\rho .
\end{equation}
Test \eqref{eq:transport-inward} with $r^z X^{j-1}\,dm$, which vanishes near zero and at $R_{\mathrm c}$.
On $\{X>0\}$, $u=-u_-$ and $\Dt J\ge0$. Integrating $-\mathcal A_{\rho,\beta}X$ by parts on the left gives the quadratic form in $(rX_r,X)$ from the proof of \eqref{eq:stress-coercive}, hence $cD_X$.
For the remaining terms use $\Phi_r=-f_P$ and put $\xi=0$ in (ii). Then
\begin{align*}
 L(r^2\rho^\alpha\Phi_r)_r+r^2(P_H)_r={}&-2rP_H,\\
 (r^2\rho^\alpha J_r)_r={}&-\xi rJ(\rho^\alpha)_r-\xi(1-\xi)\rho^\alpha J .
\end{align*}
Integrating the coefficient derivative against
$r^{1+z}X^{j-1}[2\beta(N_0+\Phi)+(2\beta-\xi)J]$ by parts gives
\begin{align*}
\MoveEqLeft[2]\frac{F'}{j}+\frac{z}{j}\int_0^{m_{\mathrm c}} r^{z-1}u_-X^j\,dm+cD_X\\*
 &\quad+L\int_0^{R_{\mathrm c}}\rho^\alpha r^z X^{j-1}
       \bigl[2(1-\beta)r f_P+2(1+\beta(1+z))(N_0+\Phi)+c_J J\bigr]\,dr\\*
\le{}& \int_0^{m_{\mathrm c}}r^z X^{j-1}|\Dt\Phi|\,dm
      +C\int_0^{R_{\mathrm c}}\rho^\alpha r^{1+z}\mathcal B X^{j-2}|X_r|\,dr\\
 &\quad-\int_0^{R_{\mathrm c}}P_L(r^{2+z}X^{j-1})_r\,dr ,
\end{align*}
with $c_J=2(1+\beta)$ in (ii). Since $rP_L\le C\rho^\alpha$ in all cases and $\mathcal B\ge1$,
the last two terms are bounded by
\[
 (c/2)D_X+C\int_0^{R_{\mathrm c}}\rho^\alpha r^z\mathcal B^2 X^{j-2}\,dr .
\]
Let $\Lambda=1$ in (i) and $\Lambda=S^{j-2}$ in (ii). In either case $r^z\mathcal B^{j-2}\le C \Lambda$. For $A>1$,
\[
 r^z\mathcal B^2 X^{j-2}\le
 \begin{cases}
 A^{-1}r^z\mathcal B X^{j-1}, & X>A\mathcal B,\\
 C A^{j-2}\Lambda u_-^2,&0<X\le A\mathcal B .
 \end{cases}
\]
By \eqref{eq:det-inward}, $\mathfrak D(j,z,\beta)>0$ implies $1+\beta(1+z)>0$. Since also $1-\beta>0$ and $c_J>0$, we may choose $A$ so large that the first term is absorbed by half the terms in $N_0+\Phi$ and $J$.
Using $dm=\rho r^2\,dr$ and setting $\mathcal K=P_H/(\rho r)+(1+J)\rho^{-s}/r^2$, we get
\[
 \frac{F'}{j}+\frac{z}{j}\int_0^{m_{\mathrm c}} r^{z-1}u_-X^j\,dm+\frac{c}{2}D_X
 + c_0\int_0^{m_{\mathrm c}} r^z X^{j-1}\mathcal K\,dm
 \le C \Lambda\mathscr D + \int_0^{m_{\mathrm c}} r^z X^{j-1}|\Dt\Phi|\,dm.
\]
It suffices to prove
\begin{equation}\label{eq:common-residual}
 \int_0^{m_{\mathrm c}}r^z(|\Dt\Phi|^2/\mathcal K)^j\,dm
 \le C \Lambda\mathscr D^j .
\end{equation}
Indeed, Young's and H\"older's inequalities bound the last integral by
\[
 \frac{c_0}{2}\int_0^{m_{\mathrm c}}r^z X^{j-1}\mathcal K\,dm
 + C F^{1-1/j}\left(\int_0^{m_{\mathrm c}}r^z
      (|\Dt\Phi|^2/\mathcal K)^j\,dm\right)^{1/j}.
\]
The first term is absorbed. By \eqref{eq:common-residual}, the second
is at most $C\mathscr D(\Lambda+F)$. Since $F(0)=0$,
Gr\"onwall's inequality and \eqref{eq:energy-id} give
\eqref{a:N7} and \eqref{a:N8}.

For $E_P\le0$ we have $\mathcal K\ge c/r$. If $\alpha>2/3$, split at $\rho=2$. If $\alpha=2/3$, then $P_H=P$ for $r\rho^{1/3}\ge2$ and $\rho^{-1/3}/r^2\ge1/(2r)$ otherwise.
Thus \eqref{eq:common-residual} follows from \eqref{eq:transport-derivative}. Suppose $E_P>0$. Comparing
$\rho^d$ with $J/r$ gives $\mathcal K\ge cr^{-1}(J/r)^{(\gamma-1)/d}$.
In (i), and in (ii) for $r\ge l$, $J\ge c r^{-E_P/\gamma}$. Hence
\begin{equation}\label{eq:shift-residual-pt}
 |\Dt\Phi|^2/\mathcal K
 \le C\mathscr D r^{1+3(\gamma-1)/\gamma}
      \int_r^{R_{\mathrm c}}y^{-2}\rho^{E_P}\,dy
 \le C\mathscr D r^{-p_\Phi},\qquad p_\Phi=3-3(3\alpha-1)/\gamma .
\end{equation}
Indeed H\"older's inequality and \eqref{eq:energy-id} give
\[
 \int_r^{R_{\mathrm c}}y^{-2}\rho^{E_P}\,dy
 \le C r^{-1-3E_P/\gamma}
 \left(\int_r^{R_{\mathrm c}}\rho^\gamma y^2\,dy\right)^{E_P/\gamma}.
\]
For $E_P=\gamma$ use $y^{-4}\le r^{-4}$.

In (i) with $\gamma<3q$, integrate \eqref{eq:shift-residual-pt} over dyadic annuli. The sum converges since $m\le Cr^{3-3/\gamma}$ and
$3-3/\gamma+z-jp_\Phi\ge(j+1)(3q/\gamma-1)>0$.
At $\gamma=3q$ put
\[
 R_k=2^{-k}R_+,\qquad I_k=(R_k/2,R_k]\cap(0,R_{\mathrm c}],\qquad
 P_k=\int_{I_k}\rho^\gamma r^2\,dr .
\]
Splitting the integral in \eqref{eq:shift-residual-pt} over the dyadic intervals $I_i$ ($0\le i\le k$) gives on $I_k$
\begin{align*}
 |\Dt\Phi|^2/\mathcal K
 \le{}& C\mathscr D R_k^{-p_*}G_k,\qquad
 G_k=\sum_{i=0}^k 2^{-(k-i)(1+3E_P/\gamma)}P_i^{E_P/\gamma},\\
 \sum_{k\ge0}R_k^{z-jp_*}G_k^j\int_{I_k}dm
 \le{}& C\sum_{k\ge0}P_k^{1/\gamma}G_k^j
 \le C\|P_k\|_{\ell^1}^{1/\gamma}\|G_k\|_{\ell^{j\gamma/(\gamma-1)}}^j\le C .
\end{align*}
In this range $z\ge(j-2)p_*$, $3-3/\gamma=2p_*$ and $jE_P\ge\gamma-1$.
By Young's convolution inequality, $\|G_k\|_{\ell^{\gamma/E_P}}\le C\|P_k\|_{\ell^1}^{E_P/\gamma}$.

In (ii), $S/r\ge M^d$ on $r\le l$, whence \eqref{eq:transport-derivative}
gives $|\Dt\Phi|^2/\mathcal K\le C\mathscr D M^{E_P-\gamma+1}\le C\mathscr D S$.
With \eqref{eq:shift-residual-pt} on $r\ge l$ and $m\le Cr^{2p_*}$, dyadic summation bounds the left side of \eqref{eq:common-residual} by
\[
 C\mathscr D^j\left(S^j l^{2p_*}+1+|\log l|+l^{2p_*-jp_\Phi}\right)
 \le C\mathscr D^j S^{j-2}
\]
since $S l^{p_*}\le1$ and
$\gamma p_\Phi/3-(\gamma/3-s)=-2(q-\gamma/3)\le0$.
This proves \eqref{eq:common-residual}.
\end{proof}

We next choose the exponents in the moment estimates.

\begin{proposition}\label{prop:weighted-closure}
Suppose $(\alpha,h)\in\mathcal R_w$ and $1\le\gamma\le6\alpha-3$. Every positive strong solution on $[0,T]\times\Omega$ satisfies
\begin{equation}\label{eq:weighted-budget-24}
\sup_{0\le t\le T}Y(t) + \int_{0}^{T}\bigl(D_w(\tau)+S_1(\tau)\bigr)\,d\tau \le C,
\end{equation}
with $C$ independent of $T$ and $\inf_{[0,T]\times\Omega}\rho$.
Consequently \eqref{eq:Y-density-cap} holds with $Y\le C$. If $0<h<1/2$,
then $\rho\le Cr^{-k_0}$ and $m\le Cr^{3-k_0}$ for $0<r\le B$.
\end{proposition}

\begin{proof}
Put $p=p_*$ and $v=1-p$. Then
\[
 s=\frac{v}{1+2v},\qquad
 \alpha=\frac{1+v}{1+2v},\qquad
 \beta=1-\frac{1-H/4}{\alpha}.
\]

\emph{Case 1. $H<2p$.}
We verify \eqref{eq:unshifted-j-cond} with $z=p(j-2)-H$.
If $p\ge1/2$, take $j=4$. Then $z>0$, $z+H-1=2p-1\in[0,1]$ and $-1/3\le\beta\le1/2$. Moreover
\[
 -\frac{5}{4}\le-1-\frac{v(1-v)}{1+v}\le2\beta-z/2\le1 .
\]
Thus \eqref{eq:det-inward} gives $\mathfrak D(4,z,\beta)\ge8/3-25/16>0$.
If $p<1/2$, \eqref{eq:Rw-region} implies $1/2\le H<2p<1$, so $1/4<p<1/2$ and $-1/4<\beta<0$. Take $j=5$. Then $0<z=3p-H<1$ and $z+H-2/3=3p-2/3\in(1/12,5/6)$. Separate concavity in $z$ and $\beta$ and the four corners of $[0,1]\times[-1/4,0]$ give $\mathfrak D(5,z,\beta)\ge55/16$. Lemma~\ref{lem:lower-coarse}(2) proves \eqref{eq:weighted-budget-24} in both cases.

\emph{Case 2. $H\ge2p$.}
Now $v>0$ since $H\le1+6s$, and $H\ge1/2$ by \eqref{eq:Rw-region}. Set
\[
 j_d=2+\frac{H}{H-p},\qquad j_\ell=2+\frac{H}{v},\qquad
 z_i=(j_i-2)p\quad (i=d,\ell).
\]
We check \eqref{a:N5} and the additional conditions of Lemma~\ref{lem:common-shift}(i) with $\xi=p$. Since $1/2\le H\le1+6s$ and $\alpha>2/3$,
\[
 -\frac{5}{16}\le\beta=1-\frac{1-H/4}{\alpha}
 \le\frac{1+4v}{4(1+v)}\le\frac{5}{8} .
\]
By concavity, $2(1-\beta)(1+2\beta)\ge63/64$ on this interval. Moreover,
\[
 -\frac{1}{2}\le\frac{\beta-p/2}{v}
 =-\frac{1}{2}+\frac{H-2p}{4\alpha v}
 \le\frac{1}{2}+\frac{2v-1}{4v(1+v)}\le\frac{5}{8} .
\]
Since $j_d\le4$ and $v^2(j_\ell-2)^2/(j_\ell-1)=H^2/(1+H/v)<9/4$, \eqref{eq:det-inward} gives
\[
 \frac{\mathfrak D(j_i,z_i,\beta)}{j_i-1}
 =2(1-\beta)(1+2\beta)
 -\Bigl(\beta-\frac{p}{2}\Bigr)^2\frac{(j_i-2)^2}{j_i-1}
 \ge\frac{63}{64}-\frac{25}{64}\frac{9}{4}=\frac{27}{256}>0.
\]

Finally $(E_P)_+/\gamma\le p$ by $\gamma\le3q_\alpha$. Since $2\beta-p\ge-v$ and $4pv\le1$, the last coefficient in Lemma~\ref{lem:common-shift}(i) satisfies
\[
 c_J\ge 2+p-p^2-v(v+z_i)\ge
 \begin{cases}
  1+p,&i=d,\\
  1-4p^2v/(1+2v),&i=\ell,
 \end{cases}
 \qquad c_J>0,
\]
where we used $H\le1+6s$ for $i=\ell$. Thus Lemma~\ref{lem:common-shift}(i) applies with $J=r^{-p}$.
Write $D_i(X)=D_X$ for these two choices. Since $u_-\ge X$ and $z_i>0$,
\eqref{a:N7} yields
\begin{equation}\label{eq:MiX-closed}
 \int_0^T\bigl(D_i(X)+N_i(X)\bigr)\,d\tau\le C,\qquad
 N_i(X)=\int_0^{m_{\mathrm c}} r^{z_i-1} X^{j_i+1}\,dm
 \quad(i=d,\ell).
\end{equation}

Since $X(t,R_{\mathrm c})=0$, extension by zero preserves local Sobolev regularity. On $(0,B]$ set $U_b=\min\{u_-,C_b r^{-p}\}$.
Lemma~\ref{lem:common-shift}(i) and \eqref{eq:ext-traces} give $2r^p\mathcal B\le C_b$ on the core and $r^pu_-\le CB^p\le C_b$ for $R_{\mathrm c}(t)\le r\le B$ in $\R^3$, with $C_b$ independent of $T$ and the lower density bound.
If $u_->U_b$, then $X\ge u_-/2$. Hence $u_-\le2X+U_b$.
Since $|(U_b)_r|\le|u_r|+pu_-/r$, $D_w(U_b)\le CD_w$.
On $\{X>0\}$, $|X_r|\le|u_r|+f_P+pJ/r$, $J\le u_-$ and $u_-\ge1$.
For $\rho\le M_1$ we have $rf_P\le Cu_-$. The same holds if
$\rho>M_1$ and $r\le\rho^{-\gamma/3}$, since
$rf_P\le Cr^{1-3d/\gamma}\le Cr^{-p}\le Cu_-$ on $\{X>0\}$.
For $\rho>M_1$ and $r>\rho^{-\gamma/3}$,
\eqref{eq:large-density-point} with $e=n+1$ gives
\[
 \rho^\alpha f_P^2 r^{n-1}\le C\rho^{2\gamma-\alpha}r^{n-1}
 \le C S_1\rho^{-q_\alpha}r^{-2}\le C S_1\rho^\gamma r^2 ,
\]
where the last step uses $\gamma\le3q_\alpha$. Integration and
\eqref{eq:energy-id} yield $D_w(X)\le C(D_w+S_1)$.

Set $\eta=p/H$. Since $U_b\le C_b r^{-p}$, $H\eta=p$,
$(1-\eta)(j_d-2)=1$ and $(1-\eta)z_d=H\eta$, H\"older's inequality gives
\[
 D_3(U_b)\le C D_w^\eta\mathscr D^{1-\eta},\qquad
 D_3(X)\le D_w(X)^\eta D_d(X)^{1-\eta}.
\]
Take $N=Y^{1/(q_\alpha H)}$. Then $YN^{-c_\alpha}=Y^{1-\eta}$.
By \eqref{eq:dense-cubic-trace} and Young's inequality,
\begin{align*}
\int_{\{\rho>N\}\cap(0,B)}\chi\rho\bigl(U_b^3+X^3\bigr)r^{n-2}\,dr
 \le{}& \frac{\varepsilon}{2}(D_w+S_1)+C_\varepsilon\mathscr D\\
 &\quad+C_\varepsilon Y^{1-\eta}
       \bigl(D_w^\eta\mathscr D^{1-\eta}+D_w(X)^\eta D_d(X)^{1-\eta}\bigr)\\
 \le{}& \varepsilon(D_w+S_1)+C_\varepsilon Y\bigl(\mathscr D+D_d(X)\bigr).
\end{align*}

On $\{\rho\le N\}$, if $H\ge1$, then $\rho^s\le N^s=Y^{v/H}$. If $H<1$, then $\rho^s\le CY^v r^{(H-1)v}$ by \eqref{eq:Y-density-cap}. Hence
\[
 r\rho^s U_b\le C
 \begin{cases}(Yr^H)^{v/H},&H\ge1,\\ (Yr^H)^v,&H<1.\end{cases}
\]
Both exponents lie in $(0,1]$. Using $x^\theta\le\varepsilon+C_\varepsilon x$
for $x\ge0$ and $0<\theta\le1$, we obtain
\[
 \int_{\{\rho\le N\}\cap(0,B)}\chi\rho U_b^{3}r^{n-2}\,dr
 \le \varepsilon D_w + C_\varepsilon Y\mathscr D.
\]
For $X$ split at $r\rho^s X=\varepsilon_0$. Since $j_\ell-2-z_\ell=H$ and $\rho^{s(j_\ell-2)}=\rho^{q_\alpha H}\le N^{q_\alpha H}=Y$,
\begin{align*}
 \int_{\{\rho\le N\}\cap(0,R_{\mathrm c})}\rho X^3 r^{n-2}\,dr
 \le{}& \varepsilon_0\int_0^{R_{\mathrm c}}\rho^\alpha X^2 r^{n-3}\,dr
 +\varepsilon_0^{-(j_\ell-2)}Y\int_0^{m_{\mathrm c}} r^{z_\ell-1}X^{j_\ell+1}\,dm\\
 \le{}& \varepsilon_0 D_w(X)+\varepsilon_0^{-(j_\ell-2)} Y N_\ell(X).
\end{align*}
Since $u_-\le2X+U_b$, adjusting $\varepsilon,\varepsilon_0$ gives
\begin{equation}\label{eq:weighted-C-bound}
\mathcal C\le \varepsilon(D_w+S_1)+C_\varepsilon Y\bigl(D_d(X)+N_\ell(X)+\mathscr D\bigr).
\end{equation}
Substitute \eqref{eq:weighted-C-bound} into \eqref{eq:Y-cubic}, taking $\varepsilon$ small enough to retain $c_1(D_w+S_1)/2$.
Now \eqref{eq:MiX-closed}, \eqref{eq:energy-id} and Gr\"onwall's inequality give \eqref{eq:weighted-budget-24}.
\end{proof}

\subsubsection{The isothermal law at the critical viscosity exponent}

\begin{proposition}\label{prop:iso-weight}
Let $\alpha=2/3$, $\gamma=1$ and $1/4\le h\le3/2$. With $n=3-2h$,
\begin{equation}\label{eq:iso-kin}
 \sup_{0\le t\le T}\int_0^B\chi\rho(w^2+u^2)r^{n-1}\,dr\le C
\end{equation}
independently of $T$ and the lower density bound. In particular,
\eqref{eq:Y-density-cap} holds with $Y(t)$ replaced by $1$ for
$n>0$, and $\rho\le C$ if $0\le n<2$.
\end{proposition}

\begin{proof}
Since $\beta=3h/4-1/2\in[-5/16,5/8]$, we have $\mathfrak D(5,0,\beta)=8+8\beta-25\beta^2>0$.
Apply Lemma~\ref{lem:common-shift}(ii) with $j=5$, $z=0$ and $M\ge1$ bounding $\rho$ on the core up to $T$.
Since $p_*=0$, $m\le m_{\mathrm c}$ suffices. We have $S=1$ and $\mathcal B\le C$ independently of $M$ by \eqref{eq:iso-cut}. Hence
\begin{equation}\label{eq:iso-in}
 \int_0^B\chi\rho^{2/3}u_-^3\,dr\le C(\mathscr D+D_X),\qquad \int_0^T\left(D_X+\int_0^B\chi\rho^{2/3}u_-^3\,dr\right)\,d\tau\le C .
\end{equation}
Indeed $u_-^3\le C(u_-^2+X^5)$ on the core and $u_-^3\le Cu_-^2$ outside by Lemma~\ref{lem:exterior}.
The time integral follows from \eqref{eq:energy-id} and \eqref{a:N8}.

Write $g=\rho^{1/3}$ and $v=u/r$. We use $Y$ as above, with
$I=\int_0^B\chi g^4u^2r^{n-1}\,dr$ as in \eqref{eq:weighted-pressure-cost}.
By \eqref{eq:det-Q-visc} the form is positive definite for $n>0$,
while $Q_{\mathrm{visc}}(u_r,u/r)=3r^2v_r^2$ for $n=0$. Write
\[
 D_0=D_w\quad(n>0),\qquad D_0=\int_0^B\chi g^2|v_r|^2r\,dr\quad(n=0).
\]

Use \eqref{eq:Aw-sum}, working first on $[\delta,B]$ when $n=0$.
The pressure term is bounded by $4\kappa\sqrt{S_1 I}\le\varepsilon S_1+C_\varepsilon I$
and the cutoff terms by $C\Xi$. Thus
\begin{equation}\label{eq:iso-diff}
 Y'+c(D_0+S_1)\le C(\Xi+I+\mathcal C).
\end{equation}
Indeed, for $n=0$ we add the two identities before passing to the limit.
As $\delta\to0^+$ the transport fluxes vanish.
Since $u/r\to u_r(t,0)$ and $1+2\beta=9/4$, the remaining boundary terms give
\[
 \lim_{\delta\to0^+}
 \left[\frac{hL}{\alpha}\rho^\alpha\frac{u^2}{r^2}
       -3\sigma_{rr}\frac{u}{r}\right]_{r=\delta}
 =-\frac{9}{2} L\rho(t,0)^{2/3}u_r(t,0)^2\le0 .
\]
We pass to the limit in the time-integrated identity on compact intervals using
$w=O_T(r^{1/2})$ and $u_r-u/r=O_T(r^{1/2})$.

We claim that for any $\varepsilon>0$,
\begin{equation}\label{eq:iso-cost}
 I+\mathcal C\le\varepsilon D_0+C_\varepsilon Y(\mathscr D+D_X).
\end{equation}
The contribution from
$r>B_0$ is bounded by $C\mathscr D$. Since $(\sqrt g)_r=\sqrt\rho\,(w-u)/(6L)$,
\eqref{eq:weighted-density-point} gives $g^4r^{n+1}\le CY$ also at $n=0$.

Suppose first that $n>0$. Then \eqref{eq:weighted-pressure-cost} gives
$I\le\delta D_0+C_\delta Y\mathscr D$.
To estimate $\mathcal C$, extend $X$ by zero and put
$V_1=\min(u_-,C_1)$, $V_2=(X-1)_+$, with $C_1$ large enough that
$u_-\le V_1+2V_2$. In the notation of Lemma~\ref{lem:weighted-cubic-budget},
\[
 D_3(V_1)+D_3(V_2)\le C(\mathscr D+D_X),\qquad
 D_w(V_1)+D_w(V_2)\le C(D_0+I).
\]
For $V_2$ we used $X>1$ and $|X_r|\le|u_r|+Cg$ on its support.
Applying \eqref{eq:dense-cubic-trace} with $c_\alpha=0$ to $V_1,V_2$ and letting $N\to0^+$ gives \eqref{eq:iso-cost} for $n>0$.

Now let $n=0$ and set $g_0=g(t,0)$. We have
\[
 |\sqrt{g(r)}-\sqrt{g_0}|\le Cr\sqrt{Y},\qquad g_0\le CY .
\]
For a fixed small $c_1>0$ the interval $[0,c_1\sqrt{g_0/Y}]$ lies in
$[0,B_0]$ and $g\asymp g_0$ there. Its mass gives $g_0\sqrt{g_0/Y}\le C$.
Take $R_1=\eta\sqrt{g_0/Y}$ with $0<2\eta<c_1$. For $r\ge R_1$ up
to $B_0$ we have $g\le C_\eta Yr^2$, and $g^2\le C_\eta Yr$ by
splitting at $rg=1$ and using $g^4 r\le CY$. By \eqref{eq:energy-id} and \eqref{eq:iso-in}$_1$, the
contribution of $[R_1,B_0]$ to $I+\mathcal C$ is at most
\[
 C_\eta Y\int_0^{B_0}g^2(u^2+u_-^3)\,dr
 \le C_\eta Y(\mathscr D+D_X).
\]
For $z=v$ or $v_-$ let $\bar z$ denote its mean on $[R_1,2R_1]$ with respect to $r\,dr$.
By Jensen's inequality and $g\asymp g_0$ on $[0,2R_1]$,
\[
 \int_0^{R_1} g^{6-p}|\bar z|^p r\,dr
 \le C g_0^{6-p} R_1^2|\bar z|^p
 \le C g_0^{6-p}\int_{R_1}^{2R_1}|z|^p r\,dr
 \qquad (p=2,3).
\]
For $(z,p)=(v,2),(v_-,3)$ we have $g_0^{6-p}|z|^pr\le Cg^4u^2/r$ and $g_0^{6-p}|z|^pr\le Cg^3u_-^3/r^2$, respectively, so the bound on $[R_1,B_0]$ applies.
On $(0,2R_1)$ with measure $r\,dr$, the Poincar\'e and Sobolev inequalities on a rescaled disk~\cite{Evans10} give
\[
 \|z-\bar z\|_{L^2}^2\le C\min\{R_1^2\|v_r\|_{L^2}^2,Y/g_0^3\},\qquad
 \|z-\bar z\|_{L^4}^2\le C R_1\|v_r\|_{L^2}^2 .
\]
By the definition of $Y$, $\|v\|_{L^2}^2\le CY/g_0^3$. By H\"older's inequality the oscillations contribute at most
\[
 C\bigl(g_0^4R_1^2+g_0^3(Y/g_0^3)^{1/2}R_1\bigr)\|v_r\|_{L^2}^2
 \le C\big((g_0R_1)^2+R_1\sqrt{Y/g_0}\big)D_0\le C\eta D_0 .
\]
Taking $\eta$ small proves \eqref{eq:iso-cost}.
Now \eqref{eq:iso-diff}, \eqref{eq:iso-in} and Gr\"onwall's inequality
yield \eqref{eq:iso-kin}. Integrating $(\sqrt g)_r$ from $B_0$ as in
\eqref{eq:Y-density-cap} proves the density bounds, including $n=0$.
\end{proof}

\subsubsection{A fifth moment along trajectories}

\begin{proposition}\label{prop:small-five}
Assume \eqref{eq:coeff}, $0<h\le1/2$, and either $\alpha\ge3/4$ or $h\ge1/4$.
For radial data satisfying \eqref{eq:data-ball} or \eqref{eq:data-whole}, the density is uniformly bounded above throughout the maximal interval of positive strong existence.
\end{proposition}

\begin{proof}
By Propositions~\ref{prop:weighted-closure} and~\ref{prop:iso-weight} and \eqref{eq:Y-density-cap},
$\rho\le Cr^{-k}$ on the core for some $0<k<1/q_\alpha$.
Indeed $k=(1-2h)/q_\alpha$ works for $h<1/2$, and any such $k$ absorbs the logarithm at equality.
Hence $m\le Cr^{3-k}\le Cr^{2p_*}$. If the asserted bound fails, Lemma~\ref{lem:exterior}
and continuity give first maxima $M\to\infty$ on the core at times $t_M$ bounded away from zero.
Set
\[
\begin{gathered}
 \ell=M^{-\gamma/3},\qquad S=M^{\gamma/3-s},\qquad
 \varepsilon=M^{\gamma/3-q_\alpha}\le1,\\
 y=r/\ell,\qquad x=m/(M\ell^3),\qquad \tau=M^dt,\qquad R_1=\rho/M .
\end{gathered}
\]
As $k\gamma/3<1$, the maximum and first subsequent fall to $M/2$ lie below $\ell/2$ at $t_M$.
Take the cutoff of Lemma~\ref{lem:peak-pressure} with transition between
$m_A=m(t_M,\ell/2)$ and $m_B=m(t_M,\ell)$. In particular,
\[
 x_B=m_B/(M\ell^3)\le C M^{-1+k\gamma/3}=o(1).
\]

Up to $t_M$, splitting at $\ell$ and using $kd\le3d/\gamma$ gives
\[
 K r^{1-h}\le C\min(M^d,r^{-3d/\gamma})r^{1-h}\le C(1+M^d\ell^{1-h}).
\]
By \eqref{eq:w-weighted},
$\Dt(r^{-h}w)+Kr^{-h}w\le K^2r^{1-h}/(4h)$.
By \eqref{eq:strong-class} and radial symmetry, $|w_0(r)|\le Cr^{1/2}$ on the core. Thus $r^{-h}w_0$ is bounded for $h\le1/2$. Integrating along each trajectory gives
\begin{equation}\label{eq:five-wplus}
 w_+\le C(1+M^d\ell^{1-h})r^h,\qquad
 w_+/S\le C(M^{s-\gamma(1+h)/3}+\varepsilon)y^h\le Cy^h .
\end{equation}
As $\ell\le M^{-(d+s)/2}$ and $d\ge s$, $\eqref{eq:five-wplus}_1$ gives
$w_+/(AM^dR_A)\le CA^{-(1+h)/2}(r/R_A)^h$.
In this region $-1/3\le\beta=1-(2-h)/(2\alpha)\le1/4$.
The initial bound for $u_0/r$ follows from $\|\nabla \mathbf{U}_0\|_{L^\infty}\le C\|\mathbf{U}_0\|_{H^3}$ and $\mathbf{U}_0(0)=0$. At $R_{\mathrm c}$ use the boundary condition or \eqref{eq:ext-traces}.
Thus Lemma~\ref{lem:outward-scaled} with $h_w=h$, $B=1$, $B'=1/2$ and large fixed $A$ gives $u_+\le CM^d r$.

Since $\mathfrak D(5,0,\beta)=8+8\beta-25\beta^2\ge23/9$, apply \eqref{a:N8} with $j=5$.
For $J=S$ put $v=u_-/S$, $v_o=u_+/S$ and $Z=X/S$.
Put $x_c=m_{\mathrm c}/(M\ell^3)$. Using $\Phi\le CS$,
$M\ell^3 S^2=\varepsilon^{-1}$ and $M^{d+s}\ell^2=\varepsilon$ yields
\begin{equation}\label{eq:five-scaled}
\begin{gathered}
 0\le Z\le v\le C+Z,\qquad 0\le v_o\le C\varepsilon y,\\
 \sup_{0\le\tau\le M^dt_M}\int_0^{x_c} Z^5\,dx\le C\varepsilon,\\
 \int_0^{M^dt_M}\!\int_0^{x_c} y^{-2} Z^5\,dx\,d\tau
 \le \frac{\varepsilon^2}{S^3}\int_0^{t_M}\!\int_0^{R_{\mathrm c}(t)}\rho^\alpha X^5\,dr\,dt
 \le C\varepsilon^2 .
\end{gathered}
\end{equation}
In the time integral we used $R_1^{-s}\ge1$.

Fix $T_0>0$, let $I$ be as in Lemma~\ref{lem:peak-pressure}, $I'=M^d I$, and put $\sigma=2-h$.
On the rectangle $I'\times(0,x_B)$ one has $y\ge(3x)^{1/3}$ and
$\varepsilon\partial_\tau y=v_o-v$ at fixed $x$. Integration backwards from $y(M^dt_M,x)\le1$ gives
\[
 v_o\le C\varepsilon y\le C_{T_0}+C\int_{\inf I'}^{\sup I'} Z\,d\tau .
\]
Thus \eqref{eq:five-scaled} bounds the $L^5(0,x_B)$ norms of both $v_o$ and $v$ uniformly on $I'$.
Changing variables in \eqref{eq:three-errors} and applying H\"older's inequality, we find
\begin{align}
 M^{-a_\sigma}\mathfrak T
\le{}& C\int_0^{x_B}x^{-\sigma/3}y^{-h}(v_o+v+y^h)\,dx
\le C_{T_0}\bigl(x_B^{2/15}+x_B^{1-\sigma/3}\bigr)=o(1),\label{eq:five-T-bound}\\
 M^{-a_\sigma}\int_{\inf I}^{\sup I}\mathfrak A\,dt
 \le{}& C\varepsilon^{-1}\int_{\inf I'}^{\sup I'}\!\int_0^{x_B}x^{-\sigma/3}y^{-1-h}(v_o^2+v^2)\,dx\,d\tau,\notag
\end{align}
where $\|x^{-2/3}\|_{L^{5/4}(0,x_B)}=C x_B^{2/15}$. Since $\varepsilon^{-1}y^{-1-h}v_o^2\le Cy^{-h}v_o$ and $|I'|\le T_0$, the integral bound in \eqref{eq:five-T-bound} gives $o(1)$ for the $v_o^2$ term.
For $v^2\le C(v+Z^2)$, integrate along a fixed label to obtain, for $p>0$,
\begin{equation}\label{eq:five-yp}
 \int_{\inf I'}^{\sup I'} y^{-1-p}v\,d\tau
 =\frac{\varepsilon}{p}[y^{-p}]_{\inf I'}^{\sup I'}
 +\int_{\inf I'}^{\sup I'} y^{-1-p}v_o\,d\tau
 \le C_{p,T_0}\varepsilon x^{-p/3}.
\end{equation}
Taking $p=h$ in \eqref{eq:five-yp} bounds the linear contribution by $C_{T_0}x_B^{1/3}$.
Since $0<h\le1/2$, $y^{-1-h}Z^2\le(y^{-4/3}v)^{3/4}[(1+y^{-2})Z^5]^{1/4}$.
H\"older's inequality, \eqref{eq:five-yp} with $p=1/3$, and \eqref{eq:five-scaled} give
\begin{align*}
 \varepsilon^{-1}\int_{\inf I'}^{\sup I'}\!\int_0^{x_B}x^{-\sigma/3}y^{-1-h}Z^2\,dx\,d\tau
 \le{}& \frac{C_{T_0}}{\varepsilon}
 \left(\varepsilon\int_0^{x_B} x^{-(4\sigma+1)/9}\,dx\right)^{3/4}
 (\varepsilon+\varepsilon^2)^{1/4}
 \le C_{T_0} x_B^{h/3}.
\end{align*}

On $[m_A,m_B]$, integration of $u/r\le CM^d$ from $t$ to $t_M$ gives $y\ge e^{-CT_0}/2$ on $I$.
Choose $y_0\in[y/2,y]$ with $R_1(y_0)\le24x/(7y^3)$ by averaging.
Since $M^s\ell S=1$ and $dx=R_1 y^2dy$, integrating $(L\rho^\alpha/\alpha)_r=\rho(w-u)$ and using \eqref{eq:five-wplus} gives
\begin{align*}
 R_1^\alpha
 \le{}& C\left[(x/y^3)^\alpha+y^{-2}\int_{x(y_0)}^x(y^h+v(\tau,x'))\,dx'\right]\\
 \le{}& C\left[(x/y^3)^\alpha+xy^{h-2}+(x+x^{4/5})y^{-2}\right].
\end{align*}
Multiplication by $y^\sigma x^{-\sigma/3}$ leaves strictly positive powers of $x$ and nonpositive powers of $y$.
Thus $M^{-a_\sigma-d}W_\sigma P\le C y^\sigma x^{-\sigma/3} R_1^\alpha=o(1)$ uniformly on $[m_A,m_B]$.
Since $-\chi_m$ has integral one and $|I|\le T_0 M^{-d}$, the normalized integral of $\mathfrak B$ also tends to zero. This contradicts \eqref{eq:peak-cost}.
\end{proof}

\subsubsection{Small positive coupling near the BD curve}\label{sec:smallcoupling}

It remains to treat
\begin{equation}\label{eq:stokes-corner}
\frac{2}{3}\le\alpha<\frac{3}{4},\qquad
0<h<\frac{1}{4},\qquad
1\le\gamma\le 6\alpha-3 = 3q_\alpha,
\end{equation}
where $0<h<1/4$ is equivalent to $2(\alpha-1)a<b<2(8\alpha-7)a/7$.
Then $0\le c_\alpha<1/4$, $1/3\le q_\alpha<1/2$, $1/4<s\le1/3$, $0\le p_*<1/2$, $s\le d\le5\alpha-3<\alpha$ and $-1/2<\beta<-1/6$. Set
\begin{equation*}
\begin{gathered}
a_* = \frac{c_\alpha}{3}\in\left[0,\frac{1}{12}\right),\qquad
a_e = \left(a_*-\frac{h}{3}\right)_+\in\left[0,\frac{1}{12}\right),\\
p = d+s = \gamma-q_\alpha\in[2s,2q_\alpha],\qquad
a_0 = -2\beta\in\left(\frac{1}{3},1\right).
\end{gathered}
\end{equation*}
We have $1-a_0=(c_\alpha+h)/\alpha\in(0,2/3)$ and $2s-h(1+\alpha)>1/16$.
Set $\lambda_{\mathrm{cr}}=3c_\alpha/(1+5c_\alpha)<1/3$ and
$\delta_{\mathrm{cr}}=(1-a_0)\lambda_{\mathrm{cr}}/3$.
Since $2\lambda_{\mathrm{cr}}<\alpha$ and $c_\alpha,h<1/4$,
\[
 2\delta_{\mathrm{cr}}+a_e
 \le\frac{c_\alpha+h+(c_\alpha-h)_+}{3}
 =\frac{c_\alpha+\max\{c_\alpha,h\}}{3}<\frac16 .
\]

Suppose $\rho$ is unbounded on $[0,T_*)\times\Omega$. In $\R^3$ all sufficiently large maxima lie in the material core by \eqref{eq:ext-band}. Choose $t_*\in(0,T_*)$ and $R_s\in[0,R_{\mathrm c}(t_*)]$ along a sequence such that
\begin{equation}\label{eq:record-def}
M = \rho(t_*,R_s) = \sup_{0\le t\le t_*,\,0\le r\le R_{\mathrm{c}}(t)}\rho(t,r) \to \infty.
\end{equation}
For each such maximum set
\begin{equation}\label{eq:press-scales}
\ell = M^{-\gamma/3},\qquad
\varepsilon=M^{\gamma/3-q_\alpha}\le1,\qquad
m_* = c_\mu M\ell^{3} = c_\mu M^{1-\gamma},
\end{equation}
where $0<c_\mu<\min\{1,m_{\mathrm c}/2\}$. In Proposition~\ref{prop:corner-bound} we first fix $\theta_0$ small, then the weight parameters $e,z$ for $\alpha>2/3$ or $\zeta_0,\zeta_1$ for $\alpha=2/3$, and finally $c_\mu$ small.
Only constants independent of $c_\mu$ enter its choice. Other constants may depend on $c_\mu$, which we keep fixed as $M\to\infty$ and then $\delta\to0^+$.
Let $r_1>R_s$ be the first radius with $\rho(t_*,r_1)=M/2$. For large $M$, continuity and \eqref{a:R.3} or \eqref{eq:ext-band} give $r_1<R_{\mathrm c}(t_*)$.

\begin{lemma}\label{lem:record-loc}
Assume \eqref{eq:record-def}. Part (1) holds under \eqref{eq:coeff}
when $d>0$ and $b>-2a/3$. For parts (2) and (3) assume \eqref{eq:stokes-corner}.
\begin{enumerate}[label=(\arabic*),leftmargin=2em]
\item For every fixed $A_1>0$,
\begin{equation}\label{eq:vac-limit}
\sup_{0\le t\le t_*}\frac{1}{M\ell^{3}}\int_{B_{A_1\ell}(0)}\rho(t,\mathbf{x})\,d\mathbf{x} = o(1).
\end{equation}
\item For fixed $0<b_0\le1$ and $D>0$,
\begin{equation}\label{eq:subscale-loc}
\begin{gathered}
\sup\bigl\{r\in[0,R_{\mathrm{c}}(t)]:0\le t\le t_*,\ \rho(t,r)\ge b_0 M\bigr\} = o(\ell),\\
R_s = o(\ell),\qquad r_1 = o(\ell),\qquad
\sup_{0\le t\le t_*}m(t,D\ell) = o(m_*).
\end{gathered}
\end{equation}
\item Put $W_M=1+M^d\ell^{1-h}$. Then on the material core up to $t_*$,
\begin{equation}\label{eq:capped-u-w}
 u_+\le CM^d r,\qquad w_+\le C W_M r^h .
\end{equation}
\end{enumerate}
\end{lemma}

\begin{proof}
\emph{(1)} Suppose the left side of \eqref{eq:vac-limit} stays above
$c_0>0$ along a sequence. Choose $t_k$ at which the normalized mass
exceeds $c_0/2$. Local regularity keeps $t_k$ away from zero, and
$M^{-d}\to0$ since $d>0$.
With $t=t_k+M^{-d}\tilde\tau$, $\mathbf{x}=\ell \mathbf{y}$, $\varrho_k=\rho/M$ and
$\mathbf V_k=\mathbf{U}/(M^d\ell)$, \eqref{eq:cns} on $[-1,0]\times B_A(0)$ becomes
\begin{equation}\label{eq:vac-rescaled}
\left\{
\begin{aligned}
&\partial_{\tilde\tau}\varrho_k + \diver_{\mathbf{y}}(\varrho_k\mathbf{V}_k) = 0,\\
&\varepsilon\bigl[\partial_{\tilde\tau}(\varrho_k\mathbf{V}_k) + \diver_{\mathbf{y}}(\varrho_k\mathbf{V}_k\otimes\mathbf{V}_k)\bigr] + \nabla_{\mathbf{y}}(\kappa\varrho_k^{\gamma}) = \diver_{\mathbf{y}} S(\varrho_k,\mathbf{V}_k).
\end{aligned}
\right.
\end{equation}
For each fixed $A$, $0\le\varrho_k\le1$ on $B_A$ for large $k$.
Since $M^{\alpha+d}\ell^3=1$, $b>-2a/3$ and $\mathscr D\in L^1(0,T_*)$,
\eqref{eq:energy-id} on $[t_k-M^{-d},t_k]$ gives
\begin{equation*}
\int_{-1}^{0}\int_{B_A(0)}\varrho_k^{\alpha}\left(|\partial_{|\mathbf{y}|}\mathbf{V}_k|^{2}+\frac{|\mathbf{V}_k|^{2}}{|\mathbf{y}|^{2}}\right)\,d\mathbf{y}\,d\tilde\tau \to 0,
\end{equation*}
and hence, on $(-1,0)\times B_A(0)$,
\begin{equation*}
\|\varrho_k\mathbf{V}_k\|_{L^{2}} + \|\varrho_k\mathbf{V}_k\otimes\mathbf{V}_k\|_{L^{1}} + \|S(\varrho_k,\mathbf{V}_k)\|_{L^{2}} \to 0.
\end{equation*}
By \eqref{eq:energy-id} and $M^\gamma\ell^3=1$,
\[
 \int_{B_{R_-/(2\ell)}}\varrho_k(\tilde\tau,\mathbf{y})^\gamma\,d\mathbf{y}
 =\int_{B_{R_-/2}}\rho(t_k+M^{-d}\tilde\tau,\mathbf{x})^\gamma\,d\mathbf{x}\le C.
\]
Here $\rho^\gamma\le C(1+\mathcal H(\rho))$ even for $\gamma=1$. By \eqref{eq:vac-rescaled}, any local
weak-$*$ limit of $\varrho_k^\gamma$ in $L^\infty$ is independent of $\mathbf{y}$. The bound on expanding
balls forces it to vanish. Thus $\varrho_k\to0$ in $L^1((-1,0)\times B_A)$ for each $A$.
For $\phi\in C_c^\infty(B_A)$ with $\phi\ge\mathbf1_{B_{A_1}}$, \eqref{eq:vac-rescaled}$_1$ gives
\[
 \int_{B_A}\varrho_k(0,\mathbf{y})\phi\,d\mathbf{y}
 \le \int_{-1}^0\!\int_{B_A}
 \bigl(\varrho_k\phi+|\varrho_k\mathbf V_k|\,|\nabla\phi|\bigr)\,d\mathbf{y}\,d\tilde\tau=o(1),
\]
contrary to the choice of $t_k$.

\emph{(2) and (3)} Set
\begin{equation*}
B_+ = \sup_{0\le t\le t_*,\,0<r\le R_{\mathrm{c}}(t)}K\bigl(\rho(t,r)\bigr)r^{1-h}.
\end{equation*}
Since $h<1/4$, $r^{-h}w_0$ is bounded. Completing the square in
\eqref{eq:w-weighted} yields
$\Dt(r^{-h}w)+Kr^{-h}w\le KB_+/(4h)$, so $w_+\le C(1+B_+)r^h$.
Choose $r_0\in[r/2,r]$ with $\rho(t,r_0)\le Cm/r^3$ and integrate
$(\rho^\alpha)_r=(\alpha/L)\rho(w-u)$ from $r_0$ to $r$. We obtain
\begin{align}
 \rho^\alpha
 \le{}& C\big[(m/r^3)^\alpha+(1+B_+)m r^{h-2}+m^{1/2}r^{-2}\big]\label{eq:rec-rho-a}\\
 \le{}& C r^{-3\alpha/\gamma}+C(1+B_+)r^{1+h-3/\gamma}.\label{eq:rec-rho-b}
\end{align}
The $u_-$ contribution in \eqref{eq:rec-rho-a} is at most
$Cr^{-2}m^{1/2}\|u_-\|_{L^2((0,m),dn)}$ by Cauchy--Schwarz. Use \eqref{eq:energy-id},
$m\le Cr^{3-3/\gamma}$ and $\gamma\le3q_\alpha$ for \eqref{eq:rec-rho-b}.
If $B_+\ge1$, take a maximizer $(\bar t,\bar r)$ and set
$x_0=\rho(\bar t,\bar r)\bar r^{3/\gamma}$. By \eqref{eq:rec-rho-b},
$x_0^\alpha\le C+C x_0^d\bar r^{3q_\alpha/\gamma-1}$, so $x_0\le C$
since $d<\alpha$ and $\gamma\le3q_\alpha$. Splitting at $\bar r=\ell$ gives
\begin{equation*}
B_+ \le C\min\bigl\{M^{d}\bar r^{1-h},\,\bar r^{1-h-3d/\gamma}\bigr\} \le C\bigl(1+M^{d}\ell^{1-h}\bigr),
\end{equation*}
which proves the asserted bound for $w_+$. Put
$y=r/\ell$, $x=m/(M\ell^3)$, $R_\rho=\rho/M$ and
$\omega_M=M^s\ell^{1+h}W_M\le C$. On $y\ge D\ge1$, \eqref{eq:rec-rho-b} gives
\[
 R_\rho^\alpha\le C(y^{-3\alpha/\gamma}+\omega_M y^{1+h-3/\gamma}).
\]
In this range $1+h-3/\gamma<-3/4$. On any fixed $\delta\le y\le D$, \eqref{eq:rec-rho-a} and part (1) give
\[
 R_\rho^\alpha\le C\big[(x/y^3)^\alpha+\omega_M x y^{h-2}
               +\sqrt\varepsilon\,x^{1/2} y^{-2}\big]=o(1).
\]
Taking $D$ large and then $M$ large proves \eqref{eq:subscale-loc}.
As in Proposition~\ref{prop:small-five}, $\ell\le M^{-(d+s)/2}$ and $d\ge s$ give
\[
 \frac{w_+}{AM^d R_A}\le C A^{-(1+h)/2}(r/R_A)^h
\]
with $R_A$ as in Lemma~\ref{lem:outward-scaled}. Since $u/r$ is bounded
initially and at the outer edge, that lemma with $h_w=h$, $B=1$, $B'=1/2$
and large fixed $A$ gives \eqref{eq:capped-u-w}.
\end{proof}

We estimate the kinetic energy on small mass intervals. Fix $T_0>0$ and set
\[
I_M = \bigl[t_*-T_0 M^{-d},\,t_*\bigr],\qquad
m_A = m(t_*,\ell),\qquad
m_B = m(t_*,2\ell),
\]
where $I_M\subset(0,t_*]$ and $m(t_*,r_1)<m_A<m_B=o(m_*)$ for large $M$
by Lemma~\ref{lem:record-loc}(2). Choose a smooth nonincreasing $\chi$ equal to one
on $[0,m_A]$ and zero on $[m_B,m_{\mathrm c}]$. Use $W_\sigma$ and
$a_\sigma=a_*+h/3$ from Subsubsection~\ref{sec:sharedcomparison}. Set $v=u_-$ and
\begin{equation}\label{eq:shape-defs}
\begin{gathered}
 U_{\mathrm{ac}}=M^{(\gamma-1)/2},\qquad
 Z=\frac{\rho}{\widehat\rho}=\frac{\rho r^3}{3m},\qquad
 J(t,m)=\frac{1}{2}\int_0^m v(t,n)^2\,dn,\\
\mathcal{T}(g) = M^{-a_\sigma}\int_{t_*-T_0 M^{-d}}^{t_*}\!\int_{0}^{m_B}W_\sigma\frac{g^{2}}{r^{3}}\,dm\,d\tau,
\end{gathered}
\end{equation}
and write $x=m/m_*$, $y_r=r/\ell$, $U_\rho=\rho/M$ and
$B_m=3m/(Mr^3)\in(0,1]$. Since $\gamma(1+h)/3-s\ge(q_\alpha-\gamma/3)/2$,
$\omega_M\le C\sqrt\varepsilon$.

\begin{lemma}\label{lem:shared-tools}
Assume \eqref{eq:stokes-corner} and \eqref{eq:record-def}--\eqref{eq:press-scales}.
\begin{enumerate}[label=(\arabic*),leftmargin=2em]
\item Let $\psi,X_s\ge0$, with $\psi,X_s^2$ of class $C^1$ for $r>0$
on the material interval. Assume $X_s$ vanishes near zero uniformly
on $[0,t_*]$. At fixed mass set
\begin{equation*}
J_\psi(t,m) = \frac{1}{2}\int_{0}^{m}\psi X_s^{2}\,dn.
\end{equation*}
Assume $J_\psi(t,m_*)\le C$, $J_\psi(0,m)\le Cm$ and, pointwise on $(0,t_*]\times(0,m_*)$,
\begin{equation}\label{eq:parab-diff}
(\partial_t - A_m\partial_{mm} - b_m\partial_m + \omega_0)J_\psi
\le C\mathscr D(t)J_\psi^{1/2}x^{1/2-\delta_s} + C_0(\omega_0 m + |b_m|),
\end{equation}
where $A_m>0$, $b_m<0$, $\omega_0\ge 0$, $C_0\ge 0$, and $\delta_s\in[0,\frac{1}{2})$. Then for every fixed $\eta\in(0,1-2\delta_s]$,
\begin{equation}\label{eq:parab-conc}
J_\psi(t,m) \le C_\eta x^{\eta}\qquad (0\le t\le t_*,\ 0<m\le m_*).
\end{equation}
\item Suppose $J(t,m)\le C x^{\eta}$ on $[0,t_*]\times(0,m_*]$ with $\eta\in[0,1]$. Then
\begin{equation}\label{eq:half-shell-env}
U_\rho^{\alpha} \le C\Bigl(B_m^{\alpha} + \omega_M x^{(1+h)/3}B_m^{(2-h)/3} + \sqrt\varepsilon\,x^{\eta/2-1/6}B_m^{2/3}\Bigr).
\end{equation}
Write $\widetilde v=v/U_{\mathrm{ac}}$ and put
\begin{equation*}
D_v^{\sharp}(\tilde\tau) = M^{-d}\int_{0}^{R_{\mathrm{c}}(t)}\rho^{\alpha}v_r^{2}r^{2}\,dr,\qquad t = t_* + M^{-d}\tilde\tau.
\end{equation*}
For $0<x\le1$ we have
\begin{equation}\label{eq:half-level-trace}
\widetilde{v}^{2}
\le C\bigl(x^{\eta}U_\rho^{-1}y_r^{-3}
+ \omega_M x^{\eta}U_\rho^{-\alpha}y_r^{h-2}
+ \varepsilon x^{2\eta}U_\rho^{-2\alpha}y_r^{-4}
+ \sqrt\varepsilon\,x^{\eta/2}U_\rho^{-(1+\alpha)/2}y_r^{-2}(D_v^{\sharp})^{1/2}\bigr),
\end{equation}
and at each fixed mass $0<m\le m_*$,
\begin{equation}\label{eq:weighted-strain}
 \int_{-T_0}^0 B_m^{1/6}\frac{\widetilde v}{y_r}\,d\tilde\tau
 \le C_{T_0}\sqrt\varepsilon .
\end{equation}
\end{enumerate}
\end{lemma}

\begin{proof}
For (1), $J_\psi$ is continuous up to the boundary and $C^{1,2}$ for $t,m>0$. By \eqref{eq:strong-class} and \eqref{eq:energy-id}, $\mathscr D$ is continuous. Set
\[
 W_\eta=C_1x^\eta\exp\left(C_2\int_0^t\mathscr D(\tau)\,d\tau\right),\qquad
 (W_\eta)_m=\eta W_\eta/m,\qquad (W_\eta)_{mm}\le0.
\]
Take $C_2>C$ and $C_1>\max\{1,C_0/\eta\}$ large enough that $W_\eta>J_\psi$ initially for $m>0$ and at $m=m_*$. Since $x^\eta\ge\max\{m,x^{1-2\delta_s}\}$, we have $W_\eta^{1/2}x^{1/2-\delta_s}\le W_\eta$ and $(W_\eta)_m>C_0$. Thus $b_m<0$ makes $W_\eta$ a strict supersolution of \eqref{eq:parab-diff}.
For small $\epsilon>0$, $J_\psi(t,\epsilon)=0$. At a first contact on $[\epsilon,m_*]$, $J_\psi-W_\eta$ would have nonnegative time derivative, zero first mass derivative and nonpositive second mass derivative, a contradiction. Letting $\epsilon\to0^+$ gives \eqref{eq:parab-conc} by \eqref{eq:energy-id}.

For (2), bound the $u_-$ term in the derivation of \eqref{eq:rec-rho-a} by
$Cr^{-2}m^{1/2}J(t,m)^{1/2}$. By \eqref{eq:capped-u-w} and $J\le Cx^\eta$,
\begin{equation}\label{eq:corner-shell}
U_\rho^{\alpha} \le C\Bigl(x^{\alpha}y_r^{-3\alpha} + \omega_M x y_r^{h-2} + \sqrt\varepsilon\,x^{(1+\eta)/2}y_r^{-2}\Bigr),
\end{equation}
which gives \eqref{eq:half-shell-env} upon substituting $y_r^3=3c_\mu x/B_m$. In particular, $x^\alpha y_r^{-3\alpha}=(3c_\mu)^{-\alpha}B_m^\alpha$.
For \eqref{eq:half-level-trace} we may assume $J(t,m)>0$, since otherwise
$v(t,r)=0$. Take the largest $I_r=[r_a,r]\subset[r/2,r]$
on which $\rho\ge\rho(t,r)/2$. If $r_a=r/2$, then $|I_r|=r/2$.
Otherwise $\rho(t,r_a)=\rho(t,r)/2$, so integrating $-(\rho^{-s})_y=(s/L)(w-u)$
over $I_r$ and using \eqref{eq:capped-u-w} and Cauchy--Schwarz gives
\begin{equation*}
\bigl(2^{s}-1\bigr)\rho(t,r)^{-s}
\le C W_M r^{h}|I_r| + C J(t,m)^{1/2}\rho(t,r)^{-1/2}r^{-1}|I_r|^{1/2}.
\end{equation*}
Comparing the two terms when $r_a>r/2$, we obtain in both cases
\begin{equation*}
|I_r|\ge c\min\left\{r,\ \frac{\rho(t,r)^{-s}}{W_M r^{h}},\ \frac{\rho(t,r)^{2\alpha-1}r^{2}}{J(t,m)}\right\}.
\end{equation*}
Choose $r_0\in I_r$ where $v^2$ does not exceed its average on $I_r$.
Integrating $(v^2)_y=2vv_y$ from $r_0$ to $r$ gives
\begin{align*}
v(t,r)^{2}
\le{}& \frac{C J(t,m)}{\rho(t,r)r^{2}|I_r|}
+ 2\left(\int_{I_r}\rho v^{2}y^{2}\,dy\right)^{1/2}\left(\int_{I_r}\rho^{-1}v_y^{2}y^{-2}\,dy\right)^{1/2}\\
\le{}& \frac{C J(t,m)}{\rho(t,r)r^{2}|I_r|}
+ C J(t,m)^{1/2}\rho(t,r)^{-(1+\alpha)/2}r^{-2}M^{d/2}\bigl(D_v^{\sharp}\bigr)^{1/2}.
\end{align*}
Insert the lower bound for $|I_r|$ and divide by $U_{\mathrm{ac}}^2$.
Then $m_*U_{\mathrm{ac}}^2=c_\mu$ and $\ell M^d/U_{\mathrm{ac}}=\sqrt\varepsilon$
give \eqref{eq:half-level-trace}. At fixed mass,
\[
 2\partial_t B_m^{1/6}=B_m^{1/6}\frac{v-u_+}{r}.
\]
Since $B_m\le1$ and $u_+/r\le CM^d$ by \eqref{eq:capped-u-w},
integration on $I_M$ gives $\int_{I_M}B_m^{1/6}(v/r)\,dt\le2+CT_0$.
This proves \eqref{eq:weighted-strain} after rescaling.
\end{proof}

\begin{proposition}\label{prop:corner-bound}
Under \eqref{eq:stokes-corner}, the density is uniformly bounded above on
$[0,T_*)$ in both domains.
\end{proposition}

\begin{proof}
Suppose \eqref{eq:record-def} holds. Fix $5/6+a_e<\eta<1-2\delta_{\mathrm{cr}}$.
We first prove
\begin{equation}\label{eq:corner-kinetic}
 J(t,m)\le C x^\eta\qquad (0\le t\le t_*,\ 0<m\le m_*).
\end{equation}
Take a smooth cutoff $0\le\chi_H\le1$ equal to zero on $[0,1]$ and to one
on $[2,\infty)$. Set $P_H=P\chi_H(\rho)^2$, $P_L=P-P_H$,
$f_H=P_H/(L\rho^\alpha)$ and $R_*(t)=r(t,2m_*)$. For $0<r<R_*(t)$ put
\[
 B_s=r^{a_0}\left(c_\mu+\int_r^{R_*(t)}f_H(\rho(t,y))y^{-a_0}\,dy\right),
 \qquad V_s=u+B_s,\qquad X_s=(V_s)_- .
\]
Since $a_0=-2\beta$, $(B_s)_r+2\beta B_s/r=-f_H$.
Differentiating along the flow and substituting into \eqref{eq:u-expanded} gives
\begin{align}
 (\Dt-\mathcal A_{\rho,\beta})V_s
 ={}&a_0 u B_s/r+F_s+2(1-\beta)\nu
       \left(\frac{f_H}{r}+\frac{(1+2\beta)B_s}{r^2}\right)-\frac{P_{L,r}}{\rho},
       \label{eq:corner-shift}\\
 F_s={}&r^{a_0}\int_r^{R_*(t)}
 \left[(f_H-\rho f_H')u_y-(a_0 f_H+2\rho f_H')\frac{u}{y}\right]y^{-a_0}\,dy .\notag
\end{align}
Set $p_B=3d/\gamma-1$ and $t_B=(\gamma-1)/p$. Since $\rho\le M$,
\[
 \int_0^{R_*(t)}\rho y^2\,dy=2c_\mu M^{1-\gamma},
 \qquad \int_0^{R_*(t)}\rho^\gamma y^2\,dy\le 2c_\mu.
\]
For $j=1,\gamma$ we have $d<j$ and $a_0+3d/j>1$. Hence
\begin{align*}
 B_s-c_\mu r^{a_0}
 \le{}& C r^{a_0}\left(\int_0^{R_*(t)}\rho^j y^2\,dy\right)^{d/j}
 \left(\int_r^\infty y^{-(ja_0+2d)/(j-d)}\,dy\right)^{1-d/j}\\
 \le{}& C r^{-p_B}\min\{c_\mu^{d/\gamma},c_\mu^d y_r^{-(3d-1-p_B)}\}.
\end{align*}
In particular $B_s r^{p_B}\le C c_\mu^{d/\gamma}$, since $a_0+p_B>0$. Splitting at $\ell$ and using $\rho\le M$ below $\ell$ gives
\begin{equation}\label{eq:corner-B}
 B_s\le C M^{d-\gamma/3}
 \begin{cases}
 y_r^{a_0},&y_r\le1,\\
 y_r^{-p_B},&y_r\ge1.
 \end{cases}
\end{equation}

Put $\Theta=B_s\rho^s r$ and fix a small $\theta_0>0$.
We choose a weight $\psi\asymp1$ with $k=r\partial_r\log\psi$ small
and positive. First let $\alpha>2/3$. Then
\[
 t_B-p_B=\frac{d(3q_\alpha-\gamma)}{\gamma p}\ge0,
 \qquad 3d-1-p_B=3d(1-1/\gamma)\ge0 .
\]
The two differences cannot vanish together. Fix
$0<e<\min\{1,(p/s)(a_0+t_B),(p/s)(t_B-p_B+3d-1-p_B)\}$ and set
\[
 \psi=\exp\left(\frac{z}{e}\bigl(r^e+1-(1+y_r)^{-e}\bigr)\right),
 \qquad k=\frac{r\psi_r}{\psi}=z\left(r^e+\frac{y_r}{(1+y_r)^{1+e}}\right).
\]
Choose $z>0$ small so that $k\le1$ and $\mathfrak D(2,k,\beta)\ge c>0$
on $(0,R_+]$. Then $\psi\asymp1$ and $k/r\ge c$. We have $rB_s\le Cc_\mu^{d/\gamma}$
and, for $y_r\le1$, $\Theta\le Cc_\mu^{d/\gamma} M^s\ell^{1-p_B}\le Cc_\mu^{d/\gamma}$.
Thus for small $c_\mu$, $\Theta>\theta_0$ implies $\rho>2$ and $y_r>1$.
On this set
\begin{align}
 (B_s r^{t_B})^{p/s}
 \le{}& C c_\mu^{dp/s}
  \left(r^{a_0+t_B}+r^{t_B-p_B}y_r^{-(3d-1-p_B)}\right)^{p/s}
 \le C c_\mu^{dp/s} k,\notag\\
 \frac{k\rho^{\gamma-1}}{B_s^2}
 ={}& k\Theta^{(\gamma-1)/s}(B_s r^{t_B})^{-p/s}
 \ge c_{\theta_0}c_\mu^{-dp/s}.
 \label{eq:corner-absorb}
\end{align}
In the first line we used
$r^{t_B-p_B}y_r^{-(3d-1-p_B)}\le\max(r,y_r^{-1})^{t_B-p_B+3d-1-p_B}$.

For $\alpha=2/3$, $\gamma=1$, $p_B=t_B=0$, $m_*=c_\mu$ and
$a_0=1-3h/2>5/8$. Both differences vanish, so we use a weight depending on time.
With $G(t,y)=y\rho(t,y)^{1/3}$ we have
\begin{equation}\label{eq:corner-log}
 \int_0^{R_*}G^3\,\frac{dy}{y}=2c_\mu,\qquad
 \int_0^{R_*}(1+|\log y|)G^3\,\frac{dy}{y}\le C,\qquad
 \int_0^{R_*}G^2\,\frac{dy}{y}\le C c_\mu^{1/6}.
\end{equation}
For $y<1$ split at $\rho=y^{-2}$. Below this level the logarithmic
integrand is bounded by $1+|\log y|$ in $dy$, and above it use the
isothermal relative potential in \eqref{eq:rel-pot}. The last bound
follows from H\"older's inequality with the three factors
$(G^3)^{1/6}$, $((1+|\log y|)G^3)^{1/2}$ and $(1+|\log y|)^{-1/2}$.

For $\zeta_0,\zeta_1>0$ define
\begin{equation}\label{eq:corner-moving}
 \begin{aligned}
 \log\psi(t,r)={}&2\zeta_0\sqrt r-2\zeta_1\int_r^{R_*}
          (1-\sqrt{r/y})G(t,y)^2\,\frac{dy}{y},\\
 k(t,r)={}&\zeta_0\sqrt r+\zeta_1\int_r^{R_*}\sqrt{r/y}\,G(t,y)^2\,\frac{dy}{y}.
 \end{aligned}
\end{equation}
In particular $k/r\ge c$. By Cauchy--Schwarz and $2a_0>1/2$,
\[
 B_s^2\le C c_\mu^2 r^{2a_0}
      +C\int_r^{R_*}\sqrt{r/y}\,G^2\,\frac{dy}{y}
 \le C(c_\mu^2/\zeta_0+1/\zeta_1)k .
\]
Choose $\zeta_0$ small, $\zeta_1$ large and then $c_\mu$ small.
By \eqref{eq:corner-log}, $\psi\asymp1$, $k\le1$ and
$\mathfrak D(2,k,\beta)\ge c>0$. As $B_s\le Cc_\mu^{1/3}$, $\Theta>\theta_0$
implies $\rho>2$. There $k\rho^{\gamma-1}/B_s^2=k/B_s^2$ can be made
arbitrarily large, as in \eqref{eq:corner-absorb}.

For both choices of the weight we have
\begin{equation}\label{eq:corner-moving-time}
 \Dt\log\psi=k u/r+E_\psi,\qquad
 |E_\psi|\le C(\mathscr D(t)k/r)^{1/2}.
\end{equation}
For $\alpha>2/3$ we have $E_\psi=0$. In \eqref{eq:corner-moving} both limits
follow the flow. At fixed mass, $G^2\,dy/y=G^{-1}\,dm$ and
$\Dt\log G=(u(t,y)/y-u_y(t,y))/3$. Differentiating the kernel and $G^{-1}$ gives
\begin{align*}
 E_\psi={}&\zeta_1\int_r^{R_*}\left[
 \frac{2}{3}(1-\sqrt{r/y})\left(\frac{u(t,y)}{y}-u_y(t,y)\right)
 -\sqrt{r/y}\,\frac{u(t,y)}{y}\right]G^2\,\frac{dy}{y},\\
 |E_\psi|\le{}& C\zeta_1\mathscr D(t)^{1/2}
 \left(\int_r^{R_*} G^2\,\frac{dy}{y^2}\right)^{1/2}
 \le C(\mathscr D(t)k/r)^{1/2},
\end{align*}
where we used \eqref{eq:energy-id}, $b>-2a/3$ and $r/y\le\sqrt{r/y}$.
Let $A_m=L\rho^{1+\alpha}r^4$, $b_m=(4b-Lk)\rho^\alpha r/2<0$ and
$H_s=\nu(f_H/r+B_s/r^2)$. Since $u=O_{t_*}(r)$ and
$B_s\ge c_\mu r^{a_0}$ with $a_0<1$, $X_s$ vanishes near zero.
For $r>0$, $u_t$ is continuous up to $t=0$ by \eqref{eq:strong-class}, so $X_s^2$ is $C^1$.
Test \eqref{eq:corner-shift} by $-\psi X_s\,dn$ on $0<n<m\le m_*$. Since $(J_\psi)_m=\psi X_s^2/2$, the upper flux is
$L\rho^\alpha r^2\psi((X_s^2)_r/2+2\beta X_s^2/r)=A_m(J_\psi)_{mm}+2b_m(J_\psi)_m$.
Using \eqref{eq:corner-moving-time} and the quadratic form of
Lemma~\ref{lem:radial-stress-coercivity} with $r\psi_r=k\psi$, we obtain
\begin{align}
 \MoveEqLeft[2](\partial_t-A_m\partial_{mm}-2b_m\partial_m)J_\psi
  +c\int_0^{r(t,m)}\psi\rho^\alpha(r^2|(X_s)_r|^2+X_s^2)\,dr
  +\int_0^m\psi\left(\frac{k v X_s^2}{2r}+c H_s X_s\right)dn\notag\\*
 \le{}&\int_0^m\psi\left(a_0\frac{v B_s}{r}-F_s+\frac{1}{2} E_\psi X_s\right) X_s\,dn
     +\int_0^{r(t,m)}P_{L,r}\psi r^2 X_s\,dr .\label{eq:corner-test}
\end{align}
Where $X_s>0$, we have $v=X_s+B_s$. If $\Theta\le\theta_0$, then
$a_0vB_sX_s/r\le C\theta_0(\rho^{-s}X_s^2/r^2+H_s X_s)$.
Otherwise $v\le2B_s$ for $X_s\le B_s$ and $v\le2X_s$ for $X_s>B_s$.
Young's inequality and the lower bound for $k\rho^{\gamma-1}/B_s^2$ give
\[
 a_0\frac{vB_s X_s}{r}\le\frac{k v X_s^2}{4r}
 +\frac{C B_s^2 X_s}{kr}
 \le\frac{k v X_s^2}{4r}+\frac{c}{4}H_s X_s .
\]
Indeed $rH_s\ge c'\rho^{\gamma-1}$ for $\rho>2$. With the parameters chosen in the order specified after \eqref{eq:press-scales}, the shift uses at most half the angular damping and one quarter of the $H_s$ term. By \eqref{eq:corner-moving-time} and $X_s\le v$,
\[
 \frac{1}{2}|E_\psi|X_s^2\le\frac{k v X_s^2}{8r}+C\mathscr D(t)X_s.
\]
Since $f_H=(\kappa/L)\rho^d\chi_H^2$, we have $|\rho f'_H|+f_H\le C\rho^d\chi_H$.
For $\rho\ge1$ and $\xi_s=(2d-\alpha)_+/d<1$, $\rho^{2d-\alpha}\chi_H^2\le Cf_H^{\xi_s}$,
where $f_H^0=1$. Cauchy--Schwarz and H\"older's inequality give
\begin{align*}
 |F_s|^2\le{}& C\mathscr D(t)r^{2a_0}\int_r^{R_*(t)}f_H^{\xi_s}y^{-2-2a_0}\,dy\\
 \le{}&C\mathscr D(t)r^{2a_0}
   (B_s r^{-a_0})^{\xi_s}r^{-1-2a_0+(a_0-1)\xi_s}
 = C\mathscr D(t)r^{-1}(B_s/r)^{\xi_s}.
\end{align*}
Since $B_s/r\ge c$, splitting at $\rho^d=B_s/r$ for $\rho\ge2$ and using
$\nu\ge c$ otherwise gives $rH_s\ge c(B_s/r)^{(\gamma-1)/d}$.
Young's inequality with $\lambda_s=(d-q_\alpha)_+/d$ yields
\begin{equation}\label{eq:corner-Fs}
 |F_s|\le \frac{c}{4}H_s+C\mathscr D(t)(1+(B_s/r)^{\lambda_s}).
\end{equation}
For the last term of \eqref{eq:corner-test}, $P_L\le C\rho^\alpha$, $P_L^2\le C\rho^{1+\alpha}$ and $|b_m|\ge c\rho^\alpha r$ yield
\begin{equation*}
\begin{aligned}
 \int_0^{r(t,m)}P_{L,r}\psi r^2X_s\,dr
 \le{}& P_L\psi r^2 X_s\big|_{r(t,m)}-\int_0^{r(t,m)}P_L\psi r^2(X_s)_r\,dr\\
 \le{}& |b_m|\bigl((J_\psi)_m+C\bigr)
       +\frac{c}{2}\int_0^{r(t,m)}\psi\rho^\alpha r^2|(X_s)_r|^2\,dr+Cm.
\end{aligned}
\end{equation*}
For $X_s\ge1$ use $k/r\ge c$ and $v\ge X_s$, and for $X_s<1$ use
$H_s\ge c$. Thus for some fixed $\omega_0>0$,
\begin{equation}\label{eq:corner-damp}
 \int_{0}^{m}\psi\left(\frac{k v X_s^{2}}{8r} + \frac{c}{4}H_s X_s\right)\,dn \ge \omega_0 J_\psi .
\end{equation}
With $\delta_s=(1-a_0)\lambda_s/3\le\delta_{\mathrm{cr}}$, \eqref{eq:corner-B} and $y_r\ge c x^{1/3}$ give
\begin{equation}\label{eq:corner-Bs-int}
 \int_0^m(1+(B_s/r)^{\lambda_s})^2\,dn
 \le C m_* M^{2d\lambda_s} x^{1-2\delta_s}\le C x^{1-2\delta_s},
\end{equation}
since $1-\gamma+2d\lambda_s=\max(1-\gamma,\gamma-3q_\alpha)\le0$.
Insert \eqref{eq:corner-Fs}--\eqref{eq:corner-damp} into \eqref{eq:corner-test}.
Moving $|b_m|(J_\psi)_m$ to the left leaves $-b_m(J_\psi)_m$ there.
By Cauchy--Schwarz and \eqref{eq:corner-Bs-int},
\[
 \mathscr D\int_0^m\psi X_s\bigl(1+(B_s/r)^{\lambda_s}\bigr)\,dn
 \le C\mathscr D J_\psi^{1/2}x^{1/2-\delta_s}.
\]
This gives \eqref{eq:parab-diff}. Since $X_s\le v$, the initial and
outer bounds follow from the initial velocity and \eqref{eq:energy-id}.
Lemma~\ref{lem:shared-tools}(1) gives $J_\psi\le Cx^\eta$.
In \eqref{eq:corner-B}, $M^{d-\gamma/3}=\sqrt\varepsilon\,U_{\mathrm{ac}}\le U_{\mathrm{ac}}$.
For $p_B<0$ and $y_r\ge1$ use $M^{d-\gamma/3}y_r^{-p_B}=r^{-p_B}\le C$.
Hence $B_s\le C U_{\mathrm{ac}}$ in all cases.
Thus $J\le C(J_\psi+mU_{\mathrm{ac}}^2)\le C(x^\eta+c_\mu x)$,
which proves \eqref{eq:corner-kinetic}.

Divide \eqref{eq:radial-sys}$_2$ by $\rho$ and test on $I_M$ by
$-x^{-\lambda_1}\varphi(x/\delta)v\,dm$, where $\lambda_1=1/3+a_e/2$,
$0<\delta<1/4$ and $\varphi$ is the square of a smooth cutoff equal to one
on $[0,1]$ and zero on $[2,\infty)$. In the variables of Lemma~\ref{lem:shared-tools}(2) set
\[
 S_\delta=\int_{-T_0}^0\int_0^{2\delta}
 x^{-\lambda_1}\varphi(x/\delta) U_\rho^{-s}\frac{\widetilde v^2}{y_r^2}\,dx\,d\tilde\tau .
\]
The weight is fixed in mass. For each fixed $M$ the flux is
$O_{t_*}(r^{3-3\lambda_1})=o(1)$ at zero since $v=O_{t_*}(r)$.
Integrating the stress by parts and using $P_r=\rho K(w-u)$ gives
\begin{align*}
\MoveEqLeft[2]\frac{1}{2}\frac{d}{dt}\int_{0}^{2\delta m_*}x^{-\lambda_1}\varphi(x/\delta)v^{2}\,dm
 - \int_{0}^{r(t,2\delta m_*)}x^{-\lambda_1}\varphi(x/\delta)\Bigl(\sigma_{rr}v_r r^{2} + 2\sigma_{\vartheta\vartheta}v r\Bigr)\,dr\\*
={}& \int_{0}^{r(t,2\delta m_*)}\sigma_{rr}\partial_r\bigl(x^{-\lambda_1}\varphi(x/\delta)\bigr)v r^{2}\,dr
 + \int_{0}^{2\delta m_*}x^{-\lambda_1}\varphi(x/\delta)K(\rho)(w+v)v\,dm.
\end{align*}
On $\{v>0\}$ use $u=-v$ and the quadratic form in the proof of Lemma~\ref{lem:radial-stress-coercivity} with $l=2$, $z=0$.
Since $r x_r=3x Z$ and $|\varphi'|^2\le C\varphi$,
\[
 r|\partial_r(x^{-\lambda_1}\varphi(x/\delta))|
 \le C x^{-\lambda_1} Z\sqrt{\varphi(x/\delta)}
 \bigl(\sqrt{\varphi(x/\delta)}+\mathbf1_{\{\delta\le x\le2\delta\}}\bigr).
\]
Young's inequality absorbs half the viscous integral. Integrate over $I_M$
and multiply by $\varepsilon/c_\mu$. Since $\varepsilon M^{-d-s}\ell^{-2}=1$,
we obtain
\begin{align}
 S_\delta\le{}& C\varepsilon\int_0^{2\delta}x^{-\lambda_1}\widetilde v(-T_0,x)^2\,dx
   +C\varepsilon\int_{-T_0}^0\int_0^{2\delta}
     x^{-\lambda_1}U_\rho^d\left(\widetilde v^2+\frac{w_+^2}{U_{\mathrm{ac}}^2}\right)dx\,d\tilde\tau\notag\\*
 &\quad+C\int_{-T_0}^0\int_0^{2\delta}
 x^{-\lambda_1} U_\rho^{-s}\frac{\widetilde v^2}{y_r^2} Z^2
 \bigl(\varphi(x/\delta)+\mathbf1_{\{x\ge\delta\}}\bigr)\,dx\,d\tilde\tau .
 \label{eq:corner-action}
\end{align}
For $x\le1$ and $y_r\ge1$, \eqref{eq:corner-shell} gives
$U_\rho^\alpha\le C y_r^{h-2}$. Thus
$\varepsilon U_\rho^d(w_+/U_{\mathrm{ac}})^2\le C\omega_M^2 U_\rho^d y_r^{2h}\le C$
since $(2-h)d/\alpha>7/12>2h$. Set $x_j=2^{-j}(2\delta)$ for $j\ge0$. By \eqref{eq:corner-kinetic}, the first two
integrals in \eqref{eq:corner-action} are bounded by
$C_{T_0}\sum_{j\ge0}x_j^{\eta-\lambda_1}\le C_{T_0}\delta^{\eta-\lambda_1}$.
For small fixed $z_0>0$, the part containing $\varphi$ on $Z<z_0$ is at most $S_\delta/2$.

On each shell $x_j/2<x\le x_j$ use $Z=U_\rho/B_m$ and
$y_r^3=3c_\mu x/B_m$. By \eqref{eq:corner-kinetic}, the contribution
of any subset of this shell to the last integral in \eqref{eq:corner-action}
is bounded by
\[
 C_{T_0}x_j^{\eta-1-a_e/2}\|U_\rho^{1+\alpha} B_m^{-4/3}\|_{L^\infty}.
\]
On $B_m\le x^{1/2}$, \eqref{eq:half-shell-env} gives
\begin{align*}
 U_\rho^{1+\alpha}B_m^{-4/3}
 \le{}& C\Bigl(B_m^{\alpha-1/3}
    +x^{(1+h)(1+\alpha)/(3\alpha)} B_m^{(2s-h(1+\alpha))/(3\alpha)}\\
 &\qquad\quad+x^{(\eta/2-1/6)(1+\alpha)/\alpha} B_m^{2s/(3\alpha)}\Bigr)\\
 \le{}& Cx^{1/6}.
\end{align*}
For fixed $\delta$ this covers $\delta\le x\le2\delta$ when $M$ is large.
Indeed \eqref{eq:subscale-loc} and $m\ge\delta m_*$ imply $y_r\to\infty$
uniformly there, so $B_m=3c_\mu x/y_r^3=o(1)$.

For $B_m\ge x^{1/2}$, division of \eqref{eq:half-shell-env} by
$B_m^\alpha$ gives $Z\le C$. Let $E_j$ be the part of the shell
in $[-T_0,0]\times(0,2\delta)$ where $B_m\ge x^{1/2}$ and $Z\ge z_0$.
There $U_\rho\asymp B_m$ and $y_r^3=3c_\mu x/B_m$. Thus
\eqref{eq:half-level-trace} gives, with $V=\widetilde v/y_r$,
\[
 V\le C\left(x^{(\eta-1)/2-1/3}B_m^{1/3}
 +x^{\eta/4-2/3}B_m^{2/3-(1+\alpha)/4}(D_v^\sharp)^{1/4}\right),
\]
since $x^{(1+h)/3}B_m^{-a_*-h/3}+x^{\eta-1/3}B_m^{-2a_*}\le C$.
Put $W=B_m^{1/6}V$. By \eqref{eq:weighted-strain}, \eqref{eq:corner-kinetic}
and $D_v^\sharp\le CM^{-d}\mathscr D$,
\[
 \int_{E_j}(W+D_v^\sharp)\,dx\,d\tilde\tau\le C_{T_0}x_j,\qquad
 \int_{E_j}\widetilde v^2\,dx\,d\tilde\tau\le C_{T_0}x_j^\eta .
\]
Multiplying the bound for $V$ by $U_\rho^{-s}Z^2V$, use
\[
 B_m^{1/3-s}V\le x^{-1/12}W,\qquad
 B_m^{2/3-(1+\alpha)/4-s}V\le B_m^{-1/12}V
 = (3c_\mu x)^{-1/6}W^{1/2}\widetilde v^{1/2},
\]
here we used $\alpha\ge2/3$ and $B_m\ge x^{1/2}$. H\"older's inequality gives
\begin{align*}
 \int_{E_j}x^{-\lambda_1}U_\rho^{-s}Z^2V^2\,dx\,d\tilde\tau
  \le{}& C_{T_0}x_j^{-\lambda_1}\left(
 x_j^{(\eta-1)/2-5/12}x_j+
 x_j^{\eta/4-5/6}x_j^{1/4+1/2+\eta/4}\right)\\
  ={}& C_{T_0}(1+x_j^{1/6})x_j^{(\eta-5/6-a_e)/2}.
\end{align*}
For fixed $\delta$ and all sufficiently large $M$, absorb $S_\delta/2$
in \eqref{eq:corner-action}. Since $\eta>5/6+a_e$ and $x_j=2^{-j}(2\delta)$,
\[
 S_\delta\le C_{T_0}\sum_{j\ge0}x_j^{(\eta-5/6-a_e)/2}
 \le C_{T_0}\delta^{(\eta-5/6-a_e)/2}.
\]

Write $x_B=m_B/m_*=o(1)$ and now take $x_j=2^{-j}x_B$, $j\ge0$.
For $x_B<\delta$, changing variables in \eqref{eq:shape-defs} and using \eqref{eq:corner-kinetic} after splitting at $B_m=x^{1/2}$ gives
\begin{align*}
 \mathcal{T}(v)
 \le{}& C\int_{-T_0}^{0}\!\int_{0}^{x_B}x^{-1}B_m^{(1+h)/3}\widetilde v^{2}\,dx\,d\tilde\tau\\
 \le{}& C\sum_{j\ge0}\int_{-T_0}^{0}\!\int_{x_j/2}^{x_j}x_j^{-1+(1+h)/6}\widetilde v^{2}\,dx\,d\tilde\tau\\
 &\quad+ C\int_{-T_0}^{0}\!\int_{\{0<x\le x_B,\,B_m>x^{1/2}\}}x^{a_e/2}B_m^{h/3-a_*}Z^{s}\,x^{-\lambda_1}U_\rho^{-s}\frac{\widetilde v^{2}}{y_r^{2}}\,dx\,d\tilde\tau\\
 \le{}& C_{T_0}x_B^{\eta-1+(1+h)/6} + C S_\delta
 \le C_{T_0}\bigl(x_B^{\eta-1+(1+h)/6} + \delta^{(\eta-5/6-a_e)/2}\bigr).
\end{align*}
On $B_m>x^{1/2}$, \eqref{eq:half-shell-env} gives $Z\le C$ and
$x^{a_e/2}B_m^{h/3-a_*}\le x^{a_e/2}B_m^{-a_e}\le1$.
Since $\varphi=1$ for $x\le x_B<\delta$, letting $M\to\infty$ and then
$\delta\to0^+$ gives $\mathcal T(v)=o(1)$.

Finally, integrating $r_t\ge-v$ backwards from $t_*$ and using
\eqref{eq:corner-kinetic} gives, for $t\in I_M$ and $0<m\le m_B$,
\[
 \frac{1}{m}\int_0^m r(t,n)\,dn\le 2\ell + C T_0 M^{-d} U_{\mathrm{ac}} x^{(\eta-1)/2}.
\]
Since $|u|=v+u_+$ and $m_*U_{\mathrm{ac}}^2=c_\mu$, \eqref{eq:capped-u-w} and \eqref{eq:corner-kinetic} give
\[
 \frac{1}{m}\int_0^m |u(t,n)|\,dn
 \le \left(\frac{2J(t,m)}{m}\right)^{1/2}+\frac{CM^d}{m}\int_0^m r(t,n)\,dn
 \le C_{T_0}U_{\mathrm{ac}}\bigl(1+x^{(\eta-1)/2}\bigr).
\]
For $m/2\le n\le m$, $n^{-2/3}\le 2^{2/3}m^{-2/3}$. Using $M^d\ell=\sqrt\varepsilon\,U_{\mathrm{ac}}$,
$M^{-a_*}m_*^{1/3}U_{\mathrm{ac}}=c_\mu^{1/3}\sqrt\varepsilon$,
\eqref{eq:capped-u-w}, concavity of $r^h$ and $\omega_M\le C\sqrt\varepsilon$, we obtain
\begin{align*}
 M^{-a_*}\int_{m/2}^m n^{-2/3}(|u|+w_+)(t,n)\,dn
 \le{}& C_{T_0} x^{1/3}\bigl(1+x^{(\eta-1)/2}\bigr)\\
 &\quad +C_{T_0}x^{1/3}\omega_M
        \bigl(1+\varepsilon^{-1/2}x^{(\eta-1)/2}\bigr)^h\\
 \le{}& C_{T_0} x^{\eta/2-1/6}.
\end{align*}
As $W_\sigma/r^2\le CM^{h/3}m^{-2/3}$, summing the shells gives
$M^{-a_\sigma}\mathfrak T\le C_{T_0}x_B^{\eta/2-1/6}$.
For $\mathfrak A$, use $u_+^2\le CM^d r|u|$ and $\mathcal T(v)=o(1)$.
Thus
\begin{equation}\label{eq:corner-TA}
 \sup_{\tau\in I_M}\mathfrak T(\tau)=o(M^{a_\sigma}),\qquad
 \int_{t_*-T_0 M^{-d}}^{t_*}\mathfrak A(\tau)\,d\tau=o(M^{a_\sigma}).
\end{equation}

On the cutoff transition, integrating $u/r\le CM^d$ backwards from
$t_*$ gives $y_r\ge e^{-CT_0}$. Apply \eqref{eq:corner-shell} with
the exponent in \eqref{eq:corner-kinetic}. Since $\sigma=2-h$,
\[
 M^{-a_\sigma-d}W_\sigma P
 \le C U_\rho^\alpha y_r^{\sigma}x^{-\sigma/3}
 \le C_{T_0}\big(x^{a_\sigma}+x^{1-\sigma/3}
                     +x^{(1+\eta)/2-\sigma/3}\big)=o(1).
\]
As $-\chi_m\ge 0$ has unit integral on $[0,m_B]$, this yields
\[
 \int_{t_*-T_0 M^{-d}}^{t_*}\mathfrak B(\tau)\,d\tau=o(M^{a_\sigma}).
\]
By \eqref{eq:subscale-loc}, $\chi=1$ through $r_1$ at $t_*$.
Thus \eqref{eq:corner-TA} and the last bound make \eqref{eq:peak-cost}
tend to zero for every fixed $T_0$, contrary to Lemma~\ref{lem:peak-pressure}.
\end{proof}

\section{Continuation and convergence}\label{sec:cond-restart}
\begin{lemma}\label{lem:upper-to-full}
Assume \eqref{eq:coeff} and $0<h\le1/2+3s$.
Let $[0,T_*)$ be the maximal lifespan of a positive strong solution with data
\eqref{eq:data-ball} or \eqref{eq:data-whole}. If $\rho\le M_0$ on this interval,
then $T_*=\infty$ and \eqref{eq:cond-hyp} holds with $q=4$.
\end{lemma}

\begin{proof}
Since $h>0$, we have $b>-2a/3$. By radial symmetry and the Sobolev embedding
of $H^3$ into $C^{1,1/2}$, $|w_0(r)|\le Cr^{1/2}$ near zero.
Set $\lambda_w=(h-1/2)_+/3\le s$ and $\zeta_0=h-3\lambda_w=\min(h,1/2)>0$.
For $0<m\le m_{\mathrm c}$, let $r_{\mathrm i}=r(0,m)$. Then
\[
 r_{\mathrm{i}}^{-h}|w_0(r_{\mathrm{i}})|\le C m^{-\lambda_w},\qquad
 r(t,m)^{1-h}\le C m^{-\lambda_w}.
\]
Indeed $m\le M_0r^3/3$, $r\le R_+$ and $(h-1)_+\le3\lambda_w$.
Completing the square in \eqref{eq:w-weighted} gives
\[
 \Dt(r^{-h}w)+Kr^{-h}w\le K^2r^{1-h}/(4h).
\]
Integrating with $K\le C$ yields $w_+\le Cr^hm^{-\lambda_w}$.
Since $\lambda_w\le s$ and $1+h-3\lambda_w>0$,
Lemma~\ref{lem:canonical-comparisons}(1) gives $m\ge cr^3$.
Use $h_w=\zeta_0$ in Lemma~\ref{lem:canonical-comparisons}(2) to obtain
\begin{equation}\label{a:Cap.2}
 cr^3\le m(t,r)\le Cr^3,\qquad w_+\le Cr^{\zeta_0},\qquad u_+\le Cr .
\end{equation}
If $\beta>0$, Lemma~\ref{lem:canonical-comparisons}(2) with $\ell_1=3/4$
gives $|u|\le Cr^{3/4}$. Along a fixed particle, $r(\tau,m)\asymp r(t,m)$
by \eqref{a:Cap.2}, so $u^2/r\le Cr^{1/2}$. Integrating \eqref{eq:w-weighted} gives
\begin{equation}\label{a:Cap.3}
 |w(t,r)|\le Cr^{1/2}\left(1+\int_0^t e^{-\int_\tau^t K\,d\tilde\tau}\,d\tau\right).
\end{equation}
Here the initial term is $O(r^{1/2})$ and the term linear in $u$ is $O(r^{3/4})$
since the exponential kernel multiplied by $K(\tau)$ has integral at most one.

If $\beta\le0$, then $h\le2s<1$ and Lemma~\ref{lem:canonical-comparisons}(2)
provides a lower bound for $\min(u,w)$ on $[0,T]\cap[0,T_*)$ for each $T<\infty$.
In both cases integrate $(\rho^{-s})_r=-(s/L)(w-u)$ for $s>0$ or
$(\log\rho)_r=(w-u)/L$ for $s=0$ from a radius with $\rho\ge\bar\rho$
on the ball, or from the material edge in the whole space. This bounds
$\rho^{-1}$ and $|(\log\rho)_r|$ on the core up to any finite $T$, as long
as the solution exists. If $T_*<\infty$, take $T=T_*$. These bounds, together
with \eqref{eq:ext-band} and \eqref{eq:ext-traces} in $\R^3$, give
\eqref{eq:cond-hyp}, contrary to Proposition~\ref{prop:conditional}(1).
Hence $T_*=\infty$.

We now apply Lemma~\ref{lem:annular-conv}. By \eqref{a:Cap.2} and
\eqref{eq:ext-band}, $m(t,r)\asymp r^3$ on the entire domain.
Thus a fixed compact interval of positive mass labels stays in a
fixed annulus. Since $b>-2a/3$ and $\rho\le M_0$,
\eqref{eq:energy-id} gives \eqref{eq:ann-diss-gen} and
\[
 H(m)=\int_0^\infty u(\tau,r(\tau,m))^2\,d\tau\in L^1(dm)
\]
on each such interval, including the wall. Integrate
\eqref{eq:w-weighted} at fixed mass. The term quadratic in $u$
is bounded by $CH(m)$. The linear term is at most $C\sqrt{H(m)}$
by Cauchy--Schwarz, since $K$ is bounded and
$\int_0^t K(\tau)e^{-\int_\tau^t K(\sigma)\,d\sigma}\,d\tau
=1-e^{-\int_0^t K(\sigma)\,d\sigma}\le1$, where $K(\tau)=K(\rho(\tau,m))$.
Hence $|w(t,r(t,m))|\le C(1+H(m))$ for almost every such label.
On a fixed annulus $J$ the corresponding labels lie in a compact
interval away from zero. For $r<y$ in $J$, use
$(\rho^\alpha)_m=\alpha(w-u)/(Lr^2)$ and the kinetic energy to get
\[
 |\rho^\alpha(t,y)-\rho^\alpha(t,r)|
 \le C_J\left(|y-r|^{1/2}
       +\int_{m(t,r)}^{m(t,y)}(1+H(n))\,dn\right).
\]
Since $m(t,y)-m(t,r)\le C_J|y-r|$, absolute continuity of the
integral gives spatial equicontinuity. Lemma~\ref{lem:annular-conv}
therefore gives $\rho\to\bar\rho$ uniformly on $J$. In particular,
for every $0<r_1<R_-$ we have $\rho\ge\bar\rho/2$ on
$[r_1,R_{\mathrm c}(t)]$ for $t\ge T(r_1)$.

For $\beta>0$ we now integrate
$(L\rho^\alpha/\alpha)_r=\rho(w-u)\le C(r^{\zeta_0}+r^{3/4})$
inwards from a sufficiently small fixed $r_1$. This gives a uniform
positive lower bound, using compact-time positivity before $T(r_1)$.
Then $K\ge c>0$ bounds the time integral in \eqref{a:Cap.3}, proving
\eqref{eq:cond-hyp} by \eqref{eq:ext-traces}.

Suppose henceforth that $\beta\le0$.
Put $v=u_-$, $\psi(r)=e^{\zeta r}$
and $k=r\psi'/\psi=\zeta r$. Since $b>-2a/3$, take $\zeta>0$ small
so that $\mathfrak D(2,k,\beta)$ is uniformly positive for $0\le r\le R_+$.
At fixed mass $m$ set
\[
 J(t,m)=\frac{1}{2}\int_0^m\psi v^2\,dn,\qquad
 A=L\rho^{1+\alpha}r^4,\qquad \tilde b_m=(4b-Lk)\rho^\alpha r .
\]
Test \eqref{eq:radial-sys}$_2$ by $-\psi v y^2$ on $0<y<r(t,m)$.
As $v=0$ on $\{u=0\}$ and $v_y=-\mathbf{1}_{\{u<0\}}u_y$ a.e., no interface term arises. The weight contributes $(\Dt\psi)v^2/2=-\psi'v^3/2$.
The viscous flux vanishes at zero since $v=O_t(r)$. At $r(t,m)$, $J_m=\psi v^2/2$ gives
$L\rho^\alpha r^2\psi((v^2)_r/2+2\beta v^2/r)=A J_{mm}+\tilde b_m J_m$.
Using the pointwise quadratic form in Lemma~\ref{lem:radial-stress-coercivity}
with $z=r\psi'/\psi=k(r)$, we get
\begin{align*}
 \MoveEqLeft[2](\partial_t-A\partial_{mm}-\tilde b_m\partial_m)J+
 c\int_0^r\rho^\alpha(y^2v_y^2+v^2)\,dy\\
 \le{}& \psi P r^2v-\int_0^r P(\psi y^2v)_y\,dy\\
 \le{}& \frac{1}{2}|\tilde b_m|J_m+C|\tilde b_m|
 +\frac{c}{2}\int_0^r\rho^\alpha(y^2v_y^2+v^2)\,dy
 +C\int_0^r \rho^{2\gamma-\alpha}y^2\,dy .
\end{align*}
Indeed $|\tilde b_m|\ge L\zeta\rho^\alpha r^2$ as $b\le0$, and
$2\gamma-\alpha\ge1$, so the last integral is at most $Cm$.
Since $r\le R_+$, $\psi\le C$ and $\rho\le M_0$, we have
$J\le C\int_0^r\rho^\alpha v^2\,dy$. Thus
\[
 (\partial_t-A\partial_{mm}-\frac{1}{2} \tilde b_m\partial_m+c_1)J
 \le C(m+|\tilde b_m|).
\]
Since $\tilde b_m<0$, a large multiple of $m$ is a supersolution independent of $T$.
It dominates $J$ initially and at $m_{\mathrm c}$ by the initial velocity bound and \eqref{eq:energy-id}.
For fixed $T$, $J=O_T(m^{5/3})$ at zero by \eqref{a:Cap.2} and $u=O_T(r)$, so comparison on $[0,T]\times[\epsilon,m_{\mathrm c}]$
followed by $\epsilon\downarrow0$ gives $J\le Cm$.

By Cauchy--Schwarz and \eqref{a:Cap.2},
\[
 \int_{r/2}^r\rho v\,dy\le Cr^{-2}m^{1/2}J^{1/2}\le Cr.
\]
Summing over dyadic radii and using $(L\rho^\alpha/\alpha)_r\le\rho(w_++v)$ gives
\[
 \rho(t,r_1)^\alpha-\rho(t,r)^\alpha\le C(r_1+r_1^{1+\zeta_0})
 \qquad(0\le r\le r_1<R_-).
\]
Choose $r_1$ so that the right side is less than $(\bar\rho/2)^\alpha/2$.
The annular bound for $t\ge T(r_1)$ and positivity on $[0,T(r_1)]$ now give
a uniform positive lower bound.

Fix a label and set $r_*=m^{1/3}\asymp r(t,m)$. On $[r/2,r]$, $J\le Cm$ and \eqref{eq:energy-id} give
\[
 \int_{r/2}^r v^2\,dy\le Cr_*,\qquad
 \int_{r/2}^r v_y^2\,dy\le Cr_*^{-2}\mathscr D(t),\qquad
 v(t,r)^2\le C(1+r_*^{-1/2}\mathscr D(t)^{1/2}),
\]
where the last inequality follows by integrating $(v^2)_y$ from a point
below the average. On any interval $I$ of length at most one, along this particle,
\begin{equation}\label{eq:cap-v-unit}
\begin{aligned}
 \int_{\inf I}^{\sup I} v\,d\tau
 ={}&\int_{\inf I}^{\sup I} u_+\,d\tau-[r]_{\inf I}^{\sup I}\le Cr_*,\\
 \int_{\inf I}^{\sup I} \frac{v^2}{r}\,d\tau
 \le{}& Cr_*^{-1}\left(\int_{\inf I}^{\sup I} v\,d\tau\right)^{2/3}
                \left(\int_{\inf I}^{\sup I} v^4\,d\tau\right)^{1/3}
 \le Cr_*^{-1/3}(1+r_*^{-1})^{1/3}\le Cr_*^{-2/3}.
\end{aligned}
\end{equation}
Since $K\ge c>0$, \eqref{eq:w-weighted}, $u_+\le Cr$ and
\eqref{eq:cap-v-unit} on successive unit intervals give
\[
 w(t,r)\ge-Cr^{1/2}-Cr_*^{-2/3}\sum_{j=0}^\infty e^{-cj}
 \ge-Cr^{-2/3}.
\]
Take $f=-A_0r^{-2/3}$ in \eqref{eq:contact-res}. For $A_0$ large we have $w-f\ge0$ and
$\alpha(f_r+2\beta f/r)\ge K$ throughout the core, whereas
$ff_r<0$ and $\mathscr L f>0$. The initial and edge bounds therefore
give $u\ge f$ by comparison. Hence $|(\log\rho)_r|\le Cr^{-2/3}$ on the core.
Since $r^2(r^{-2/3})^4=r^{-2/3}$ is integrable at zero, this and \eqref{eq:ext-traces} give
\eqref{eq:cond-hyp} with $q=4$.
\end{proof}

\begin{proof}[Proof of Theorem~\ref{thm:strong}]
Let $[0,T_*)$ be the maximal lifespan from Proposition~\ref{prop:local}.
By \eqref{eq:h-threshold}, $h\le1/2+3s\le3/2$.
\begin{enumerate}[label=(\roman*),leftmargin=2em]
\item For $h\le0$, Propositions~\ref{prop:below-bd}, \ref{prop:bd-line}
and~\ref{prop:linear-stokes} give \eqref{eq:cond-hyp} in their respective ranges.
\item For $0<h\le1/2$, $r^{-h}w_0$ is bounded at zero.
Proposition~\ref{prop:small-five} bounds $\rho$ from above if $\alpha\ge3/4$ or
$h\ge1/4$, and Proposition~\ref{prop:corner-bound} covers \eqref{eq:stokes-corner}.
\item For $1/2<h\le1/2+3s$, we have $1<H=2h\le1+6s\le3$.
If $\alpha>2/3$, apply Proposition~\ref{prop:weighted-closure} and
\eqref{eq:Y-density-cap}. If $\alpha=2/3$, apply Proposition~\ref{prop:iso-weight},
including $h=3/2$. In $\R^3$ use also \eqref{eq:ext-band}.
\end{enumerate}
In (ii) and (iii), Lemma~\ref{lem:upper-to-full} gives \eqref{eq:cond-hyp}
even at $b=b_{\mathrm c}(\alpha)$.
Proposition~\ref{prop:conditional} gives global existence and \eqref{eq:strong-conclusion},
and Lemma~\ref{lem:positive-time} gives classical regularity for $t>0$.
\end{proof}

\section{Finite-time central cavitation}\label{sec:rough-cavity}

To prove Theorem~\ref{thm:cav-h3} for $\gamma\ge1$, we prescribe the density
in mass coordinates. Its logarithmic slope determines an upper barrier for the
velocity. A lower barrier forces the density at the centre to vanish in finite time.

\subsection{Exponents and reference profiles}\label{sec:ref-profile}
In the notation of \eqref{eq:coefficients}, set $p=2\beta$ and $\ell=1+p$.
Since $b>b_{\mathrm c}(\alpha)$,
\[
 h=p+s(2-p)>\frac{1}{2}+3s,\qquad
 \frac{3}{2}<1+h-3s=\alpha\ell\le\ell<3.
\]
Thus $A$ in \eqref{eq:cavity-powers} equals $1+\alpha\ell/3$ and
satisfies $3/2<A<\min(2,\alpha\ell)$. Set $\lambda_0=s+A/k$.
Then $0<\lambda_0<1$ and
\begin{equation}\label{eq:cavity-balances}
 1+h-3\lambda_0=A,\qquad k\lambda_0=A+ks,\qquad
 \lambda_0(k+3)=1+h+ks .
\end{equation}
Unless indicated by a subscript or by regularity on compact time intervals,
the constants in $\asymp$ are independent of the initial scale $\epsilon$.

\begin{lemma}\label{lem:periodic-slopes}
There exist positive smooth periodic functions $S_*,Q_*$ of $z=\log r$ with a common period, of respective means $\ell-A$ and $k$, such that
\begin{equation}\label{eq:periodic-slopes}
 S_*'+(S_*-\ell)(S_*+2-p)+\alpha Q_*S_*
 \le -\frac{1}{2}\ell(2-p).
\end{equation}
\end{lemma}
\begin{proof}
Put $d_*=\ell-A>0$. For $0<\tau<1$ and $\omega>0$ take
\[
 S_*(z)=d_*(1+\tau\cos(\omega z)),\qquad
 Q_*(z)=\frac{k\sqrt{1-\tau^2}}{1+\tau\cos(\omega z)} .
\]
The means are $d_*$ and $k$, since
\[
 \frac{1}{2\pi}\int_0^{2\pi}\frac{dy}{1+\tau\cos y}
 =\frac{1}{\sqrt{1-\tau^2}} .
\]
Also $0<S_*<2d_*<2\ell-3$, so
\[
 (\ell-S_*)(S_*+2-p)=\ell(2-p)+S_*(2\ell-3-S_*)\ge\ell(2-p).
\]
Choose $\tau$ close enough to one and then $\omega$ small enough that
$\alpha k d_*\sqrt{1-\tau^2}+d_*\omega\le\ell(2-p)/2$. This proves \eqref{eq:periodic-slopes}.
\end{proof}

With $S_*,Q_*$ from Lemma~\ref{lem:periodic-slopes}, solve
\[
 r(\log\rho_{\mathrm p})'=Q_*(\log r),\qquad r(\log V_{\mathrm p})'=S_*(\log r),
 \qquad \rho_{\mathrm p}(1)=V_{\mathrm p}(1)=1.
\]
The mean slopes give $\rho_{\mathrm p}\asymp r^k$ and
$V_{\mathrm p}\asymp r^{\ell-A}$. Set
\begin{equation}\label{eq:periodic-trace}
\begin{aligned}
 m_{\mathrm{p}}(r)={}&\int_0^r\rho_{\mathrm{p}}(y)y^2\,dy\asymp r^{k+3},\\
 j(m_{\mathrm{p}}(r))={}&L m_{\mathrm{p}}(r)^{\lambda_0}r^{-1-h}\rho_{\mathrm{p}}(r)^{-s}Q_*(\log r).
\end{aligned}
\end{equation}
For a common period $T_{\mathrm p}$, the change $r\mapsto e^{T_{\mathrm p}}r$
multiplies $\rho_{\mathrm p}$ by $e^{kT_{\mathrm p}}$ and $m_{\mathrm p}$ by
$e^{(k+3)T_{\mathrm p}}$. By \eqref{eq:cavity-balances} the factors in $j$
cancel. Thus $j$ is positive and periodic in $\log m$, bounded away from zero,
with bounded derivatives in $\log m$.

\subsection{Compatible initial data}\label{sec:cavity-data}
\begin{lemma}\label{lem:cavity-data}
For $0<\epsilon<1$ there is a positive continuous radial density
$\rho_{\mathrm{in}}$, smooth for $r>0$, with $\rho_{\mathrm{in}}(0)=\epsilon^k$.
Writing $m_{\mathrm{in}}$ for its mass as in \eqref{eq:defs-basic}, we have
\begin{equation}\label{eq:inner-trace}
 L m_{\mathrm{in}}^{\lambda_0}r^{-h}\rho_{\mathrm{in}}^{-s}(\log\rho_{\mathrm{in}})_r=j(m_{\mathrm{in}}).
\end{equation}
It satisfies $\rho_{\mathrm{in}}\asymp(\epsilon+r)^k$, with uniform first derivative bounds on each fixed compact interval of positive radii. For fixed $\epsilon$,
\begin{equation}\label{eq:cavity-near-origin}
 \rho_{\mathrm{in}}(r)-\epsilon^k\asymp_\epsilon r^A,\qquad
 |\partial_r^i\rho_{\mathrm{in}}(r)|\le C_\epsilon r^{A-i}
 \quad(1\le i\le3)
\end{equation}
near zero.
\end{lemma}

\begin{proof}
Use the mass $m$ as independent variable and write $f=\rho_{\mathrm{in}}^\alpha$. For positive $f$ define
\[
 R_f(m)^3=3\int_0^m f(n)^{-1/\alpha}\,dn,\qquad
 (\mathcal T f)(m)=\epsilon^{\alpha k}
  +\frac{\alpha}{L}\int_0^m j(n)n^{-\lambda_0}R_f(n)^{h-2}\,dn .
\]
Let $\eta=(2-h)/(3\alpha)<1$ and
$f_0(m)=(\epsilon^{k+3}+m)^{A/\ell}$. On positive continuous $f$ on $[0,\infty)$
with $\log(f/f_0)$ bounded, set $d(f,g)=\|\log(f/g)\|_{L^\infty(0,\infty)}$.
This metric is complete since $f\mapsto\log(f/f_0)$ is an isometry onto
$C_b([0,\infty))$. Since $A/(\alpha\ell)=k/(k+3)<1$,
\[
 R_{f_0}\asymp m^{1/3}f_0^{-1/(3\alpha)} .
\]
By $1-\eta=\ell/3$,
\[
 \mathcal T f_0\asymp\epsilon^{\alpha k}
  +\int_0^m n^{A/3-1}f_0(n)^\eta\,dn
 \asymp\epsilon^{\alpha k}+m^{A/3}f_0(m)^\eta\asymp f_0(m).
\]
For the lower bound restrict the integral to $[m/2,m]$. For any $f,g$ in this space,
\[
 \left\|\log(R_f/R_g)\right\|_{L^\infty(0,\infty)}\le\frac{d(f,g)}{3\alpha},\qquad
 d(\mathcal T f,\mathcal T g)\le\eta d(f,g).
\]
Indeed the ratio of the integrands for $\mathcal T f$ and $\mathcal T g$
lies between $e^{-\eta d(f,g)}$ and $e^{\eta d(f,g)}$. Adding $\epsilon^{\alpha k}$
preserves these bounds. Hence $\mathcal T$ is a contraction of this space into itself.
Its fixed point satisfies $d(f,f_0)\le d(\mathcal T f_0,f_0)/(1-\eta)$ uniformly in $\epsilon$.

Since $R_f$ increases from zero to infinity, we may set
$\rho_{\mathrm{in}}(R_f(m))=f(m)^{1/\alpha}$. Differentiation yields
$R_f=m_{\mathrm{in}}^{-1}$ and \eqref{eq:inner-trace}.
Splitting at $m=\epsilon^{k+3}$ gives $\rho_{\mathrm{in}}\asymp(\epsilon+r)^k$.
Now \eqref{eq:inner-trace} bounds the derivative on compact subintervals of $(0,\infty)$.

For fixed $\epsilon$, $m_{\mathrm{in}}\asymp_\epsilon r^3$ near zero, so
\eqref{eq:inner-trace} gives $\rho_{\mathrm{in}}'\asymp_\epsilon r^{A-1}$.
Both $r\partial_r\log m_{\mathrm{in}}=r^3\rho_{\mathrm{in}}/m_{\mathrm{in}}$
and its first logarithmic derivative are bounded. Since the first two derivatives
of $j$ in $\log m$ are bounded, applying $r\partial_r$ twice to
\[
 r\rho_{\mathrm{in}}'=L^{-1}r^A \rho_{\mathrm{in}}^{1+s}
       (m_{\mathrm{in}}/r^3)^{-\lambda_0}j(m_{\mathrm{in}})
\]
gives \eqref{eq:cavity-near-origin} by induction.
\end{proof}
Fix $0<r_I<1/4$, with $2r_I<R$ on the ball. Take a smooth radial cutoff
$0\le\chi\le1$ equal to one on $[0,r_I]$ and zero on $[2r_I,\infty)$.
For $0<\epsilon<r_I$ and $0<\delta<1/8$, use Lemma~\ref{lem:cavity-data} to set
\begin{equation}\label{eq:rough-data}
 \rho_0(r)=\chi(r)\rho_{\mathrm{in}}(r)+
 (1-\chi(r))\rho_{\mathrm{out}},\qquad
 \mathbf{U}_0(\mathbf{x})=\chi(r)\mathbf{x}(\epsilon^\ell+r^\ell)^{-\delta/\ell}.
\end{equation}
On $\R^3$ take $\rho_{\mathrm{out}}=\bar\rho$. On the ball prescribe the mean by setting
\[
 \rho_{\mathrm{out}}=
 \frac{\bar\rho |B_R|-\int_{B_R}\chi\rho_{\mathrm{in}}\,d\mathbf{x}}{\int_{B_R}(1-\chi)\,d\mathbf{x}}
 =\frac{\bar\rho |B_R|+O(r_I^{k+3})}{|B_R|+O(r_I^3)}
 \in [\bar\rho/2,2\bar\rho]
\]
for fixed small $r_I$.
For fixed $\epsilon>0$ and $0<r<r_I$,
\[
 |\nabla^j(\rho_0-\epsilon^k)|\le C_\epsilon r^{A-j},\qquad
 |\nabla^j(\mathbf{U}_0-\epsilon^{-\delta}\mathbf{x})|
                       \le C_\epsilon r^{1+\ell-j},\quad 0\le j\le3 .
\]
This follows from \eqref{eq:cavity-near-origin} and the Cartesian chain rule.
After subtracting the constant and linear parts, we integrate by parts up to
three times outside $B_\eta$. The boundary terms at $r=\eta$ are $O_\epsilon(\eta^A)$. The worst squared derivative contributes $O_\epsilon(r^{2A-4})\,dr$,
integrable since $A>3/2$. As $\rho_0$ is constant and $\mathbf{U}_0=0$ near the wall or
infinity, \eqref{eq:data-ball} or \eqref{eq:data-whole} holds, including compatibility
on the ball. The density increment at zero has order $r^A$.

The energy and upper density bounds are uniform in $\epsilon$, as are the positive
lower density and first derivative bounds off any fixed neighbourhood of zero.
The $H^3$ norms need not be uniform. Proposition~\ref{prop:local} applies to each pair.

\subsection{Control of the density in the interior}\label{sec:cavity-shape}
Use $m,w$ from \eqref{eq:defs-basic} and $k$ from \eqref{eq:cavity-powers}.
Write $d(t)=\rho(t,0)^{1/k}$ and set
\[
 J=m^{\lambda_0}r^{-h}w,\qquad J_u=m^{\lambda_0}r^{-h}u,\qquad
 Q=r(\log\rho)_r,\qquad H_j(x)=\frac{x^j}{1+x^j}.
\]
Radial symmetry and \eqref{eq:w-weighted} give
\begin{equation}\label{eq:rough-trace}
 d'=-\frac{3}{k}d\,u_r(t,0),\qquad
 \Dt J=-K(J-J_u)-h m^{\lambda_0}r^{-h-1}u^2 .
\end{equation}
On $0<r\le r_I$, \eqref{eq:inner-trace} gives
\[
 (J-J_u)(0,r)=j(m(0,r)),\qquad
 0\le J_u(0,r)\le C r^{2-A}(\epsilon+r)^{A+ks-\delta}.
\]
For $0<r\le r_b<r_I/2$, assume provisionally that
\begin{equation}\label{eq:rough-bootstrap}
 \left|\frac{J}{j(m)}-1\right|\le\vartheta,\qquad
 \frac{b_0}{2}r(d^\ell+r^\ell)^{-\delta/\ell}\le u
                 \le C_U r(d+r)^{-A},\qquad b_0=1/64 .
\end{equation}
For fixed $0<\vartheta\le1/4$ and $0<C_U\le1$, the inequalities are strict
initially when $r_b$ is small and $\epsilon<r_b/4$, since $d(0)=\epsilon$.

At zero we divide the velocity bounds by $r$ before taking limits.
On compact existence intervals, $u=O_T(r)$ and $m\asymp_T r^3$, so
$J_u,J_u u/r=O_T(r^{2-A})$. Since $j(m)$ is constant along particles and
bounded away from zero, integration of \eqref{eq:rough-trace} gives
\[
 \lim_{r\to0^+}\frac{J(t,r)}{j(m(t,r))}
   =\exp\left(-\int_0^t K(d(\tau)^k)\,d\tau\right).
\]
The convergence is uniform on compact time intervals since the Lipschitz
bound on $\mathbf{U}$ keeps each backward radius $O_T(r)$.
Under \eqref{eq:rough-bootstrap}, $d$ decreases and backward paths stay in the interior.
At fixed time, \eqref{eq:defs-basic} gives
\begin{equation}\label{eq:mass-cavity-slope}
 \partial_m\rho^\alpha=\frac{\alpha}{L}m^{-\lambda_0}r^{h-2}(J-J_u),
 \qquad \partial_m r=\frac{1}{\rho r^2}.
\end{equation}
Put $M_r=\max_{0\le y\le r}\rho(t,y)$. For $0<y\le r$,
$m(t,y)\le M_r y^3/3$ and $h<2$. Since $J-J_u\le C$, integration
up to a point of maximum gives, by \eqref{eq:cavity-balances},
\[
 M_r^\alpha-d^{k\alpha}
 \le C M_r^{(2-h)/3}\int_0^{m(t,r)} n^{A/3-1}\,dn
 \le C M_r^{1-\lambda_0}r^A .
\]
As $\alpha+\lambda_0-1=A/k>0$, we obtain $M_r\le C(d^k+r^k)$
and $m\le Cr^3(d+r)^k$. Thus
\begin{equation}\label{eq:rough-Ju}
 0\le J_u\le C C_U r^{2-A}(d+r)^{ks}\le C C_U r^{2-A}.
\end{equation}
Choose $C_U$ small relative to $\vartheta$. Then $|(J-J_u)/j(m)-1|\le2\vartheta$,
so $\rho_r>0$ and $m\le \rho r^3/3$. Hence
$(\rho^{A/k})_r=(A/(kL))\rho^{\lambda_0}(w-u)\ge c r^{A-1}$.
Integrating from zero, bounding the mass from below on $[r/2,r]$ and using
$Q=L^{-1}r^{1+h}\rho^s m^{-\lambda_0}(J-J_u)$ give
\begin{equation}\label{eq:rough-shape}
 \rho\asymp(d+r)^k,\qquad m\asymp r^3(d+r)^k,\qquad
 c_Q H_A(r/d)\le Q\le C_Q H_A(r/d).
\end{equation}
The constants here depend only on the fixed exponents and $j$, uniformly for
$\vartheta\le1/4$ and the small parameters in the data and comparisons.

Along an outgoing trajectory $y=r(\tau,m)$ we have $(u/y)\,d\tau=dy/y$. By \eqref{eq:rough-Ju},
\[
 \int_0^t J_u\frac{u}{y}\,d\tau
 \le C C_U\int_0^{r(t,m)}y^{1-A}\,dy
 \le C C_U r_b^{2-A}.
\]
The integral is finite since $A<2$. For every $\gamma\ge1$,
$\gamma-\alpha\ge0$, so \eqref{eq:rough-shape} bounds $K$.
By \eqref{eq:rough-trace} and the initial estimate for $J_u$,
\begin{equation}\label{eq:rough-close}
 \left|\frac{J(t,r)}{j(m(t,r))}-1\right|
 \le C\bigl(t+C_U r_b^{2-A}+r_b^{2+ks-\delta}\bigr).
\end{equation}

\begin{lemma}\label{lem:cavity-match}
Under \eqref{eq:rough-bootstrap}, with $C_U$ chosen as above, there are $c,C>0$ independent of $\vartheta,\epsilon,r_b$ such that
\begin{equation}\label{eq:cavity-match}
 |Q(t,r)-Q_*(\log r)|\le C\bigl((r/d)^{-c}+\vartheta\bigr),
 \qquad d\le r\le r_b .
\end{equation}
\end{lemma}
\begin{proof}
Fix $t$. At the same mass $m$ write $r=r(t,m)$ and $r_{\mathrm{p}}=m_{\mathrm{p}}^{-1}(m)$. Put
\[
 X=\log\frac{\rho(t,r)^\alpha}{\rho_{\mathrm{p}}(r_{\mathrm{p}})^\alpha},
 \qquad Y=\frac{3}{2}\log\frac{r}{r_{\mathrm{p}}} .
\]
By \eqref{eq:rough-shape} and \eqref{eq:periodic-trace}, both are bounded for
$d\le r\le r_b$. A dot denotes $d/d\log m$. By
\eqref{eq:mass-cavity-slope} and its counterpart for the reference profile,
\[
 \dot X=a_1\left(\frac{J-J_u}{j(m)}
       e^{-X-2(2-h)Y/3}-1\right),\qquad
 \dot Y=a_2\left(e^{-X/\alpha-2Y}-1\right),
\]
where $a_1=\alpha Q_*(\log r_{\mathrm p})m/(\rho_{\mathrm p}r_{\mathrm p}^3)$
and $a_2=3m/(2\rho_{\mathrm p}r_{\mathrm p}^3)$ are bounded above and away from zero.
For $Z=\max(|X|,|Y|)$ we have
\[
 \begin{aligned}
 \operatorname{sgn}(X)\bigl(X+2(2-h)Y/3\bigr)\ge{}&\frac{2h-1}{3}Z && (|X|=Z),\\
 \operatorname{sgn}(Y)\bigl(X/\alpha+2Y\bigr)\ge{}&(2-1/\alpha)Z && (|Y|=Z).
 \end{aligned}
\]
Both coefficients are positive. Since $X,Y$ are bounded and
$|(J-J_u)/j-1|\le2\vartheta$, the mean value theorem gives
$\dot Z\le-cZ+C\vartheta$ almost everywhere by differentiating
a component attaining the maximum.
Integrating from $m(t,d)$ and using $m(t,r)/m(t,d)\ge c(r/d)^{k+3}$ gives
$Z\le C((r/d)^{-c}+\vartheta)$ after decreasing $c$. Moreover,
\[
 \frac{Q(t,r)}{Q_*(\log r_{\mathrm{p}})}
 =\frac{J-J_u}{j(m)}\exp\left(\frac{sX}{\alpha}+\frac{2(1+h)}{3}Y\right).
\]
Since $Q_*'$ is bounded and $\log(r/r_{\mathrm{p}})=2Y/3$, we obtain \eqref{eq:cavity-match}.
\end{proof}

\subsection{Exterior bounds and velocity comparison}
Set $r_a=r_b/4$. For $r\ge r_a$ also suppose provisionally that
$c_a\le\rho\le M$ and $|u|\le N_a$. For fixed $r_b$ choose
$c_a$ below one quarter of the common initial lower bound there and $M$ above four times
the common initial maximum. Take
\[
 N_a>4\left(1+\sup_{0<\epsilon<r_I}\|u_0\|_{L^\infty}+C_U r_a^{1-A}\right).
\]
These choices are independent of $\epsilon$. By \eqref{eq:rough-bootstrap} and
\eqref{eq:rough-shape}, $\rho$, $\rho^{-1}$ and $u$ are bounded on $r\ge r_a/2$.
For a common short time, backward trajectories from $r\ge r_a$ remain in this region.
Integrating \eqref{eq:w-transport} from the bounded initial $w$ there bounds
$w$ and $(\log\rho)_r$ on $r\ge r_a$.

On $r\ge r_a$, \eqref{eq:u-expanded} has the form
$u_t-\nu u_{rr}=B_1u_r+B_0$ with
$\nu+\nu^{-1}+|B_1|+|B_0|\le C_b$. By comparison with
$\pm(N_a/3+(1+C_b)t)$, using the inner bound at $r_a$,
we obtain $|u|\le N_a/2$ for a common short time. On $\R^3$ the
limit at infinity is uniform on each compact existence interval
by continuity into $H^3$.

Together with \eqref{eq:rough-bootstrap} and \eqref{eq:rough-shape}, these
estimates bound $\rho_r$ and $\rho u$ on the entire domain. In the interior,
\[
 |\rho_r|\le Cr^{A-1}(d+r)^{k-A},\qquad
 |\rho u|\le Cr(d+r)^{k-A}.
\]
Both bounds are uniform since $k>A>1$. Average $\rho$ with respect to $y^2\,dy$
over $[a_1,a_2]$ of length $\eta$ starting at $r$, or ending there near the wall.
The spatial error is at most $C\eta$ at either time. By \eqref{eq:radial-sys}$_1$,
\[
 \left|\int_{a_1}^{a_2}(\rho(t,y)-\rho(t',y))y^2\,dy\right|
 =\left|\int_{t'}^t [\rho u y^2]_{a_1}^{a_2}\,d\tau\right|
 \le C|t-t'|a_2^2 .
\]
Since $(a_2^3-a_1^3)/3\ge\eta a_2^2/3$, choosing $\eta=|t-t'|^{1/2}$ gives
\begin{equation}\label{eq:cavity-modulus}
 \sup_{0\le r<R_\Omega}|\rho(t,r)-\rho(t',r)|
       \le C|t-t'|^{1/2}
\end{equation}
for small $|t-t'|$. Taking $t'=0$ gives $2c_a\le\rho\le M/2$ for
$r\ge r_a$ on a common short interval.
On $[3r_b/4,5r_b/4]$ compare with
\[
 \frac{1}{8} r_b^{1-\delta}-C_1(r-r_b)^2-C_2t,\qquad
 3r_b^{1-\delta}+C_1(r-r_b)^2+C_2t .
\]
The initial bounds follow from \eqref{eq:rough-data}. First choose
$C_1$ to enclose the lateral traces and then $C_2$ to dominate the
linear operator with the bounded coefficients just obtained. We find
a time $t_b>0$ independent of $\epsilon$ such that
\begin{equation}\label{eq:rough-wall}
 \frac{1}{16}r_b^{1-\delta}\le u(t,r_b)\le 4r_b^{1-\delta}
\end{equation}
up to $t_b$ on the provisional interval.

\emph{Velocity comparison.}
Substituting $V=r^pu$ in \eqref{eq:u-expanded} gives
\begin{equation}\label{eq:rough-V}
 V_t+\frac{V}{r^p}V_r-\frac{p V^2}{r^\ell}
 =\nu\mathcal L_\rho V-\nu K r^{p-1}Q,\qquad
 \mathcal L_\rho=\partial_{rr}
 +\frac{2-2p+\alpha Q}{r}\partial_r-\frac{(2-p)\ell}{r^2}.
\end{equation}
For a positive trial $\Phi$ let $S=r\Phi_r/\Phi$. Its residual in \eqref{eq:rough-V} is
\[
 \mathcal R[\Phi]=\Phi_t+(S-p)\frac{\Phi^2}{r^\ell}
        -\frac{\nu\Phi}{r^2}\mathcal F[S]+\nu K r^{p-1}Q,\quad
 \mathcal F[S]=rS_r+(S-\ell)(S+2-p)+\alpha QS.
\]
Below $x=r/d$, and $H_j$ is evaluated at $x$.

\emph{Lower barrier.}
For $\Phi_-=b_0 r^\ell(d^\ell+r^\ell)^{-\delta/\ell}$ we have
$S=\ell-\delta H_\ell$ and $rS_r=-\delta\ell H_\ell(1-H_\ell)$.
Since $H_\ell\le2H_A$ and $\ell<3$,
\[
 \mathcal F[S]\ge\alpha c_Q(\ell-\delta)H_A-6\delta H_\ell
                 \ge c_-H_A
\]
for small fixed $\delta>0$. At zero the upper bound in
\eqref{eq:rough-bootstrap} gives $-d'/d\le(3/k)C_Ud^{-A}$.
Since $A<2$, $A<\ell$ and $x=r/d$,
\[
 \frac{r^2}{H_A}=r^2+d^Ar^{2-A}\le 2(d+r)^2,\qquad
 |(\log\Phi_-)_t|\le\frac{C\delta C_U d^{-A}}{1+x^\ell}
 \le C\delta C_U(d+r)^{-A}.
\]
Using $\nu\asymp(d+r)^{-ks}$, $Q\le C H_A$ and boundedness of $K$ gives
\[
 \frac{r^2\mathcal R[\Phi_-]}{\nu\Phi_- H_A}
 \le -c_-+C(\delta C_U+b_0)(d+r)^{2+ks-A}
           +C b_0^{-1}(d+r)^\delta .
\]
Thus $\mathcal R[\Phi_-]<0$ for small $C_U$ and $r_b$.
The initial and lateral inequalities follow from
\eqref{eq:rough-data} and \eqref{eq:rough-wall}.

\emph{Upper barrier.}
Let $G=Bx^A/(1+Bx^A)$ with $B\ge1$ and set $S_0=\ell(1-G)$. As $r(S_0)_r=-\ell A G(1-G)$ and $H_A(1-G)\le G/B$, \eqref{eq:rough-shape} gives
\[
 \mathcal F[S_0]\le-\ell(2-p)G+\alpha\ell C_QG/B
                  \le-\frac{1}{2}\ell(2-p)G
\]
for large fixed $B$. By \eqref{eq:periodic-slopes} and Lemma~\ref{lem:cavity-match},
we can choose $\vartheta$ small and then $x_1>1$ large so that
\[
 \mathcal F[S_*(\log r)]\le-\frac{1}{4}\ell(2-p)
 \qquad(x\ge x_1).
\]
Choose a smooth nondecreasing $\theta$ equal to zero for $x\le x_1$ and
to one for $x\ge x_2$. By taking a cutoff in $\log x$ and increasing $x_2/x_1$
we can make $x\theta'(x)$ arbitrarily small. Set
\[
 S=(1-\theta)S_0+\theta S_*(\log r).
\]
Convexity of the quadratic part of $\mathcal F$ gives, for some $c>0$,
\[
 \mathcal F[S]\le(1-\theta)\mathcal F[S_0]
 +\theta\mathcal F[S_*(\log r)]+x\theta'(S_*(\log r)-S_0)\le-cG ,
\]
since $G\ge1/2$ on the transition interval.

Require $x_2\epsilon<r_b/2$ and put
\[
 \Phi_+(t,r)=a_+V_{\mathrm{p}}(r_b)
             \exp\left(-\int_r^{r_b}S(t,y)\,\frac{dy}{y}\right).
\]
For $x\ge x_2$ we have $\Phi_+=a_+ V_{\mathrm p}(r)$.
For $1\le x\le x_2$, boundedness of $S$ gives $\Phi_+\asymp a_+d^{\ell-A}$.
For $x\le1$, integration of $S_0$ gives
$\Phi_+(t,r)/\Phi_+(t,d)=(G(x)/G(1))^{\ell/A}$. Thus
\begin{equation}\label{eq:cavity-upper}
 c_+ a_+ r^\ell(d+r)^{-A}\le\Phi_+\le C_+ a_+ r^\ell(d+r)^{-A}.
\end{equation}
At fixed radius only $S_0$ and $\theta$ depend on time. Their total variations
in $\log x$ are bounded, so
\[
 |(\log\Phi_+)_t|
 \le C\left|\frac{d'}{d}\right|\int_{\min(x,x_2)}^{x_2}
 (|S_0'(\xi)|+|\theta'(\xi)|)\,d\xi
 \le C C_U d^{-A}\mathbf1_{\{x\le x_2\}}.
\]
On $x\le x_2$ we have $d\asymp d+r$. Since $G\ge H_A$,
$r^2/G\le2(d+r)^2$ as above. The pressure term is nonnegative, so
\eqref{eq:cavity-upper} gives
\[
 \frac{r^2\mathcal R[\Phi_+]}{\nu\Phi_+G}
 \ge c-C(C_U+a_+)(d+r)^{2+ks-A}.
\]
With $C_+$ from \eqref{eq:cavity-upper}, set $C_U=2C_+a_+$ and take $a_+$ small. Then
$\mathcal R[\Phi_+]>0$. By \eqref{eq:rough-data} and \eqref{eq:rough-wall},
$V/\Phi_+$ is bounded by $C a_+^{-1}(\epsilon+r)^{A-\delta}$ initially
and by $C a_+^{-1} r_b^{A-\delta}$ at $r_b$. Both bounds are less than one
for small $r_b$.

\emph{Comparison at the centre.}
To justify comparison through $r=0$, put $z=V-\Phi_-$ or
$z=\Phi_+-V$, with $\Phi$ the corresponding trial. Subtraction gives
\[
 z_t-\nu z_{rr}+
 \left(\frac{V}{r^p}-\frac{\nu(2-2p+\alpha Q)}{r}\right)z_r+
 \left(\frac{\Phi_r}{r^p}+\frac{\nu(2-p)\ell}{r^2}
                 -\frac{p(V+\Phi)}{r^\ell}\right)z\ge0 .
\]
On each compact interval under consideration, $\Phi_r\ge0$ and
$V,\Phi=O_T(r^\ell)$, so the coefficient of $z$ is bounded below by $-C_T$.
Extend $z$ continuously by zero at the centre. A negative minimum of
$e^{-(C_T+1)t}z$ would occur at $t>0$ and $0<r<r_b$, where the transformed
zeroth order coefficient is positive, a contradiction.
Hence $\Phi_-\le V\le\Phi_+$. Dividing by $r^\ell$ and letting $r\to0^+$ gives
\[
 b_0d^{-\delta}\le u_r(t,0)\le C_+a_+d^{-A}=\frac{1}{2}C_Ud^{-A}.
\]
This strictly improves both velocity bounds in \eqref{eq:rough-bootstrap} at the centre as well.

\subsection{Lifespan and terminal density}
\begin{proof}[Proof of Theorem~\ref{thm:cav-h3}]
First choose $\delta$ small and $B$ large. Fix $\vartheta$ small and then
$x_1,x_2$ large as in the upper comparison. The constants in \eqref{eq:rough-shape}
and \eqref{eq:cavity-match} are uniform under these restrictions. Choose $a_+$
and $C_U=2C_+a_+$ small enough for both comparisons and for $J_u/j\le\vartheta$.

Next decrease $r_b$ so that the initial and lateral inequalities hold and the
spatial terms in \eqref{eq:rough-close} total at most $\vartheta/4$.
Fix the exterior bounds for this $r_b$ and decrease $t_b$ until the time term
is at most $\vartheta/4$. Finally take $\epsilon$ such that
\[
 0<\epsilon<\min\{r_b/4,r_b/(2x_2)\},\qquad
 T_c=\frac{k\epsilon^\delta}{3b_0\delta}<t_b .
\]
These choices strictly improve \eqref{eq:rough-bootstrap} and the exterior bounds.
Continuity of $J/j(m)$ and $u/r$ at zero and continuity in $H^3$ elsewhere
extend the bounds to $[0,\min(T_*,t_b))$. By \eqref{eq:rough-trace},
\[
 u_r(t,0)\ge b_0d^{-\delta},\qquad
 (d^\delta)'\le-3b_0\delta/k .
\]
Since $d(0)=\epsilon$, positivity gives $T_*\le T_c<t_b$.
If $d$ had a positive limit at $T_*$, \eqref{eq:rough-shape} would
bound the density above and away from zero and give
$Q/r\le C d^{-A}r^{A-1}\le C$ in the interior.
The exterior estimates and, in $\R^3$, the far-field bound
\eqref{eq:ext-traces} would then give \eqref{eq:cond-hyp},
contradicting Proposition~\ref{prop:conditional}(1).
Hence $d\downarrow0$ and $u_r(t,0)\to+\infty$, proving \eqref{eq:rough-limits}.

By \eqref{eq:cavity-modulus}, $\rho$ converges uniformly to a continuous $\rho_*$.
The exterior lower bound and \eqref{eq:rough-shape} give $\rho_*(r)>0$ for $r>0$.
Letting $t\to T_*^-$ in \eqref{eq:rough-shape} gives $\rho_*(r)\asymp r^k$ near zero.
\end{proof}

\section*{Acknowledgments}
The authors acknowledge the use of generative AI tools in developing and checking mathematical arguments and in drafting and revising this manuscript. They take full
responsibility for the mathematics and the final text.


\begin{thebibliography}{99}

\bibitem{adams} Adams, R. A., Fournier, J. J. F.:
\emph{Sobolev Spaces}, second edition, Pure and Applied Mathematics, vol.~140,
Academic Press, Amsterdam, 2003.

\bibitem{BCD11} Bahouri, H., Chemin, J.-Y., Danchin, R.:
\emph{Fourier Analysis and Nonlinear Partial Differential Equations}, Grundlehren der mathematischen Wissenschaften, vol.~343,
Springer, Heidelberg, 2011.

\bibitem{BD03} Bresch, D., Desjardins, B.:
Existence of global weak solutions for a 2D viscous shallow water equations and convergence to the quasi-geostrophic model.
\emph{Comm. Math. Phys.} \textbf{238}, 211--223 (2003).

\bibitem{bresch2006} Bresch, D., Desjardins, B.:
On the construction of approximate solutions for the 2D viscous shallow water model and for compressible Navier--Stokes models.
\emph{J. Math. Pures Appl.} \textbf{86}(4), 362--368 (2006).

\bibitem{BDL03} Bresch, D., Desjardins, B., Lin, C.-K.:
On some compressible fluid models: Korteweg, lubrication, and shallow water systems.
\emph{Comm. Partial Differential Equations} \textbf{28}(3--4), 843--868 (2003).

\bibitem{BVY22} Bresch, D., Vasseur, A. F., Yu, C.:
Global existence of entropy-weak solutions to the compressible Navier--Stokes equations with non-linear density dependent viscosities.
\emph{J. Eur. Math. Soc.} \textbf{24}(5), 1791--1837 (2022).

\bibitem{CLZ24} Cao, Y., Li, H., Zhu, S.:
Global spherically symmetric solutions to degenerate compressible Navier--Stokes equations with large data and far field vacuum.
\emph{Calc. Var. Partial Differential Equations} \textbf{63}, 230 (2024).

\bibitem{CHZ24} Chen, G.-Q. G., Huang, Y., Zhu, S.:
Global spherically symmetric solutions of the multidimensional full compressible Navier--Stokes equations with large data.
\emph{Arch. Ration. Mech. Anal.} \textbf{248}, 101 (2024).

\bibitem{CLZ26} Chen, G.-Q. G., Liu, L., Zhu, S.:
Development of implosions of solutions to the three-dimensional degenerate compressible Navier--Stokes equations.
Preprint (2026).\newline
\href{https://arxiv.org/abs/2603.10141v2}{arXiv:2603.10141v2}.

\bibitem{CZZ25} Chen, G.-Q. G., Zhang, J., Zhu, S.:
Global regular solutions of the degenerate compressible Navier--Stokes equations with large initial data of spherical symmetry.
Preprint (2025, revised 2026). \href{https://arxiv.org/abs/2512.18545v2}{arXiv:2512.18545v2}.

\bibitem{chen2026} Chen, G.-Q. G., Zhang, J., Zhu, S.:
Global regular solutions of the compressible Navier--Stokes equations with nonlinear density-dependent viscosities and large initial data of spherical symmetry.
Preprint (2026). \href{https://arxiv.org/abs/2605.17121v1}{arXiv:2605.17121v1}.

\bibitem{CDNP20} Constantin, P., Drivas, T. D., Nguyen, H. Q., Pasqualotto, F.:
Compressible fluids and active potentials.
\emph{Ann. Inst. H. Poincar\'e C Anal. Non Lin\'eaire} \textbf{37}(1), 145--180 (2020).

\bibitem{DGX26} Du, M., Guo, Z., Xu, L.:
Existence and large-time behavior of strong solutions to the compressible Navier--Stokes system with density-dependent viscosities in 3D bounded domains.
\emph{Acta Math. Sci.} \textbf{46}(5), 2168--2195 (2026).

\bibitem{Evans10} Evans, L. C.:
\emph{Partial Differential Equations}, second edition,
Graduate Studies in Mathematics, vol.~19,
American Mathematical Society, Providence, RI, 2010.

\bibitem{FHN26} Fan, J., Huang, X., Ni, A.:
Global existence and optimal time-decay rates of the compressible Navier--Stokes equations with density-dependent viscosities.
\emph{Discrete Contin. Dyn. Syst.} \textbf{49}, 503--526 (2026).

\bibitem{FNP01} Feireisl, E., Novotn\'y, A., Petzeltov\'a, H.:
On the existence of globally defined weak solutions to the Navier--Stokes equations.
\emph{J. Math. Fluid Mech.} \textbf{3}, 358--392 (2001).

\bibitem{GP01} Gerbeau, J.-F., Perthame, B.:
Derivation of viscous Saint-Venant system for laminar shallow water; numerical validation.
\emph{Discrete Contin. Dyn. Syst. Ser. B} \textbf{1}(1), 89--102 (2001).

\bibitem{GT01} Gilbarg, D., Trudinger, N. S.:
\emph{Elliptic Partial Differential Equations of Second Order}, Classics in Mathematics, Springer, Berlin, 2001.

\bibitem{GJX08} Guo, Z., Jiu, Q., Xin, Z.:
Spherically symmetric isentropic compressible flows with density-dependent viscosity coefficients.
\emph{SIAM J. Math. Anal.} \textbf{39}(5), 1402--1427 (2008).

\bibitem{GXZ25} Guo, Z., Xu, L., Zhang, X.:
Global strong solution of compressible flow with spherically symmetric data and density-dependent viscosities.
\emph{Adv. Nonlinear Anal.} \textbf{14}(1), 20250100 (2025).

\bibitem{HLP52} Hardy, G. H., Littlewood, J. E., P\'olya, G.:
\emph{Inequalities}, second edition,
Cambridge University Press, Cambridge, 1952.

\bibitem{Haspot17} Haspot, B.:
Global existence of strong solution for viscous shallow water system with large initial data on the irrotational part.
\emph{J. Differential Equations} \textbf{262}(10), 4931--4978 (2017).

\bibitem{Hoff95} Hoff, D.:
Global solutions of the Navier--Stokes equations for multidimensional compressible flow with discontinuous initial data.
\emph{J. Differential Equations} \textbf{120}, 215--254 (1995).

\bibitem{HLsign26} Huang, X., Li, B.:
Sharp sign criterion for global existence and blow-up of strong solutions with arbitrarily large initial data in the 3D spherically symmetric compressible Navier--Stokes equations.
Preprint (2026). \href{https://arxiv.org/abs/2609.11304v1}{arXiv:2609.11304v1}.

\bibitem{HL26} Huang, X., Li, B.:
Global regularity for 3D large spherically symmetric degenerate compressible Navier--Stokes equations with superlinear BD viscosity and far-field vacuum.
Preprint (2026). \href{https://arxiv.org/abs/2610.32062v1}{arXiv:2610.32062v1}.

\bibitem{HLX12} Huang, X., Li, J., Xin, Z.:
Global well-posedness of classical solutions with large oscillations and vacuum to the three-dimensional isentropic compressible Navier--Stokes equations.
\emph{Comm. Pure Appl. Math.} \textbf{65}(4), 549--585 (2012).

\bibitem{HM26} Huang, X., Meng, W.:
Global classical solutions for arbitrarily large radial data of
the compressible Navier--Stokes equations with optimal Bresch--Desjardins viscosities.
Preprint (2026). \href{https://arxiv.org/abs/2612.21301v1}{arXiv:2612.21301v1}.

\bibitem{HMZ25} Huang, X., Meng, W., Zhang, X.:
On global classical and weak solutions with arbitrary large initial data to the multi-dimensional viscous Saint-Venant system and compressible Navier--Stokes equations subject to the BD entropy condition under spherical symmetry.
Preprint (2025). \href{https://arxiv.org/abs/2512.15029v2}{arXiv:2512.15029v2}.

\bibitem{HSYY24} Huang, X., Su, M., Yan, W., Yu, R.:
Global large strong solutions to the radially symmetric compressible Navier--Stokes equations in 2D solid balls.
\emph{J. Differential Equations} \textbf{396}, 393--429 (2024).

\bibitem{JZ01} Jiang, S., Zhang, P.:
On spherically symmetric solutions of the compressible isentropic Navier--Stokes equations.
\emph{Comm. Math. Phys.} \textbf{215}, 559--581 (2001).

\bibitem{JZ26} Jiu, Q., Zhang, Q.:
Global large strong solutions for radially symmetric barotropic Navier--Stokes equations in $\R^{2}$.
\emph{J. Math. Anal. Appl.} \textbf{562}(2), 130710 (2026).

\bibitem{LSU68} Ladyzhenskaya, O. A., Solonnikov, V. A., Ural'tseva, N. N.:
\emph{Linear and Quasi-linear Equations of Parabolic Type}, Translations of Mathematical Monographs, vol.~23, American Mathematical
Society, Providence, RI, 1968.

\bibitem{lei2026a} Lei, Q.:
Global well-posedness of classical solutions to the multi-dimensional degenerate compressible Navier--Stokes equations with large spherically symmetric initial data.
Preprint (2026). \href{https://arxiv.org/abs/2604.18306v3}{arXiv:2604.18306v3}.

\bibitem{lei2026b} Lei, Q., Liang, Z.:
Finite-time vanishing of vacuum and large-time behavior of the multi-dimensional degenerate compressible Navier--Stokes equations with large spherically symmetric initial data.
Preprint (2026). \href{https://arxiv.org/abs/2609.37860v1}{arXiv:2609.37860v1}.

\bibitem{LX15} Li, J., Xin, Z.:
Global existence of weak solutions to the barotropic compressible Navier--Stokes flows with degenerate viscosities.
Preprint (2015). \href{https://arxiv.org/abs/1504.06826}{arXiv:1504.06826}.

\bibitem{li2026} Li, K.:
Global strong solutions and large-time behavior for radial compressible Navier--Stokes flow with density-dependent viscosities on a disk and in the plane.
Preprint (2026). \href{https://arxiv.org/abs/2611.27108v2}{arXiv:2611.27108v2}.

\bibitem{LPZ17} Li, Y., Pan, R., Zhu, S.:
On classical solutions to 2D shallow water equations with degenerate viscosities.
\emph{J. Math. Fluid Mech.} \textbf{19}(1), 151--190 (2017).

\bibitem{Lions98} Lions, P.-L.:
\emph{Mathematical Topics in Fluid Mechanics, Vol.~2: Compressible Models}, Oxford University Press, Oxford, 1998.

\bibitem{Marche07} Marche, F.:
Derivation of a new two-dimensional viscous shallow water model with varying topography, bottom friction and capillary effects.
\emph{Eur. J. Mech. B Fluids} \textbf{26}(1), 49--63 (2007).

\bibitem{MN80} Matsumura, A., Nishida, T.:
The initial value problem for the equations of motion of viscous and heat-conductive gases.
\emph{J. Math. Kyoto Univ.} \textbf{20}, 67--104 (1980).

\bibitem{MV07} Mellet, A., Vasseur, A.:
On the barotropic compressible Navier--Stokes equations.
\emph{Comm. Partial Differential Equations} \textbf{32}, 431--452 (2007).

\bibitem{MRRS22} Merle, F., Rapha\"el, P., Rodnianski, I., Szeftel, J.:
On the implosion of a compressible fluid II: Singularity formation.
\emph{Ann. of Math.} \textbf{196}, 779--889 (2022).

\bibitem{Nir59} Nirenberg, L.:
On elliptic partial differential equations.
\emph{Ann. Scuola Norm. Sup. Pisa (3)} \textbf{13}(2), 115--162 (1959).

\bibitem{Sch85} Schonbek, M. E.:
$L^{2}$ decay for weak solutions of the Navier--Stokes equations.
\emph{Arch. Ration. Mech. Anal.} \textbf{88}(3), 209--222 (1985).

\bibitem{vasseur2016} Vasseur, A. F., Yu, C.:
Existence of global weak solutions for 3D degenerate compressible Navier--Stokes equations.
\emph{Invent. Math.} \textbf{206}, 935--974 (2016).

\bibitem{Zhang25} Zhang, X.:
Spherically symmetric strong solution of compressible flow with large data and density-dependent viscosities.
\emph{J. Math. Anal. Appl.} \textbf{549}(2), 129488 (2025).

\end{thebibliography}
\end{document}